\pdfoutput=1
\documentclass[11pt,letterpaper]{amsart}

\usepackage[
  top=3cm,
  bottom=2.9cm,
  inner=3cm,
  outer=3cm,
  marginparwidth=2cm
]{geometry}

\usepackage[T1]{fontenc}

\usepackage{amsmath}
\usepackage{amssymb}
\usepackage{mathrsfs}
\usepackage{xcolor}
\usepackage{comment}
\usepackage{graphicx}
\usepackage{float}
\usepackage{adjustbox}
\usepackage{caption}
\usepackage{tikz}
\usetikzlibrary{arrows.meta,positioning,calc,decorations.markings}

\definecolor{track}{HTML}{535F6A}
\definecolor{reference}{HTML}{76828D}
\definecolor{connecting}{HTML}{B74732}
\definecolor{retained}{HTML}{256D99}
\definecolor{chartborder}{HTML}{A1ABB3}
\usepackage{array,booktabs,longtable}
\usepackage{pgfplots}
\usepgfplotslibrary{fillbetween}
\pgfplotsset{compat=1.15}

\definecolor{gbBlue}{HTML}{2454A4}
\definecolor{gbOrange}{HTML}{C46222}
\definecolor{gbPurple}{HTML}{9852AC}
\definecolor{gbTeal}{HTML}{007C78}
\definecolor{gbInk}{HTML}{243344}
\definecolor{gbGray}{HTML}{AAB2BA}

\pgfmathdeclarefunction{gbchi}{1}{%
  \begingroup
  \pgfmathfloatparsenumber{#1}%
  \pgfmathfloattofixed{\pgfmathresult}%
  \let\gbt\pgfmathresult
  \ifdim\gbt pt>-.9pt
    \ifdim\gbt pt<.9pt
      \pgfmathparse{exp(-(\gbt)^2/(.81-(\gbt)^2))}%
    \else
      \pgfmathparse{0}%
    \fi
  \else
    \pgfmathparse{0}%
  \fi
  \pgfmathsmuggle\pgfmathresult\endgroup
}

\pgfmathdeclarefunction{gbv}{1}{%
  \pgfmathparse{
    2+.25*(#1-1.1)+.25*(#1-1.1)^2
  }}

\pgfmathdeclarefunction{gbpsi}{1}{%
  \pgfmathparse{
    gbchi(4*(#1-1.1))*(.2*(#1-1.1)-.1)
  }}

\pgfmathdeclarefunction{gbw}{1}{%
  \pgfmathparse{gbv(#1)+gbpsi(#1)}}

\pgfmathdeclarefunction{gbD}{1}{%
  \pgfmathparse{
    gbpsi(#1)+.055+.12*(#1-1.1)+.4*(#1-1.1)^2
  }}

\pgfmathdeclarefunction{gbV}{1}{%
  \pgfmathparse{
    gbchi(4*(#1-1.1))*
    (-.045+.32*(#1-1.1)-4*(#1-1.1)^2)
  }}

\pgfplotsset{
  gb axis/.style={
    width=.90\linewidth,
    scale only axis,
    axis x line*=bottom,
    axis y line=none,
    axis line style={gbGray},
    tick align=outside,
    tick style={gbGray},
    ytick=\empty,
    tick label style={font=\large,text=gbInk},
    xlabel={$x$},
    xlabel style={
      at={(axis description cs:1.025,0)},
      anchor=north,
      font=\large,
      text=gbInk
    },
    clip=false,
    samples=501,
    every axis plot/.append style={
      no marks,
      line join=round
    }
  }
}

\allowdisplaybreaks[4]

\theoremstyle{plain}
\newtheorem{theorem}{Theorem}[section]
\newtheorem{corollary}[theorem]{Corollary}
\newtheorem{lemma}[theorem]{Lemma}
\newtheorem{proposition}[theorem]{Proposition}

\theoremstyle{definition}
\newtheorem{definition}[theorem]{Definition}
\newtheorem{remark}[theorem]{Remark}

\numberwithin{equation}{section}
\numberwithin{figure}{section}
\numberwithin{table}{section}

\renewcommand{\le}{\leqslant}

\renewcommand{\ge}{\geqslant}
\renewcommand{\geq}{\geqslant}

\makeatletter
\renewcommand{\@setauthors}{%
  \begingroup
  \trivlist
  \centering\normalsize \@topsep30\p@\relax
  \advance\@topsep by -\baselineskip
  \item\relax
  \authors
  \vspace{14pt}
  \endtrivlist
  \endgroup
}
\makeatother

\usepackage[
  colorlinks=true,
  linkcolor=blue, 
  citecolor=red,  
  urlcolor=red    
]{hyperref}

\def\dif{\mathop{}\hphantom{\mskip-\thinmuskip}\mathrm{d}}%
\let\daccent\d
\let\d\relax
\newcommand\d{\ifmmode\dif\else\expandafter\daccent\fi}

\newcommand{\Tor}{\mathbb{T}^{d}}
\newcommand{\RR}{\mathbb{R}}
\newcommand{\ZZ}{\mathbb{Z}}

\newcommand{\base}{\operatorname{pr}}
\newcommand{\dist}{\operatorname{dist}}

\newcommand{\id}{\mathrm{Id}}
\graphicspath{{figures/}}
\hypersetup{bookmarksdepth=2}

\begin{document}

\title[$C^2$-generic periodicity and hyperbolicity of Aubry sets]{$C^2$-Generic Periodicity and Hyperbolicity of Aubry Sets}

\author[Jianxing Du, Xifeng Su, and Philippe Thieullen]{%
  \begin{tabular}{c}
    Jianxing~Du
  \end{tabular}\;
  \begin{tabular}{c}
    Xifeng~Su
  \end{tabular}\;
  \begin{tabular}{c}
    Philippe~Thieullen
  \end{tabular}
}

\address[Jianxing Du]{%
  School of Mathematical Sciences,
  Beijing Normal University,
  No.~19, Xinjiekouwai St., Haidian District,
  Beijing 100875, P.~R.~China
}
\email{jianxing@mail.bnu.edu.cn, jxdu000@gmail.com}

\address[Xifeng Su]{%
  School of Mathematical Sciences,
  Laboratory of Mathematics and Complex Systems
  (Ministry of Education),
  Beijing Normal University,
  No.~19, Xinjiekouwai St., Haidian District,
  Beijing 100875, P.~R.~China
}
\email{xfsu@bnu.edu.cn, billy3492@gmail.com}

\address[Philippe Thieullen]{%
  Institut de Math\'ematiques de Bordeaux,
  Universit\'e de Bordeaux,
  351 cours de la Lib\'eration,
  F-33405 Talence, France
}
\email{philippe.thieullen@u-bordeaux.fr}

\hypersetup{pdftitle={C2-Generic Periodicity and Hyperbolicity of Aubry Sets},pdfauthor={Jianxing Du, Xifeng Su and Philippe Thieullen}}

\begin{abstract}
For an autonomous $C^2$ Tonelli Lagrangian $L$ on a closed connected
smooth manifold $M$, we prove that the potentials $f\in C^2(M)$ for
which the lifted Aubry set of $L+f$ consists of a single hyperbolic
nonconstant periodic orbit or a single hyperbolic equilibrium form an
open and dense subset of $C^2(M)$, establishing Ma\~n\'e's conjecture
in the $C^2$ topology. Analogous openness and density results hold in
$C^2(M\times\mathbb T)$ for strongly complete time-periodic $C^2$
Tonelli Lagrangians and in $C^2(\mathbb T^d)$ for exact symplectic twist
maps on $\mathbb T^d\times\mathbb R^d$ satisfying a positive global
twist condition, where the lifted Aubry set consists of a single
hyperbolic periodic orbit. 
The three proofs rely on a common
finite-time closing principle that combines Lax--Oleinik averaging with
uniform semiconcavity estimates to bound the domination error
by an arbitrarily small multiple of the squared distance to the orbit.
We apply this principle to periodic orbits
of arbitrarily large period and arbitrarily small total critical action
selected near the unperturbed Aubry set.
\end{abstract}

\maketitle

{\setcounter{tocdepth}{1}\tableofcontents}
\newpage

\section{Introduction}\label{sec:intro}

Ma\~n\'e established generic uniqueness of minimizing measures at each
fixed cohomology class  and conjectured that the
unique measure is generically supported on a periodic orbit
\cite{Mane1996, Man97}. Here genericity refers to perturbations by potentials. For a Lagrangian $L$, a minimizing measure minimizes the mean
action $\int L\,\d\mu$ among invariant probability measures of its
Euler--Lagrange flow. Throughout, minimizing measures and Aubry sets are taken at zero cohomology unless a class is specified.
Since the support of every minimizing measure is contained in the
lifted Aubry set, it suffices to show that the latter consists of a
single periodic orbit or equilibrium. We prove that the periodicity conjectured by Ma\~n\'e,
together with hyperbolicity, holds on an open and dense set of $C^2$
potentials.

We first consider an autonomous Tonelli Lagrangian $L$ perturbed by potentials $f\in C^2(M)$, and write $L_f=L+f$. The lifted Aubry set is denoted by $\widetilde{\mathcal A}(L_f)$. The assumptions and the notions of hyperbolicity used below are given in Section~\ref{sec:framework}.

\begin{theorem}\label{a:thm:main}
Let $M$ be a closed connected smooth manifold, and let
$L:TM\to\mathbb R$ be an autonomous $C^2$ Tonelli Lagrangian satisfying
assumptions~\textup{(L1)} and~\textup{(L2)}. Then the set
\[
HP(L)
:=
\left\{
    f\in C^2(M):
    \begin{array}{l}
    \widetilde{\mathcal A}(L_f)
    \text{ consists of a single hyperbolic nonconstant}\\
    \text{ periodic orbit or a single hyperbolic equilibrium}
    \end{array}
\right\}
\]
is open and dense in $C^2(M)$.
\end{theorem}

For time-periodic Lagrangians, with $\mathbb T=\mathbb R/\mathbb Z$,
the potentials depend on both position and time, and we additionally
assume strong completeness~\textup{(L3)}, meaning that the
Euler--Lagrange flow of $L+g$ is complete for every
$g\in C^2(M\times\mathbb T)$. Allowing the potential to depend on time
is essential, as shown in Appendix~\ref{p:sec:spatial-only}.

\begin{theorem}\label{p:thm:main}
Let $M$ be a closed connected smooth manifold, and let
$L:TM\times\mathbb T\to\mathbb R$ be a strongly complete
time-periodic $C^2$ Tonelli Lagrangian satisfying
assumptions~\textup{(L1)--(L3)}. Then the set
\[
    HP(L)
    :=\bigl\{f\in C^2(M\times\mathbb T):\widetilde{\mathcal A}(L_f)
      \text{ consists of a single hyperbolic periodic orbit}\bigr\}
\]
is open and dense in $C^2(M\times\mathbb T)$.
\end{theorem}

For exact symplectic twist maps on $\mathbb A^d=\mathbb T^d\times\mathbb R^d$, the perturbations considered here add a potential depending on the initial position only, $S_f(\widetilde q,\widetilde Q)=S(\widetilde q,\widetilde Q)+f(\widetilde q)$.

\begin{theorem}\label{d:tw:main}
Let $d\ge 1$, and let $S:\RR^d\times\RR^d\to\RR$ be a $C^2$ generating
function of an exact symplectic twist map $F:\mathbb A^d\to\mathbb A^d$
satisfying assumptions~\textup{(S1)--(S3)}. Then the set
\[
    HP(S)
    :=\bigl\{f\in C^2(\Tor):\widetilde{\mathcal A}(S_f)
      \text{ consists of a single hyperbolic periodic orbit}\bigr\}
\]
is open and dense in $C^2(\Tor)$.
\end{theorem}

\subsection{Previous results}

In the autonomous case, Contreras and
Paternain~\cite{ContrerasPaternain2002} showed that for a
smooth Tonelli Lagrangian and a residual set of potentials in
$C^\infty(M)$, the lifted Aubry set and the Ma\~n\'e set both coincide
with the support of the unique minimizing measure. Contreras and
Iturriaga~\cite{CI1999} showed that, generically, a periodic
orbit or equilibrium carrying this measure is hyperbolic. The main
difficulty is to produce a periodic minimizer by a small potential
perturbation~\cite{FR13}.

Let $H$ be an autonomous Tonelli Hamiltonian of class $C^k$. Suppose
that a critical subsolution of the Hamilton--Jacobi equation is
$C^{k+1}$ near the forward orbit of a recurrent point of the projected
Aubry set. Figalli and Rifford showed that an arbitrarily small $C^2$
potential perturbation then suffices to reduce the Aubry set to a
periodic orbit or an equilibrium. They proved this for $k\ge 2$ on
surfaces~\cite{FigalliRiffordI} and for $k\ge 4$ in higher
dimensions~\cite{FigalliRiffordII}. For $k\ge 4$, they also obtained
closing in the $C^1$ topology without the extra regularity assumption on
the subsolution~\cite{FigalliRiffordII}.

On closed surfaces, Contreras, Figalli, and
Rifford~\cite{CFR2015} proved that the Aubry set is
hyperbolic in its energy level for an open and dense set of $C^2$
potentials. In the preprint~\cite{Contreras2024}, assuming
$D^2_{vv}L\ge a g$ on $TM$ for some $a>0$, Contreras announced that,
among $C^2$ potentials with hyperbolic Ma\~n\'e set, those for which
this set is a single periodic orbit or equilibrium form an open and
dense subset, yielding the $C^2$ conjecture on surfaces under this
convexity assumption.

In the time-periodic setting, Bernard and Contreras~\cite{BC2008}
obtained a residual set of potentials in $C^\infty(M\times\mathbb T)$
for which every cohomology class has at most $1+\dim H^1(M;\mathbb R)$
ergodic minimizing measures.

For generic exact symplectic twist maps of the annulus,
Le~Calvez~\cite{LeCalvez1988} proved hyperbolicity of minimizing
Aubry--Mather sets for an open and dense set of rotation numbers, and
Arnaud~\cite{Arnaud2024Denjoy} showed that each lies in a
horseshoe for some iterate of the map.

\subsection{A finite-time closing principle}

The three proofs follow the same three-stage scheme: closing a periodic
orbit or equilibrium into the Aubry set, isolating it and making it
hyperbolic, and proving stability under small perturbations. Rather than
closing a prescribed recurrent Aubry orbit, we select a periodic orbit
variationally and then place it in the Aubry set by a potential
perturbation. At the core of this closing step in all three settings is
a common \emph{finite-time closing principle}. A periodic orbit $\Gamma$
projecting injectively onto a subset $X$ of the configuration space
belongs to the lifted Aubry set as soon as its one-period action at
level $a$ vanishes and the system admits a global continuous dominated
function at that level. A continuous function is dominated at level $a$
if its increment between any two endpoints is bounded by the action at
that level along every path joining them. The vanishing one-period
action defines a single-valued function $W$ on $X$ whose increments are
the actions of the orbit arcs.

We seek a continuous extension $v$ of $W$ to the configuration space
$\mathcal M$, where $\mathcal M=M$, $M\times\mathbb T$, or
$\mathbb T^d$, and a $C^2$-small nonnegative potential $\kappa$ such
that $v$ is dominated at level $a$ for the perturbed system.

To preserve the orbit and its action, we require $\kappa|_X=0$ and
$\d\kappa|_X=0$. Taylor's formula then gives
\[
    0\le\kappa(w)
    \le\frac12\sup_{\mathcal M}
    \|\nabla^2\kappa\|_{\mathrm{op}}\,d_X(w)^2,
\]
where $d_X$ denotes the distance to $X$. Thus the error in the
domination inequality must be controlled on the quadratic scale $d_X^2$
with a small coefficient.

Write $A_s(x,y)$ for the minimal action at level $a$ from $x$ to $y$ in
duration $s$. The key observation is that such a quadratic estimate can
be obtained from a single finite-time comparison:
\[
    W(y)-W(x)\le A_K(x,y),
    \qquad K=T+2,
\]
for all $x,y\in X$, where $T$ is large. 
In the time-periodic and discrete settings,
$T$ is an integer, and in the time-periodic
setting we restrict to endpoints with the
same time phase.
For a point $z$ of the configuration space and an admissible duration
$s>0$, define the backward and forward Lax--Oleinik evolutions from $X$ 
by
\[
    U_s(z):=\min_{x\in X}\bigl\{W(x)+A_s(x,z)\bigr\},
    \qquad
    V_s(z):=\max_{y\in X}\bigl\{W(y)-A_s(z,y)\bigr\},
\]
where the endpoints in the time-periodic setting are required to be
compatible with duration $s$. By the semigroup property,
$V_s(z')-V_{s+h}(z)\le A_h(z,z')$ for every admissible duration $h>0$
compatible with $z$ and $z'$. Averaging $V_s$ over
$s\in[1,T+1]$ in continuous time, or over $s=1,\ldots,T$ in discrete
time, therefore cancels the interior terms. The resulting
function $v$ is dominated with the additional potential
$(V_{T+1}-V_1)/T$.
Here the comparison at $K=T+2$ enters: it implies $V_{T+1}\le U_1$ and
$(U_1-V_1)|_X=0$. Together with nonnegativity and uniform semiconcavity
of $U_1-V_1$, this gives
\[
    0\le \frac{V_{T+1}-V_1}{T}
      \le \frac{U_1-V_1}{T}
      \le \frac CT\,d_X^2 .
\]
The averaging time $T$ controls the size of the error, while the
barrier function $U_1-V_1$ controls its order of vanishing along $X$.
In the time-periodic setting, one uses spatial semiconcavity at a fixed
phase together with a uniform bound on the orbit speed. The constant $C$
depends only on the unperturbed system and the Riemannian metric. Choosing a $C^2$ function
$f_X\ge d_X^2$ vanishing on $X$ with a uniform $C^2$ bound, the
potential $(C/T)f_X$ has $C^2$ norm $O(1/T)$ and absorbs this error
while preserving $\Gamma$ and its zero action. One can therefore fix $T$
large first to make the perturbation $C^2$-small, and then seek a
periodic orbit satisfying the comparison at the single duration $K=T+2$.

\subsection{The role of time}

The essential distinction between the three settings lies in their time
structures, summarized in the table below. In the discrete setting,
durations are integers, whereas in the time-periodic setting, fixing the
endpoint phases determines the duration modulo one. In both cases, distinct admissible durations between
given endpoints remain separated, and closed paths
have integer periods $P\geq1$. There is no
stationarity condition arising from a continuous
variation of the period, and hence a periodic orbit
with vanishing one-period action at level $a$ needs no further
compatibility condition before applying the closing principle. In the
autonomous setting, by contrast, the duration is a free variational
variable, which imposes an extra condition at level $a$ before a
periodic extremal $\gamma$ of period $P$ can be placed in the Aubry set.
Indeed, write $\mathcal I^{L,a}(\eta)$ for the $(L+a)$-action of a curve
$\eta$ and $E_L(q,v):=D_vL(q,v)[v]-L(q,v)$ for the conserved energy of
$L$. Traversing $\gamma$ in any duration $S>0$ via
$\gamma_S(t):=\gamma(Pt/S)$ produces a closed curve, so any global
dominated function at level $a$ forces $\mathcal I^{L,a}(\gamma_S)\ge 0$
for all $S>0$. If $\gamma=\gamma_P$ has vanishing one-period action
$\mathcal I^{L,a}(\gamma)=0$, then $S\mapsto\mathcal I^{L,a}(\gamma_S)$
attains a minimum at $S=P$, and differentiating at $S=P$ gives
\[
    0=\left.\frac{\d}{\d S}\right|_{S=P}\mathcal I^{L,a}(\gamma_S)
     =a-E_L(\gamma,\dot\gamma).
\]
Before applying the closing principle, the autonomous argument must
therefore produce a periodic extremal $\gamma$ and a level $a$
satisfying
\[
    \mathcal I^{L,a}(\gamma)=0,
    \qquad
    E_L(\gamma,\dot\gamma)=a
\]
simultaneously. This is why the autonomous proof requires the
pre-closing energy--action matching step listed in the table below.

\begin{center}
\footnotesize
\renewcommand{\arraystretch}{1.25}
\setlength{\tabcolsep}{0pt}
\begin{tabular*}{\linewidth}{@{\extracolsep{\fill}}llll@{}}
\toprule
& \textbf{Autonomous} & \textbf{Time-periodic} & \textbf{Twist maps} \\
\midrule
Time structure & Continuous & Continuous, fixed mod $1$ & Discrete \\
Orbit selection & Supercritical total action & Mean critical action & Mean critical action \\
Pre-closing step & Energy--action matching & Not needed & Not needed \\
Finite-time comparison & Free-time local minimality & Positive action gap & Positive action gap \\
Hyperbolization & Reduced second variation & Fixed-time second variation & Discrete second variation \\
Periodic-orbit stability & Isolated in energy level & Isolated on time slice & Isolated in phase space \\
\bottomrule
\end{tabular*}
\end{center}

\begin{figure}[htbp]
\centering
\includegraphics[width=0.94\linewidth]{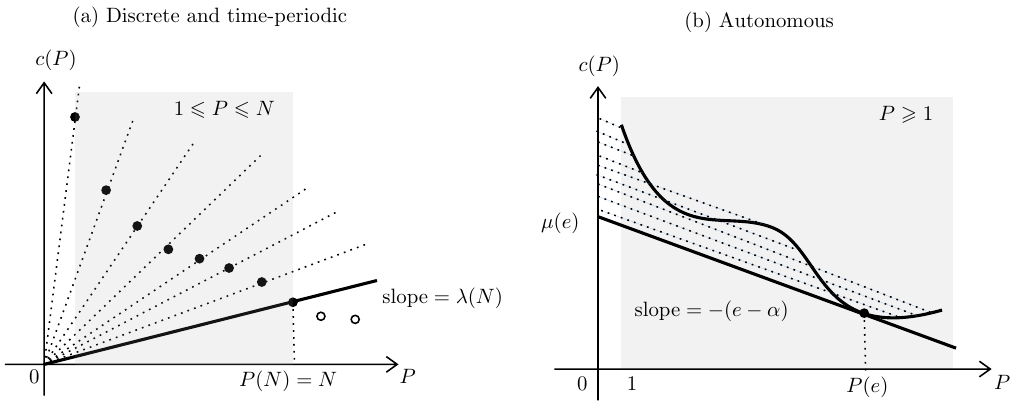}
\caption{Selection of periodic extremals.
\textup{(a)} In the discrete and time-periodic settings, we fix the
intercept at zero and minimize the slope over integer periods
$1\le P\le N$. The minimum may occur at the upper endpoint $N$.
\textup{(b)} In the autonomous setting, we fix the negative slope
$-(e-\alpha)$ and maximize the intercept of a lower supporting line.
The supercritical term makes the minimization coercive as
$P\to+\infty$, without imposing an upper bound on the period. For $e$
sufficiently close to $\alpha$, we have $P(e)>1$, so varying the period
sets the energy of the selected extremal equal to $e$.}
\label{fig:selection-comparison}
\end{figure}

To select a candidate periodic orbit, consider the minimal critical
action $c(P)$ at admissible duration $P$: for instance, in the
autonomous setting,
\[
    c(P):=\inf_{\substack{\gamma:[0,P]\to M\\ \gamma(0)=\gamma(P)}}
          \int_0^P\bigl[L(\gamma(t),\dot\gamma(t))+\alpha\bigr]\,\d t
    \quad \text{ for all } P>0,
\]
where $\alpha$ is the Ma\~n\'e critical value, with the analogous
minimum over closed curves or closed configurations of integer duration
$P\ge 1$ in the time-periodic and discrete settings. When the Aubry set
contains neither a periodic orbit nor, in the autonomous setting, an
equilibrium, we have $c(P)>0$ for every admissible duration $P$, while
$\liminf_{P\to\infty}c(P)=0$. As illustrated in
Figure~\ref{fig:selection-comparison}, the discrete and time-periodic
problems fix the vertical intercept at zero and minimize the slope from
the origin over integer periods up to a cutoff $N$ as $N\to\infty$,
\[
    \lambda(N):=\min_{1\le P\le N}\frac{c(P)}{P}\longrightarrow 0,
\]
picking a shortest-period minimizer to prevent self-intersections.
In the autonomous setting, where periods vary continuously, minimizing
$c(P)/P$ on $[1,N]$ in the same way runs into a boundary difficulty: an
interior minimum would directly match the energy with the zero-action
level, but at the upper endpoint $P=N$ the duration derivative of
the mean critical action need not vanish, so free-time stationarity is
lost. To avoid an upper cutoff, we instead fix a small negative
slope $-(e-\alpha)$ as $e\downarrow\alpha$ and maximize the vertical
intercept of a lower supporting line,
\[
    \mu(e):=\min_{P\ge 1}\bigl\{c(P)+(e-\alpha)P\bigr\}\longrightarrow 0,
\]
where $c(P)+(e-\alpha)P$ is in fact the minimal $(L+e)$-action of a closed curve
of duration $P$. Coercivity as $P\to+\infty$ ensures that the minimum
is attained. Moreover, since $\mu(e)\to0$ and $c$
is positive and continuous, the minimizing period
$P(e)$ tends to infinity as $e\downarrow\alpha$.
In particular, it is an interior minimum for $e$
sufficiently close to $\alpha$. Free-time stationarity thus
sets the energy of the selected periodic extremal
$q$ equal to $e$. Because $\mu(e)>0$, however, its one-period action vanishes only
at the strictly lower level $a=e-\mu(e)/P(e)<e$.

To bridge the energy discrepancy $e-a>0$ in the autonomous setting, we
perturb both the system and the orbit $q$. Any potential preserving the
selected phase-space orbit is constant along its projection
$X:=q(\mathbb R)$ and shifts its energy and its zero-action level by
the same amount, so the discrepancy $e-a$ cannot be removed while
keeping the orbit fixed. On the other hand, local minimization of the
mean action for the unperturbed Lagrangian gives no uniform control of
the displacement, since the second variation of the total action need
not be coercive. We therefore first
perturb $L$ to $L+\psi$ by adding a small squared-distance penalty
$\psi$ proportional to $f_X$ around $X$. This makes $q$ a strict local
minimizer of $\mathcal I^{L+\psi,e}$ in the normal directions with
uniform coercivity, ensuring that the mean $(L+\psi+e)$-action over
nearby closed curves with variable time density attains a local minimum
in the interior of a tubular neighborhood of $X$. This local minimizer
is a nearby periodic extremal $\gamma$ of $L+\psi$ whose one-period
action vanishes at its own energy. This completes the selection of the
candidate periodic orbit in the autonomous setting. By contrast, in the
discrete and time-periodic settings the selected periodic orbit $\Gamma$
is never deformed.

This autonomous deformation raises a natural issue: as
$e\downarrow\alpha$, the period $P(e)\to\infty$ and the tubular
neighborhood around $X$ may become arbitrarily narrow, so one must
ensure that the locally minimizing orbit $\gamma$ stays inside this
tube. The supercritical minimization also provides the quantitative
separation needed here. The lower bound $\mu(e)$ on the $(L+e)$-action
of every closed curve of duration at least one gives a tubular
neighborhood around $X$ of radius $r(e)=c\,\mu(e)$ for a uniform
constant $c>0$. For a fixed coefficient of $f_X$, local mean-action
minimization gives a displacement bounded by $C\mu(e)/\sqrt{P(e)}$. Since
\[
    \frac{C\mu(e)/\sqrt{P(e)}}{r(e)}
    =\frac{C}{c\sqrt{P(e)}}\longrightarrow 0
    \quad \text{ as } e\downarrow\alpha,
\]
the deformed orbit $\gamma$ remains inside the shrinking tubular
neighborhood for $e$ sufficiently close to $\alpha$.

To vary a curve and its duration together,
the autonomous proof rewrites the $(L+a)$-action under a variable time
density $\d t=\rho(r)\,\d r$ using the free-time action density
\[
    G_a(q,v,\rho):=\rho\left[L\!\left(q,\frac{v}{\rho}\right)+a\right]
    \quad \text{ for all } \rho>0.
\]
Differentiating in $\rho$ gives
\[
    \partial_\rho G_a(q,v,\rho)
    =a-E_L\!\left(q,\frac{v}{\rho}\right),
    \qquad
    \partial_{\rho\rho}^2 G_a(q,v,\rho)
    =\frac{1}{\rho^3}D^2_{vv}L\!\left(q,\frac{v}{\rho}\right)[v,v],
\]
where $D^2_{vv}L$ denotes the fibre Hessian in velocity:
the first derivative links stationarity in duration to the energy, while
the second provides strict convexity in $\rho$ whenever
$v\ne 0$. This density
enters the autonomous proof in two places. In the energy--action
matching step, it turns local mean-action minimization into a
fixed-domain variational problem with a coercive second variation,
yielding a zero-action extremal at its own energy. In the hyperbolization step
along a nonconstant periodic orbit in the Aubry set, minimizing the
joint second variation over the time-density variation eliminates the
flow direction, as needed to establish hyperbolicity within the energy
level.

The distinction between the time structures also enters the finite-time
action comparison. Closing a competing path of duration $K$ with the
complementary orbit arc produces a closed path. In the discrete and
time-periodic settings, bounded-period minimality and the positive
action gap between distinct admissible durations rule out a cheaper
competitor. In the autonomous setting, the durations of the competing
path and the replaced orbit arc may approach each other. A compactness
argument then reduces the comparison to two nearby curves converging to
the same static arc, where uniform free-time local minimality replaces
the positive action gap.

\subsection{Time-periodic systems and twist maps}

Although the time-periodic and discrete settings share separated
durations and a similar finite-time comparison, neither of
Theorems~\ref{p:thm:main} and~\ref{d:tw:main} follows directly from the
other. Moser~\cite{Mos86} showed that smooth monotone twist maps of the
annulus can be realized as time-one maps of time-periodic fibrewise
convex Hamiltonian flows, and in higher dimensions Bialy and Polterovich
(see~\cite[Section~41]{Gol01}) obtained a similar suspension assuming
that the mixed Hessian $D_{12}S$ is symmetric and negative definite.
This symmetry is not required in~\textup{(S3)}, while Gol\'e's
suspension~\cite{Gol94} without symmetry does not ensure fibrewise
convexity. Conversely, the time-one map of a general time-periodic
Tonelli system need not be a twist map even when $M=\mathbb T^d$, and
the decomposition results of Gol\'e~\cite{Gol94,Gol01} yield
compositions of symplectic twist maps rather than a single one.

More importantly, even when a twist map admits a Tonelli suspension, the
available suspension results do not identify the two classes of
potential perturbations. A
time-periodic potential $f(q,t)$ perturbs the flow continuously over the
time circle, so the resulting change in the generating function of its
time-one map generally depends on both endpoints $\widetilde q$ and $\widetilde Q$. By
contrast, the perturbation $S(\widetilde q,\widetilde Q)+f(\widetilde q)$ in Theorem~\ref{d:tw:main}
precomposes
the twist map with a vertical shear. Moreover, allowing the potential in
Theorem~\ref{p:thm:main} to depend on time is essential: as shown in
Proposition~\ref{p:prop:spatial-only} of
Appendix~\ref{p:sec:spatial-only}, even on $M=\mathbb T$ there exist a
strongly complete time-periodic Tonelli Lagrangian $L$ and a $C^0$-open
ball of purely spatial potentials $f\in C^2(\mathbb T)$ for which
$\widetilde{\mathcal A}(L_f)$ is an invariant graph conjugate to an
irrational linear flow and contains no periodic orbit.

\subsection{Organization of the paper}

Section~\ref{sec:framework} sets up the common variational framework,
Section~\ref{sec:finite-time} establishes the finite-time closing
criterion, and Section~\ref{sec:fixed-closing} proves closing in the
discrete and time-periodic settings. Sections~\ref{a:sec:free-time}
and~\ref{a:sec:proof-closing} introduce the free-time variational
principles and prove closing in the autonomous setting.
Sections~\ref{sec:hyperbolicity} and~\ref{sec:stability} establish
isolation, hyperbolicity, and stability, completing the proofs of
Theorems~\ref{a:thm:main}, \ref{p:thm:main}, and~\ref{d:tw:main}, and
Section~\ref{sec:consequences} records their consequences. Finally,
Appendices~\ref{a:app:estimates}--\ref{a:app:free-time-proofs} collect
auxiliary technical ingredients and supplementary results used in the
main text, including $C^2$ potential estimates, a priori compactness and
semiconcavity, upper semicontinuity of the Aubry set, strong
completeness criteria, the spatial-perturbation counterexample,
variational criteria for hyperbolicity, and deferred proofs of the
free-time variational principles.

\section{Variational framework}\label{sec:framework}

\subsection{Tonelli Lagrangians}\label{a:subsec:setting}\label{a:sec:preliminaries}\label{p:subsec:setting}\label{p:sec:preliminaries}

Throughout this paper, $M$ denotes a closed connected smooth manifold
endowed with a smooth Riemannian metric $g$, and
$\mathbb T:=\mathbb R/\mathbb Z$. We consider autonomous Lagrangians
$L:TM\to\mathbb R$ and time-periodic Lagrangians
$L:TM\times\mathbb T\to\mathbb R$. Whenever a formula applies to both
settings, we write $L(q,v,\theta)$, with the time variable $\theta$
omitted in the autonomous setting.

Endow $M\times\mathbb T$ with the product Riemannian metric, still
denoted by $g$. Write $\nabla$ for the Levi--Civita connection of $g$,
and write $d_g$ for the Riemannian distance on $M$, also denoted by
$d_M$ when distinguished from the product distance on
$M\times\mathbb T$. All pointwise norms of vectors, covectors, and
tensors are induced by $g$, and we write $|\cdot|_g$ for the induced norm on
tangent vectors and covectors, so that $|v|_g:=\sqrt{g_q(v,v)}$ for
$q\in M$ and $v\in T_qM$. Denote the canonical projections by
\[
    \pi:TM\to M,\qquad
    \pi^*:T^*M\to M,\qquad
    \pi:TM\times\mathbb T\to M\times\mathbb T,
\]
with $\pi(q,v,\theta)=(q,\theta)$ in the time-periodic setting. For a
$C^2$ function $f$ on $M$ or on $M\times\mathbb T$, we set
\[
    \|f\|_{C^2}
    :=\sup|f|+\sup|\nabla f|_g+\sup\|\nabla^2 f\|_{\mathrm{op}},
\]
where $\nabla f$ is the Riemannian gradient, $\nabla^2 f$ is the
covariant Hessian, and $\|\cdot\|_{\mathrm{op}}$ denotes the operator
norm induced by $g$. On $M\times\mathbb T$, this norm controls
derivatives in both $q$ and $\theta$, including mixed derivatives.

A $C^2$ Lagrangian $L$ is called a \emph{Tonelli Lagrangian} if it
satisfies the following two assumptions:
\begin{enumerate}
\item[(L1)] \emph{Fibrewise convexity.}
The fibre Hessian $D_{vv}^2L(q,v,\theta)$ is positive definite at every
point:
\[
    D_{vv}^2L(q,v,\theta)[w,w]>0
    \quad \text{ for every } 0\ne w\in T_qM.
\]

\item[(L2)] \emph{Uniform superlinearity.}
For every $A>0$, there exists $B_A\ge 0$ such that
\[
    L(q,v,\theta)\ge A|v|_g-B_A
    \quad \text{ for all } (q,v,\theta).
\]
\end{enumerate}

The \emph{dual Tonelli Hamiltonian} is defined by
\[
    H_L(q,p,\theta)
    :=\sup_{v\in T_qM}\bigl\{p(v)-L(q,v,\theta)\bigr\}.
\]
By Legendre--Fenchel duality,
\[
    p(v)\le L(q,v,\theta)+H_L(q,p,\theta)
    \quad \text{ for all } (q,v,\theta) \text{ and } p\in T_q^*M,
\]
and the \emph{Fenchel equality}
\[
    p(v)=L(q,v,\theta)+H_L(q,p,\theta)
\]
holds if and only if
\[
    p=D_vL(q,v,\theta),
    \qquad\text{equivalently}\qquad
    v=D_pH_L(q,p,\theta).
\]
Under~\textup{(L1)} and~\textup{(L2)}, the \emph{Legendre transformation}
$\mathcal L_L(q,v):=\bigl(q,D_vL(q,v)\bigr)$ in the autonomous setting,
or $\mathcal L_L(q,v,\theta):=\bigl(q,D_vL(q,v,\theta),\theta\bigr)$ in
the time-periodic setting, is a global $C^1$ diffeomorphism
\[
    \mathcal L_L:TM\longrightarrow T^*M,
    \qquad\text{respectively}\qquad
    \mathcal L_L:TM\times\mathbb T\longrightarrow T^*M\times\mathbb T.
\]
Since $L$ is $C^2$, the dual Hamiltonian $H_L$ is $C^2$, and the
associated Hamiltonian vector field $X_{H_L}$ on $T^*M$ in the
autonomous setting, or the extended Hamiltonian vector field $X_{H_L}$
on $T^*M\times\mathbb T$ in the time-periodic setting, is of class
$C^1$. In local coordinates, the extended Hamiltonian equations in the
time-periodic setting are
\[
    \begin{cases}
    \dot q=D_pH_L(q,p,\theta),\\
    \dot p=-D_qH_L(q,p,\theta),\\
    \dot\theta=1,
    \end{cases}
\]
with $\theta$ and the last equation omitted in the autonomous setting.
Let $\Phi_t^L$ denote the $C^1$ local flow generated by $X_{H_L}$.
Because a $C^2$ Lagrangian does not directly define a $C^1$ vector field
on the tangent bundle, we define the \emph{Euler--Lagrange flow} via
Legendre conjugation by
\[
    \varphi_t^L:=\mathcal L_L^{-1}\circ\Phi_t^L\circ\mathcal L_L,
\]
which gives $\varphi_t^L$ the $C^1$ regularity needed for linearized
dynamics and hyperbolicity.

The \emph{energy function} of $L$ is defined by
\[
    E_L(q,v,\theta):=D_vL(q,v,\theta)[v]-L(q,v,\theta),
\]
so that $E_L=H_L\circ\mathcal L_L$ by the Fenchel equality. In the
autonomous setting, $E_L$ is conserved along trajectories. Since $H_L$
is uniformly superlinear and $\mathcal L_L$ is a homeomorphism, the
sublevel sets of $E_L=H_L\circ\mathcal L_L$ are compact, so both
$\varphi_t^L$ and $\Phi_t^L$ are automatically complete. In the
time-periodic setting, $E_L$ is not conserved in general, and
\textup{(L1)}--\textup{(L2)} alone do not prevent finite-time blowup of
$\varphi_t^L$. A time-periodic Tonelli Lagrangian $L$ is called
\emph{complete} if $\varphi_t^L$ is complete, which suffices for the
regularity of action minimizers below and provides the global weak KAM
framework \cite{Mather1991,Bernard2002Connecting,CISM2013}.

Following Ma\~n\'e's potential-perturbation setting \cite{Mane1996}, for
$f\in C^2(M)$ in the autonomous setting or $f\in C^2(M\times\mathbb T)$
in the time-periodic setting, we set
\[
    L_f:=L+f,\qquad H_f:=H_L-f,
\]
and write $\varphi_t^f:=\varphi_t^{L_f}$ and $\Phi_t^f:=\Phi_t^{L_f}$
for the corresponding flows. Since $f$ does not depend on $v$, all
perturbed Lagrangians $L_f$ share the same Legendre transformation
$\mathcal L_L$. In the autonomous setting, every $L_f$ is automatically
complete. To study perturbations across the entire space
$C^2(M\times\mathbb T)$ in the time-periodic setting, we impose the
following assumption on $L$:
\begin{enumerate}
\item[(L3)] \emph{Strong completeness.}
The Euler--Lagrange flow of $L+f$ is complete for every
$f\in C^2(M\times\mathbb T)$.
\end{enumerate}
A time-periodic Tonelli Lagrangian satisfying~\textup{(L3)} is called
\emph{strongly complete}.
Condition~\textup{(L3)} is the $C^2$ counterpart of the \emph{strong
Tonelli} condition of Bernard and Contreras \cite{BC2008}, which
requires completeness of $L+u$ for all $u\in C^\infty(M\times\mathbb T)$.
It is invariant under adding potentials in $C^2(M\times\mathbb T)$. Strong completeness is imposed to guarantee completeness
under potential perturbations. The variational framework
and the stability results require only completeness. As shown in
Appendix~\ref{p:sec:energy}, \textup{(L3)} holds for autonomous Tonelli
Lagrangians with time-periodic potentials, time-periodic mechanical and
magnetic systems, and higher-order kinetic systems.

In the time-periodic setting, when a $C^1$ curve $\gamma:I\to M$ is
parametrized by physical time $t\in I\subset\mathbb R$, its
\emph{space--time tangent lift} is
$t\mapsto(\gamma(t),\dot\gamma(t),t\bmod 1)\in TM\times\mathbb T$. A
$C^2$ curve $\gamma:I\to M$ is called an \emph{extremal} of $L$ if its
tangent lift $t\mapsto(\gamma(t),\dot\gamma(t))$ in the autonomous
setting, or its space--time tangent lift in the time-periodic setting,
is a trajectory of $\varphi_t^L$. In local coordinates $(q,v)$ on $TM$,
this is equivalent to the \emph{Euler--Lagrange equation}
\begin{equation}\label{p:eq:EL}\makeatletter\ltx@label{a:eq:EL}\makeatother
    \frac{\d}{\d t}\bigl(D_vL(\gamma(t),\dot\gamma(t),t)\bigr)
    =D_qL(\gamma(t),\dot\gamma(t),t),
\end{equation}
with the explicit time argument omitted in the autonomous setting. Along
an autonomous extremal $\gamma$, the function
$E_L(\gamma(t),\dot\gamma(t))$ takes a constant value, called the
\emph{energy} of $\gamma$.

We summarize the variational properties of extremals and action
minimizers on a compact interval $[t_1,t_2]$ \cite{Mather1991,Fathi2008},
omitting the explicit time argument $t$ in the autonomous setting.

\begin{proposition}[First variation and Tonelli's theorem]
\label{prop:tonelli}
Let $L$ be an autonomous or time-periodic $C^2$ Tonelli Lagrangian on
$M$, and let $t_1<t_2$.
\begin{enumerate}
\item[(i)] For every $C^1$ family
$\lambda\mapsto\gamma_\lambda\in C^1([t_1,t_2],M)$ through a $C^2$
extremal $\gamma=\gamma_0$ on $[t_1,t_2]$ with variation field
$U(t):=\left.\partial_\lambda\gamma_\lambda(t)\right|_{\lambda=0}$,
\begin{equation}\label{a:eq:endpoint-first-variation}\makeatletter\ltx@label{p:eq:endpoint-first-variation}\makeatother
    \left.\frac{\d}{\d\lambda}\right|_{\lambda=0}
    \int_{t_1}^{t_2} L\bigl(\gamma_\lambda(t),\dot\gamma_\lambda(t),t\bigr)\,\d t
    =\Bigl[D_vL\bigl(\gamma(t),\dot\gamma(t),t\bigr)[U(t)]\Bigr]_{t_1}^{t_2}.
\end{equation}
Conversely, every $C^1$ curve on $[t_1,t_2]$ whose first variation
vanishes under compactly supported variations in local charts is a $C^2$
extremal of $L$.

\item[(ii)] For any $q_1,q_2\in M$, the action functional
$\gamma\mapsto\int_{t_1}^{t_2}L(\gamma(t),\dot\gamma(t),t)\,\d t$
attains its finite minimum over all absolutely continuous curves
$\gamma:[t_1,t_2]\to M$ satisfying $\gamma(t_1)=q_1$ and
$\gamma(t_2)=q_2$.

\item[(iii)] If $\varphi_t^L$ is complete \textup{(}which holds
automatically in the autonomous setting\textup{)}, every such minimizing
curve is a $C^2$ extremal of $L$.
\end{enumerate}
\end{proposition}

\subsection{Exact symplectic twist maps}\label{d:subsec:setting}\label{d:tw:preliminaries}

Let $d\ge 1$, let $\Tor:=\RR^d/\ZZ^d$ carry the standard flat Riemannian
metric, and set $\mathbb A^d:=\Tor\times\RR^d$. Denote by
$\base:\RR^d\to\Tor$ the universal covering map and by
\[
    \pi:\mathbb A^d\to\Tor,
    \qquad \pi(q,p)=q,
\]
the canonical position projection. We denote spatial points on $\Tor$ by
$q,Q\in\Tor$ and their lifts to the covering space $\RR^d$ by
$\widetilde q,\widetilde Q\in\RR^d$, and we identify functions on $\Tor$
with their $\ZZ^d$-periodic lifts to $\RR^d$. The $C^2$ norm is taken
with respect to the flat metric.

We consider a $C^1$ exact symplectic diffeomorphism
$F:\mathbb A^d\to\mathbb A^d$ admitting a lift
$\widetilde F:\RR^d\times\RR^d\to\RR^d\times\RR^d$ with a $C^2$
generating function $S:\RR^d\times\RR^d\to\RR$ satisfying the following
assumptions:
\begin{enumerate}
 \item[(S1)] \emph{Diagonal periodicity.}
 For all $\widetilde q,\widetilde Q\in\RR^d$ and $k\in\ZZ^d$,
 \[
     S(\widetilde q+k,\widetilde Q+k)=S(\widetilde q,\widetilde Q).
 \]

 \item[(S2)] \emph{Generating equations.}
 For all $\widetilde q,p,\widetilde Q,P\in\RR^d$,
 $\widetilde F(\widetilde q,p)=(\widetilde Q,P)$ if and only if
 \[
     p=-D_1S(\widetilde q,\widetilde Q),
     \qquad
     P=D_2S(\widetilde q,\widetilde Q).
 \]

 \item[(S3)] \emph{Positive global twist.}
 For each $\widetilde q\in\RR^d$, the map
 $\widetilde Q\mapsto -D_1S(\widetilde q,\widetilde Q)$ is a global $C^1$
 diffeomorphism of $\RR^d$, and
 \[
     -\langle D_{12}S(\widetilde q,\widetilde Q)v,v\rangle > 0
     \quad \text{ for all } v\in\RR^d\setminus\{0\}.
 \]
\end{enumerate}

Here $D_{12}S$ denotes the derivative of $D_1S$ with respect to the
second variable, with transpose $D_{21}S$. Condition~\textup{(S3)}
requires neither symmetry of $D_{12}S$ nor a uniform positive lower
bound on its quadratic form. By
Lemma~\ref{lem:discrete-linear-lower-bound} in
Appendix~\ref{app:usc-discrete}, conditions~\textup{(S1)--(S3)}
nevertheless imply that $S$ is superlinear in
$\widetilde Q-\widetilde q$, that is,
\begin{equation}\label{eq:discrete-coercivity}
    \lim_{|\widetilde Q-\widetilde q|\to+\infty}
    \frac{S(\widetilde q,\widetilde Q)}{|\widetilde Q-\widetilde q|}=+\infty.
\end{equation}

For each potential $f\in C^2(\Tor)$, we consider the perturbed
generating function
\[
    S_f(\widetilde q,\widetilde Q)
    :=S(\widetilde q,\widetilde Q)+f(\widetilde q).
\]
Its associated map $F_f:\mathbb A^d\to\mathbb A^d$ is obtained from $F$
by precomposing with a vertical shear:
\begin{equation}\label{d:tw:kick}
    F_f=F\circ K_f,
    \qquad
    K_f(q,p):=\bigl(q,\,p+Df(q)\bigr).
\end{equation}
Since $f$ depends only on the initial position, $D_{12}S_f=D_{12}S$. In
particular, $S_f$ satisfies assumptions~\textup{(S1)--(S3)} for every
$f\in C^2(\Tor)$.

For $q,Q\in\Tor$, we define the one-step \emph{minimal action} by
\begin{equation}\label{eq:discrete-one-step}
    \widehat S(q,Q):=\min_{k\in\ZZ^d} S(\widetilde q,\widetilde Q+k),
\end{equation}
where $\widetilde q$ and $\widetilde Q$ are arbitrary lifts of $q$ and
$Q$, respectively. By diagonal periodicity~\textup{(S1)} and
superlinearity~\eqref{eq:discrete-coercivity}, this definition is
independent of the choice of lifts, the minimum is attained, and $\widehat S$
is locally the minimum of finitely many $C^2$ functions.

We say that a lift $(\widetilde q,\widetilde Q)$ of $(q,Q)$ realizes the
one-step minimal action, or realizes $\widehat S(q,Q)$, if
\[
    S(\widetilde q,\widetilde Q)=\widehat S(q,Q).
\]

For every potential $f\in C^2(\Tor)$, we have
\begin{equation}\label{eq:discrete-potential-action}
    \widehat{S_f}(q,Q)=\widehat S(q,Q)+f(q)
    \quad \text{ for all } q,Q\in\Tor.
\end{equation}

The following lemma plays the role of Tonelli regularity
(Proposition~\ref{prop:tonelli}\textup{(iii)}) in the discrete setting.

\begin{lemma}\label{lem:discrete-bridge}
Suppose that $q_-,q,q_+\in\Tor$ satisfy
\begin{equation}\label{eq:two-step-min}
    \widehat S(q_-,q)+\widehat S(q,q_+)
    =\min_{w\in\Tor}
    \bigl\{\widehat S(q_-,w)+\widehat S(w,q_+)\bigr\}.
\end{equation}
For every lift $\widetilde q$ of $q$, the lifts
$\widetilde q_-$ and $\widetilde q_+$ realizing the two
one-step minimal actions are unique.
Moreover, $\widehat S$ is $C^2$ near $(q_-,q)$ and $(q,q_+)$,
locally generates $F$ there, and satisfies
\[
    D_2\widehat S(q_-,q)+D_1\widehat S(q,q_+)=0.
\]

Consequently, every configuration $(q_i)_{i\in I}$ in $\Tor$,
where $I$ is an integer interval containing at least three points,
whose consecutive triples satisfy~\eqref{eq:two-step-min},
determines an orbit $(q_i,p_i)_{i\in I}$ of $F$, with
\[
    p_i=-D_1\widehat S(q_i,q_{i+1}),
    \qquad
    p_{i+1}=D_2\widehat S(q_i,q_{i+1})
\]
for every consecutive pair of indices in $I$.
\end{lemma}

\begin{proof}
Fix a lift $\widetilde q$ of $q$ and choose any lifts
$\widetilde q_-$ and $\widetilde q_+$ realizing the two
one-step minimal actions.
By~\eqref{eq:two-step-min}, the function
\[
    \widetilde w\longmapsto
    S(\widetilde q_-,\widetilde w)
    +S(\widetilde w,\widetilde q_+)
\]
attains its minimum at $\widetilde q$. Hence
\[
    D_2S(\widetilde q_-,\widetilde q)
    +D_1S(\widetilde q,\widetilde q_+)=0.
\]
Since this identity holds for every choice of realizing lifts,
fixing $\widetilde q_-$ determines $\widetilde q_+$ uniquely
by~\textup{(S3)}, while fixing $\widetilde q_+$ determines
$\widetilde q_-$ uniquely by~\textup{(S2)} and the
invertibility of $\widetilde F$.
Thus both realizing lifts are unique.

Since $\widehat S$ is locally the minimum of finitely many $C^2$
branches, uniqueness of the realizing lifts implies that
$\widehat S$ locally coincides with $S$ in lifted coordinates near
$(\widetilde q_-,\widetilde q)$ and
$(\widetilde q,\widetilde q_+)$.
The asserted regularity, local generating property, and
discrete Euler--Lagrange equation follow.

For a configuration satisfying~\eqref{eq:two-step-min}
at every interior index, the discrete Euler--Lagrange
equation ensures that the two definitions of $p_i$ agree
at each interior index.
The generating equations then give
\[
    F(q_i,p_i)=(q_{i+1},p_{i+1})
\]
for every consecutive pair of indices in $I$.
\end{proof}

\subsection{Paths and minimal action}\label{subsec:minimal-action}

Throughout Subsections~\ref{subsec:minimal-action}--\ref{subsec:zero-action},
we assume that the Euler--Lagrange flow $\varphi_t^L$ is complete in
the time-periodic setting.

In the three settings considered in this paper, the configuration space
is
\[
    \mathcal M=
    \begin{cases}
        M, & \text{in the autonomous setting},\\
        M\times\mathbb T, & \text{in the time-periodic setting},\\
        \Tor, & \text{in the discrete setting}.
    \end{cases}
\]
We write $d_g$ for the Riemannian distance on $\mathcal M$ and equip
each phase space with a fixed smooth Riemannian metric.

\begin{definition}[Paths and durations]\label{def:paths}
A \emph{path} is a map $\xi:I\to\mathcal M$, where $I$ is an interval of
$\RR$ in continuous time or an interval of $\ZZ$ in discrete time, of
the following form:
\begin{enumerate}
\item[(i)] In the autonomous setting, $\xi(t)=q(t)$, where $q:I\to M$ is
locally absolutely continuous.

\item[(ii)] In the time-periodic setting, $\xi(t)=(q(t),\theta(t))$,
where $q:I\to M$ is locally absolutely continuous and
\[
    \theta(t)-\theta(s)=t-s\pmod 1
    \qquad\text{for all }s,t\in I.
\]

\item[(iii)] In the discrete setting, $\xi(i)=q_i\in\Tor$ for every
$i\in I$. Such a path is also called a \emph{configuration}.
\end{enumerate}

For $s,t\in I$ with $s<t$, we call the restriction $\xi|_{[s,t]}$ a
\emph{segment} of $\xi$, where $[s,t]$ is understood as an integer
interval in discrete time.

A path defined on a compact interval $[s,t]$, with $s<t$, is called a
\emph{finite path}. Its \emph{duration} is $t-s$, and it \emph{joins}
$\xi(s)$ to $\xi(t)$. It is \emph{closed} if $\xi(s)=\xi(t)$.

A duration $\tau$ is called \emph{admissible} if it is a positive real
number in continuous time or a positive integer in discrete time. Two
points $x,y\in\mathcal M$ are called \emph{compatible with duration
$\tau$} if there exists a path of duration $\tau$ joining $x$ to $y$.
\end{definition}

In the autonomous and discrete settings, any two points of $\mathcal M$
are compatible with every admissible duration. In the time-periodic
setting, $x=(q,\theta)$ and $y=(r,\sigma)$ are compatible with duration
$\tau$ if and only if
\[
    \sigma=\theta+\tau\pmod 1.
\]
In particular, every closed path in the time-periodic or discrete
setting has integer duration. A path $\xi$ defined on $\RR$ in
continuous time or on $\ZZ$ in discrete time is called
\emph{$P$-periodic}, for an admissible duration $P$, if
$\xi(t+P)=\xi(t)$ for all $t$ in its domain.

\smallskip
\noindent\emph{Action.}
Let $\xi$ be a finite path defined on $[s,t]$ and let $a\in\RR$.

In continuous time, writing $q$ for the spatial component of $\xi$, we
define
\[
    \mathcal I^{L,a}(\xi)
    :=\int_s^t\bigl[L(q(r),\dot q(r),\theta(r))+a\bigr]\,\d r,
\]
which may take the value $+\infty$, where the time variable is omitted
in the autonomous setting. When an absolutely continuous curve
$\gamma:[t_1,t_2]\to M$ is parametrized by physical time $t$, we
identify it with the path $t\mapsto\gamma(t)$ in the autonomous setting
and $t\mapsto(\gamma(t),t\bmod 1)$ in the time-periodic setting, and
write $\mathcal I^{L,a}(\gamma)$ for its action.

In discrete time, we define
\[
    \mathcal I^{S,a}(\xi)
    :=\sum_{i=s}^{t-1}\bigl[\widehat S(q_i,q_{i+1})+a\bigr].
\]

Whenever no distinction between the underlying systems is needed, we
write $\mathcal I^a(\xi)$ for the corresponding action. The action is
additive under concatenation. For a periodic path, or the base
projection of a periodic orbit in phase space, its action refers to the
action over one period, unless a specific interval is indicated.

\smallskip
\noindent\emph{Minimal action.}
For every admissible duration $\tau$ and compatible endpoints
$x,y\in\mathcal M$, we define the \emph{minimal action} by
\[
    A_\tau^a(x,y):=\inf_\xi \mathcal I^a(\xi),
\]
where $\xi$ ranges over all paths of duration $\tau$ joining $x$ to $y$.
When the underlying system needs to be specified, we write $A_\tau^{L,a}$
in continuous time and $A_\tau^{S,a}$ in discrete time. In particular,
\[
    A_1^{S,a}(x,y)=\widehat S(x,y)+a.
\]

In continuous time, Proposition~\ref{prop:tonelli}\textup{(ii)--(iii)}
ensures that the infimum is attained and that the spatial component of
every minimizer, when parametrized by physical time, is a $C^2$ extremal
of $L$.
In discrete time, attainment follows from compactness of $\Tor$
and continuity of $\widehat S$, and Lemma~\ref{lem:discrete-bridge}
ensures that every minimizing configuration of duration at
least two defines an orbit segment of $F$.
The regularity properties of the minimal action are established
in Appendix~\ref{app:compact}.

In all three settings, we have
\[
    A_\tau^a(x,y)=A_\tau^0(x,y)+a\tau.
\]
In particular, minimizing paths of fixed duration are independent of
$a$.

\begin{lemma}[Dynamic programming principle]\label{lem:dynamic-programming}
For every $a\in\mathbb R$, all admissible durations $s,t$, and all
endpoints $x,z\in\mathcal M$ compatible with duration $s+t$,
\begin{equation}\label{eq:dynamic-programming}
    A_{s+t}^a(x,z)=\min_y\bigl\{A_s^a(x,y)+A_t^a(y,z)\bigr\},
\end{equation}
where the minimum runs over all $y\in\mathcal M$ such that $x,y$ are
compatible with duration $s$ and $y,z$ are compatible with duration $t$.
\end{lemma}

\subsection{Domination and Lax--Oleinik operators}\label{subsec:domination}

\begin{definition}\label{def:dominated}
A continuous function $u\in C^0(\mathcal M)$ is \emph{dominated} at
level $a\in\mathbb R$ if, for every admissible duration $s$ and every
pair of compatible endpoints $x,y\in\mathcal M$,
\begin{equation}\label{eq:domination-kernel}
    u(y)-u(x)\le A_s^a(x,y).
\end{equation}
We write $u\prec L+a$ in continuous time and $u\prec S+a$ in discrete
time.
\end{definition}

In all three settings, domination is equivalent to the pathwise
inequality
\begin{equation}\label{eq:domination-pathwise}
    u(\xi(t))-u(\xi(s))\le \mathcal I^a(\xi)
\end{equation}
for every finite path $\xi:[s,t]\to\mathcal M$. In discrete time, by
Lemma~\ref{lem:dynamic-programming}, this is further equivalent to the
one-step inequality
\begin{equation}\label{eq:domination-discrete}
    u(y)-u(x)\le \widehat S(x,y)+a
    \quad \text{ for all } x,y\in\Tor.
\end{equation}

\smallskip
\noindent\emph{Calibration.}
At a fixed action level $a\in\mathbb R$, the \emph{domination defect}
of $u\in C^0(\mathcal M)$ along a finite path $\xi:[s,t]\to\mathcal M$
is
\[
    D_u(\xi):=\mathcal I^a(\xi)-\bigl[u(\xi(t))-u(\xi(s))\bigr].
\]
In particular, $D_u(x,y)=\widehat S(x,y)+a-\bigl[u(y)-u(x)\bigr]$ on a
single pair $(x,y)\in\Tor\times\Tor$. When $u$ is dominated at level
$a$, its defect is nonnegative and additive under concatenation. A path
$\xi$ is \emph{calibrated by $u$} if $D_u(\xi|_{[s,t]})=0$ on every
finite segment $\xi|_{[s,t]}$. Since the defect is nonnegative, zero
defect on a finite path implies zero defect on every segment. In
particular, every calibrated path minimizes the action at fixed duration
and endpoints. Moreover, on any closed path, the increment of $u$
vanishes, so its action at level $a$ equals its defect and is therefore
nonnegative whenever a continuous dominated function exists at level
$a$.

\smallskip
\noindent\emph{Lax--Oleinik operators.}
For every admissible duration $s$ and extended-real function
$w:\mathcal M\to[-\infty,+\infty]$, we define the \emph{backward} and
\emph{forward Lax--Oleinik operators} by
\[
    T_s^{a,-}w(y):=\inf_x\bigl\{w(x)+A_s^a(x,y)\bigr\},
    \qquad
    T_s^{a,+}w(x):=\sup_y\bigl\{w(y)-A_s^a(x,y)\bigr\},
\]
where the infimum and supremum run over endpoints compatible with
duration $s$ and are understood in the extended-real sense. When the
system needs to be specified, we write $T_s^{L,a,\pm}$ or
$T_s^{S,a,\pm}$.

Both operators preserve order, and
Lemma~\ref{lem:dynamic-programming} gives the semigroup property
\[
    T_{s+t}^{a,\pm}=T_t^{a,\pm}\circ T_s^{a,\pm}
\]
for all admissible durations $s,t$. By
definition, a continuous function $u\in C^0(\mathcal M)$ is dominated at
level $a$ if and only if
\[
    T_s^{a,+}u\le u\le T_s^{a,-}u
\]
for every admissible duration $s$.

\smallskip
\noindent\emph{Critical value and critical subsolutions.}
The \emph{Ma\~n\'e critical value}, denoted $\alpha_L$ or $\alpha_S$,
is the infimum of all levels $a\in\mathbb R$ admitting a continuous
dominated function. When the background system is fixed, we write
$\alpha$ for its critical value and $\alpha_f$ for the critical value
of the perturbed system $L_f$ or $S_f$. A continuous function dominated
at the critical level is called a \emph{critical subsolution}.
The following existence and regularity properties of critical
subsolutions are standard. See \cite{Fathi2008,Bernard2007} in the
autonomous setting, \cite{CISM2013} in the time-periodic setting, and
\cite{GaribaldiThieullen2011,Zavidovique2025} in the discrete setting.

\begin{proposition}
\label{a:prop:subsolution-domination}
\begin{enumerate}
\item[(i)] 
In all three settings, the critical value $\alpha$ is finite and
attained: there exists a Lipschitz \emph{backward weak KAM solution}
$u\in C^0(\mathcal M)$ satisfying
\begin{equation}\label{d:tw:weak}
    u=T_s^{\alpha,-}u
    \quad \text{ for every admissible duration } s.
\end{equation}
In particular, $u$ is a Lipschitz critical subsolution.

\item[(ii)]
In the autonomous setting, there exists a critical subsolution
$u\in C^{1,1}(M)$ satisfying $u\prec L+\alpha_L$, and in particular
$H_L(q,\d u_q)\le\alpha_L$ for every $q\in M$.
\end{enumerate}
\end{proposition}

In all three settings, since a continuous dominated function exists at
the critical level $\alpha$, every closed path has nonnegative critical
action.

\subsection{Aubry sets}\label{a:subsec:wkam}\label{d:subsec:discrete-wkam}

\noindent\emph{Ma\~n\'e potential and Peierls barrier.}
In all three settings, the \emph{Ma\~n\'e potential} and the
\emph{Peierls barrier} at the critical level $\alpha$ are defined for
$x,y\in\mathcal M$ by
\[
    m(x,y):=\inf_s A_s^\alpha(x,y),
    \qquad
    h(x,y):=\liminf_{s\to+\infty} A_s^\alpha(x,y),
\]
where $s$ runs over all admissible durations compatible with $x$ and
$y$. When the system needs to be specified, we write $m_L,h_L$ or
$m_S,h_S$. Every critical subsolution $u$ satisfies
\[
    u(y)-u(x)\le m(x,y)\le h(x,y),
\]
whence $m(x,y)+m(y,x)\ge 0$. In all three settings, $m$ and $h$ are
finite on $\mathcal M\times\mathcal M$, and $h$ is Lipschitz on
$\mathcal M\times\mathcal M$. Moreover, $m$ is Lipschitz on
$\mathcal M\times\mathcal M$ in the autonomous and discrete settings.
See \cite{Fathi2008,GaribaldiThieullen2011,Zavidovique2025} and
Proposition~\ref{prop:endpoint-estimates}.

\smallskip
\noindent\emph{Static curves and Aubry sets.}
A path $\xi$ defined on $\RR$ in continuous time or on $\ZZ$ in discrete
time is called a \emph{static curve} if
\begin{equation}\label{eq:static-curve}
    \mathcal I^\alpha(\xi|_{[s,t]})
    =-m\bigl(\xi(t),\xi(s)\bigr)
    \qquad\text{for all }s<t.
\end{equation}
In continuous time, its spatial curve $q:\RR\to M$ when parametrized by
physical time is also called a static curve. In discrete time, a static
curve is also called a \emph{static configuration}.

Every critical subsolution $u$ calibrates every static curve. Indeed, on
every finite segment with endpoints $x,y\in\mathcal M$,
\[
    u(y)-u(x)
    \le \mathcal I^\alpha
    =-m(y,x)
    \le u(y)-u(x).
\]
In particular, every finite segment minimizes the action at fixed
duration and endpoints. By Proposition~\ref{prop:tonelli}\textup{(iii)}
in continuous time and Lemma~\ref{lem:discrete-bridge} in discrete time,
$\xi$ defines an orbit of the corresponding dynamical system. Writing
$q$ for the spatial component of $\xi$ in continuous time and
$\xi=(q_i)_{i\in\ZZ}$ in discrete time, we denote its \emph{phase-space
lift} by
\[
    z_\xi(t):=
    \begin{cases}
        (q(t),\dot q(t)),
            & \text{autonomous},\\
        (q(t),\dot q(t),\theta(t)),
            & \text{time-periodic},\\
        \bigl(q_t,-D_1\widehat S(q_t,q_{t+1})\bigr),
            & \text{discrete}.
    \end{cases}
\]
The \emph{lifted Aubry set} and the \emph{projected Aubry set} are
defined by
\[
    \widetilde{\mathcal A}
    :=\bigl\{z_\xi(t):\xi\text{ is static},\
                   t\in\operatorname{dom}\xi\bigr\},
    \qquad
    \mathcal A:=\pi(\widetilde{\mathcal A}).
\]
When the system needs to be specified, we write
$\widetilde{\mathcal A}(L)$ and $\mathcal A(L)$, or
$\widetilde{\mathcal A}(S)$ and $\mathcal A(S)$. When the background
system is fixed, we also write $\widetilde{\mathcal A}_f$ and
$\mathcal A_f$ for the Aubry sets of $L_f$ or $S_f$. By
Lemma~\ref{lem:discrete-bridge}, discrete static configurations
$(q_i)_{i\in\ZZ}$ in $\Tor$ correspond
bijectively up to $\ZZ^d$-translation to static configurations
$(\widetilde q_i)_{i\in\ZZ}$ for $S$ in $\RR^d$, with
$S(\widetilde q_i,\widetilde q_{i+1})=\widehat S(q_i,q_{i+1})$ and
$-D_1S(\widetilde q_i,\widetilde q_{i+1})=-D_1\widehat S(q_i,q_{i+1})$, so
$\widetilde{\mathcal A}(S)$ coincides with the Aubry set
of~\cite{GaribaldiThieullen2011}.

For items~\textup{(i)} and~\textup{(ii)} of the following
proposition, see \cite{ContrerasIturriaga1999,Fathi2008,Bernard2007} in
the autonomous setting, \cite{Bernard2002Connecting} in the
time-periodic setting, and \cite{GaribaldiThieullen2011,Zavidovique2025}
in the discrete setting. The autonomous references also
cover~\textup{(vi)}. We give direct proofs of~\textup{(iii)--(v)} in all
three settings.

\begin{proposition}[Properties of the Aubry set]
\label{a:prop:aubry}\label{p:prop:aubry}\label{prop:aubry-extra}\label{d:tw:graph}
\
\begin{enumerate}
\item[(i)] The lifted Aubry set $\widetilde{\mathcal A}$ is nonempty, compact, and
invariant under $\varphi_t^L$ or $F$, and the projection
$\pi:\widetilde{\mathcal A}\to\mathcal A$ is a bijection with Lipschitz
inverse.

\item[(ii)] The projected Aubry set is given by
\[
    \mathcal A=\bigl\{x\in\mathcal M:h(x,x)=0\bigr\},
\]
and $m(x,y)=h(x,y)$ whenever $x\in\mathcal A$ or $y\in\mathcal A$.

\item[(iii)] A map $\xi:\RR\to\mathcal M$ in continuous time, or
$\xi:\ZZ\to\mathcal M$ in discrete time, is a static curve if and only
if it is the locally uniform limit of a sequence of $P_j$-periodic paths
$\xi_j$ with $P_j\to\infty$ and
$\mathcal I^\alpha\bigl(\xi_j|_{[0,P_j]}\bigr)\to 0$, where the periods
$P_j$ need not be least periods. Consequently, a point $x\in\mathcal M$
belongs to $\mathcal A$ if and only if there exist $P_j$-periodic paths
$\xi_j$ with $P_j\to\infty$,
$\mathcal I^\alpha\bigl(\xi_j|_{[0,P_j]}\bigr)\to 0$, and
$\xi_j(0)\to x$.

\item[(iv)] Every critical subsolution calibrates every static curve.
Moreover, a finite path $\xi$ joining $x$ to $y$ in $\mathcal M$ is a
segment of a static curve if and only if
\[
    \mathcal I^\alpha(\xi)+m(y,x)=0.
\]

\item[(v)] For every critical subsolution $u$, every finite path
calibrated by $u$ and starting in $\mathcal A$ follows the unique Aubry
orbit through its initial point.

\item[(vi)] For an autonomous Tonelli Lagrangian $L$, we have
$\widetilde{\mathcal A}(L)\subset E_L^{-1}(\alpha_L)$ and
\[
    \mathcal L_L\bigl(\widetilde{\mathcal A}(L)\bigr)
    =\bigcap_u\bigl\{(q,\d u_q):q\in M,\ H_L(q,\d u_q)=\alpha_L\bigr\},
\]
where the intersection runs over all $C^1$ critical subsolutions
$u\prec L+\alpha_L$. Consequently, for every $C^{1,1}$ critical
subsolution $u$,
\[
    V_u(q):=D_pH_L(q,\d u_q)
\]
is a Lipschitz vector field on $M$ whose restriction
$V_u|_{\mathcal A(L)}$ is independent of $u$, and every static curve $q$
satisfies $\dot q=V_u(q)$.
\end{enumerate}
\end{proposition}

\begin{proof}[Proof of~\textup{(iii)--(v)}]
For~\textup{(iii)}, suppose first that $\xi_j$ are $P_j$-periodic paths
with $P_j\to\infty$,
$\epsilon_j:=\mathcal I^\alpha\bigl(\xi_j|_{[0,P_j]}\bigr)\to 0$, and
$\xi_j\to\xi$ locally uniformly. Fix $s<t$ (in $\RR$ or $\ZZ$) and write
$x_j:=\xi_j(s)\to x:=\xi(s)$ and $y_j:=\xi_j(t)\to y:=\xi(t)$. For $j$
large enough that $r_j:=P_j-(t-s)\ge 1$, the complementary segment
$\xi_j|_{[t,s+P_j]}$ joins $y_j$ to $x_j$ in duration $r_j$, so setting
$I_j:=\mathcal I^\alpha\bigl(\xi_j|_{[s,t]}\bigr)$ yields
\[
    I_j + A_{r_j}^\alpha(y_j,x_j)\le\epsilon_j.
\]
Choosing any critical subsolution $u$ gives
$A_{r_j}^\alpha(y_j,x_j)\ge u(x_j)-u(y_j)$, whence
$I_j\le\epsilon_j+u(y_j)-u(x_j)$ is bounded above. In continuous time,
the superlinearity and convexity of $L$ in the velocity variable imply
that the velocities of the spatial projections of $\xi_j|_{[s,t]}$ are
equi-integrable on $[s,t]$, so Tonelli's lower semicontinuity theorem
ensures that $\xi$ is absolutely continuous on $[s,t]$ and
$\mathcal I^\alpha\bigl(\xi|_{[s,t]}\bigr)\le\liminf_{j\to\infty}I_j$.
In discrete time, continuity of $\widehat S$ directly gives
$\mathcal I^\alpha\bigl(\xi|_{[s,t]}\bigr)=\lim_{j\to\infty}I_j$.
Moreover, in the time-periodic setting $P_j\in\ZZ$ by $P_j$-periodicity
in $M\times\mathbb T$, so $r_j=P_j-(t-s)$ is compatible with $(y,x)$ as
well as with $(y_j,x_j)$. Since $r_j\to\infty$,
Proposition~\ref{prop:endpoint-estimates}\textup{(i)} at $\tau=1$ gives
\[
    \bigl|A_{r_j}^\alpha(y_j,x_j)-A_{r_j}^\alpha(y,x)\bigr|
    \le C_1\bigl(d_g(y_j,y)+d_g(x_j,x)\bigr)
    \longrightarrow 0,
\]
and therefore
$\liminf_{j\to\infty}A_{r_j}^\alpha(y_j,x_j)
=\liminf_{j\to\infty}A_{r_j}^\alpha(y,x)\ge h(y,x)\ge m(y,x)$. Combining
these inequalities gives
\[
    0\le m(x,y)+m(y,x)
    \le\mathcal I^\alpha\bigl(\xi|_{[s,t]}\bigr)+m(y,x)
    \le\liminf_{j\to\infty}\bigl(I_j+A_{r_j}^\alpha(y_j,x_j)\bigr)
    \le\lim_{j\to\infty}\epsilon_j=0,
\]
so $\mathcal I^\alpha\bigl(\xi|_{[s,t]}\bigr)=-m(y,x)$ for all $s<t$,
and $\xi$ is static.

Conversely, suppose that $\xi$ is static. For each integer $j\ge 1$,
set $x_j:=\xi(-j)$ and $y_j:=\xi(j)$. By the definition of $m$, choose a
path $\eta_j$ from $y_j$ to $x_j$ of compatible duration $s_j>0$ such
that $\mathcal I^\alpha(\eta_j)\le m(y_j,x_j)+1/j$. Extending the
concatenation of $\xi|_{[-j,j]}$ and $\eta_j$ periodically with period
$P_j:=2j+s_j>2j$ produces $P_j$-periodic paths $\xi_j$ agreeing with
$\xi$ on $[-j,j]$, hence converging locally uniformly to $\xi$. By
\eqref{eq:static-curve} and the nonnegativity of the critical action on
closed paths,
$0\le\mathcal I^\alpha\bigl(\xi_j|_{[0,P_j]}\bigr)\le 1/j\to 0$. For the
characterization of $\mathcal A$, necessity follows immediately from the
static curve through $x\in\mathcal A$. For sufficiency, the bound
$0\le A_{P_j}^\alpha(\xi_j(0),\xi_j(0))
\le\mathcal I^\alpha\bigl(\xi_j|_{[0,P_j]}\bigr)\to 0$ together with
Proposition~\ref{prop:endpoint-estimates}\textup{(i)} at $\tau=1$ gives
$h(x,x)\le\liminf_{j\to\infty}A_{P_j}^\alpha(x,x)=0$, so
$x\in\mathcal A$ by~\textup{(ii)}.

We next prove~\textup{(v)}. Let $u$ be a critical subsolution, and let
$\eta$ be a finite path on $[0,T]$ calibrated by $u$ with
$x:=\eta(0)\in\mathcal A$. By~\textup{(i)}, there is a static curve
$\xi$ with $\xi(0)=x$, and, as shown above, $u$ calibrates $\xi$.
Concatenating $\xi|_{(-\infty,0]}$ with $\eta|_{[0,T]}$ produces a path
$\bar\eta$ calibrated by $u$, so every finite segment of $\bar\eta$
minimizes the critical action between its endpoints at fixed duration.
In continuous time, Proposition~\ref{prop:tonelli}\textup{(iii)} implies
that the spatial projection of $\bar\eta|_{[-1,T]}$, parametrized by
physical time, is a $C^2$ extremal of $L$. Because $\bar\eta$ agrees
with $\xi$ on $[-1,0]$, they have the same position and velocity at
$t=0$ (and the same time phase in the time-periodic setting), so
uniqueness for the Euler--Lagrange equation gives $\eta=\xi|_{[0,T]}$.
In discrete time, every consecutive triple of $\bar\eta$
satisfies~\eqref{eq:two-step-min}, so Lemma~\ref{lem:discrete-bridge}
implies that $\bar\eta|_{\{-1,\dots,T\}}$ determines an orbit of $F$
whose momentum at time $0$ is
$p_0=D_2\widehat S\bigl(\xi(-1),\xi(0)\bigr)$. Since this coincides with
the momentum of the Aubry orbit $z_\xi(0)$, the two orbits of $F$
coincide and $\eta=\xi|_{[0,T]}$.

Finally, for~\textup{(iv)}, calibration was proved above, and necessity
follows from~\eqref{eq:static-curve}. Conversely, let $\xi$ be a finite
path of duration $D>0$ joining $x$ to $y$ with
$\mathcal I^\alpha(\xi)+m(y,x)=0$. For each $j\ge 1$, appending a path
from $y$ to $x$ of critical action at most $m(y,x)+j^{-2}$ yields a
closed path from $x$ to $x$ of duration $D_j>D$ and critical action at
most $j^{-2}$. Repeating this loop $j$ times gives a closed path from
$x$ to $x$ of duration $P_j:=jD_j\ge jD\to\infty$ and critical action at
most $1/j$, so
$0\le h(x,x)\le\liminf_{j\to\infty}A_{P_j}^\alpha(x,x)\le 0$, and hence
$x\in\mathcal A$ by~\textup{(ii)}. Moreover, for any critical
subsolution $u$,
\[
    u(y)-u(x)\le\mathcal I^\alpha(\xi)=-m(y,x)\le u(y)-u(x),
\]
so $u$ calibrates $\xi$. By~\textup{(v)}, $\xi$ is a segment of the
static curve through $x$.
\end{proof}

\subsection{Closed paths of zero action}\label{subsec:zero-action}

The following criterion identifies both the critical value and an Aubry
orbit from the action of a closed path. Compare \cite{CFR2015} in the
autonomous setting.

\begin{proposition}
\label{prop:zero-action}\label{a:cor:zero-action-dominated-level}\label{p:cor:zero-action-dominated-level}\label{d:cor:zero-action-dominated-level}
Suppose that the system admits a continuous dominated function at
level $a\in\mathbb R$. If a closed path $\xi$ of duration $P$ satisfies
\[
    \mathcal I^a(\xi)=0,
\]
then $a=\alpha$, the $P$-periodic extension $\bar\xi$ of $\xi$ is
static, and its phase-space lift is a periodic orbit, or an equilibrium
in the autonomous setting, lying in $\widetilde{\mathcal A}$.
\end{proposition}

\begin{proof}
The existence of a continuous dominated function at level $a$ gives
$\alpha\le a$, while nonnegativity of the critical action on closed
paths gives
\[
    0\le \mathcal I^\alpha(\xi)=\mathcal I^a(\xi)+P(\alpha-a)=P(\alpha-a)\le 0,
\]
whence $a=\alpha$.

Every finite segment $\xi_0$ of the $P$-periodic extension $\bar\xi$,
with endpoints $x,y\in\mathcal M$, can be completed by a complementary
segment $\eta$ along $\bar\xi$ to a closed path consisting of finitely
many periods, which has zero critical action. Consequently,
\[
    0\le \mathcal I^\alpha(\xi_0)+m(y,x)
     \le \mathcal I^\alpha(\xi_0)+\mathcal I^\alpha(\eta)
     =0,
\]
so $\bar\xi$ is static, and its phase-space lift is a periodic orbit, or
an equilibrium in the autonomous setting, lying in
$\widetilde{\mathcal A}$.
\end{proof}

\subsection{Hyperbolicity}\label{subsec:hyperbolicity}

In each setting, hyperbolicity of a periodic orbit is defined through
the derivative of an appropriate return map. The choice of the return
map reflects the time structure of the system.

In the autonomous setting, periodic orbits are understood to be
nonconstant. Let $\Gamma\subset TM$ be a periodic orbit of the
Euler--Lagrange flow $\varphi_t^L$ of least period $P>0$, and let
$\Gamma^*:=\mathcal L_L(\Gamma)\subset H_L^{-1}(e)$ be its image under
the Legendre transformation. Since $\d H_L$ does not vanish on
$\Gamma^*$, the energy level $H_L^{-1}(e)$ is a $C^2$ hypersurface near
$\Gamma^*$. We call $\Gamma$ \emph{hyperbolic in its energy level} if,
for some and hence every $z_0\in\Gamma^*$, the derivative of the local
Poincar\'e return map of $\Phi_t^L$ on a transverse section inside
$H_L^{-1}(e)$ has no eigenvalues of modulus one. This agrees with the
standard definition via a continuous invariant splitting of
$\ker\d H_L$ along $\Gamma^*$ into exponentially contracting and
expanding subbundles together with $\mathbb R X_{H_L}$
\cite[\S\,17.4]{KatokHasselblatt1995}.

An equilibrium $(q_0,0)\in TM$ of $\varphi_t^L$ corresponds via
$\mathcal L_L$ to an equilibrium $z_0:=\mathcal L_L(q_0,0)\in T^*M$ of
$X_{H_L}$, characterized by $X_{H_L}(z_0)=0$, and is called
\emph{hyperbolic in the full phase space} if $D\Phi_1^L(z_0)$ has no
eigenvalues of modulus one.

In the time-periodic setting, because $\dot\theta=1$, an orbit of
$\varphi_t^L$ in $TM\times\mathbb T$ can close up only after a positive
integer period $P\in\mathbb N$. Let $\Gamma\subset TM\times\mathbb T$ be
a periodic orbit of $\varphi_t^L$ of least period $P\in\mathbb N$. We
call $\Gamma$ \emph{hyperbolic} if, for some and hence every
$\theta_0\in\mathbb T$, the derivative of the time-$P$ map of
$\varphi_t^L$ on the fixed time slice $TM\times\{\theta_0\}$ at a point
of $\Gamma\cap(TM\times\{\theta_0\})$ has no eigenvalues of modulus one.
In particular, if $t\mapsto(q_0,0,t\bmod 1)$ is an orbit of
$\varphi_t^L$ for some $q_0\in M$, then
$\{(q_0,0,\theta):\theta\in\mathbb T\}\subset TM\times\mathbb T$ counts
as a periodic orbit of period $1$.

In the discrete setting, let $\Gamma\subset\mathbb A^d$ be a periodic
orbit of $F$ of least period $P\ge 1$, including fixed points when
$P=1$. We call $\Gamma$ \emph{hyperbolic} if, for some and hence every
$z\in\Gamma$, the derivative $DF^P(z)$ has no eigenvalues of modulus
one.

\section{A finite-time closing principle}\label{sec:finite-time}\label{a:subsec:averaging}

In this section we establish a common closing principle for the three
variational settings introduced in Section~\ref{sec:framework}.

Let $\Gamma$ be a periodic orbit of the corresponding dynamical system,
of least period $P>0$, and set $X:=\pi(\Gamma)\subset\mathcal M$. In the
time-periodic and discrete settings, $P$ is a positive integer. Assume
that the restriction of $\pi$ to $\Gamma$ is injective and that, in
continuous time, $X$ is a $C^2$ embedded circle in $\mathcal M$.

Let $\xi$ be a $P$-periodic path in $\mathcal M$ with image $X$ obtained
by projecting a $P$-periodic trajectory parametrizing $\Gamma$ in
continuous time, or a $P$-periodic orbit $((q_i,p_i))_{i\in\ZZ}$ of $F$
parametrizing $\Gamma$ in discrete time, where we write $\xi(i)=q_i$ and
assume that $\widehat S$ is differentiable at each $(q_i,q_{i+1})$ with
$p_i=-D_1\widehat S(q_i,q_{i+1})$. Fix an action level $a\in\RR$ at which the
one-period action vanishes:
\[
    \mathcal I^a(\xi|_{[0,P]})=0.
\]
Since $\pi|_{\Gamma}$ is injective and the one-period action is zero,
there exists a continuous function $W:X\to\RR$, unique up to an additive
constant, such that
\begin{equation}\label{eq:orbit-action}
    W\bigl(\xi(t)\bigr)-W\bigl(\xi(s)\bigr)
    =\mathcal I^a(\xi|_{[s,t]})
    \quad \text{ for all } s<t,
\end{equation}
where $s,t\in\RR$ in continuous time and $s,t\in\ZZ$ in discrete time.

\begin{proposition}[Finite-time closing principle]
\label{cor:closing-criterion}\label{prop:closing-principle}
With $\Gamma$, $X$, $P$, $a$, and $W$ as above, assume in the
time-periodic setting that $L$ satisfies~\textup{(L3)}. Suppose that
\begin{equation}\label{eq:terminal}
    W(y)-W(x)\le A_{T+2}^a(x,y)
\end{equation}
for all $x,y\in X$ compatible with duration $T+2$, where $T>0$ in the
autonomous setting and $T\ge 1$ is an integer in the time-periodic and
discrete settings. Then there exist a constant $C>0$, depending only on
the underlying system and the Riemannian metric on $\mathcal M$, and a
potential $\kappa\in C^2(\mathcal M)$ such that $\Gamma$ remains a
periodic orbit of the perturbed system and
\[
\begin{gathered}
    \kappa\ge 0,\qquad
    \kappa|_X=\d\kappa|_X=0,\qquad
    \|\kappa\|_{C^2}\le\frac{C}{T},\qquad
    \alpha_\kappa=a,\qquad
    \Gamma\subset\widetilde{\mathcal A}_\kappa.
\end{gathered}
\]
Moreover, in the autonomous setting $C$ can be chosen uniformly for all
potential perturbations $L+\psi$ with $\|\psi\|_{C^2}\le 1$. In all
three settings, $C$ is independent of $\Gamma$, $P$, $a$, $W$, and $T$.
\end{proposition}

Subsections~\ref{subsec:orbit-data}--\ref{subsec:closing-criterion}
establish Proposition~\ref{cor:closing-criterion} through two main
estimates: a finite-time averaging estimate for the Lax--Oleinik
evolution and a uniform quadratic bound for the barrier function at unit
duration. Throughout Subsections~\ref{subsec:orbit-data}--\ref{subsec:barrier},
we retain $\Gamma$, $X$, $P$, $\xi$, $a$, and $W$ as above.

\subsection{Orbit data and Lax--Oleinik evolutions}\label{subsec:orbit-data}

Our goal is to extend the orbit data $W$ to a continuous function $v$ on
$\mathcal M$ which is dominated at level $a$ after adding a small
nonnegative potential $\kappa$ satisfying
\[
    \kappa|_X=0,\qquad \d\kappa|_X=0.
\]
These conditions ensure that both the orbit $\Gamma$ and its one-period
action are preserved.

Write $d_X(w):=\operatorname{dist}_g(w,X)$, where $g$ denotes the
Riemannian metric on $\mathcal M$ from Section~\ref{sec:framework}. By
Taylor's formula along a minimizing geodesic from a nearest point of
$X$, every such potential satisfies
\[
    0\le\kappa(w)
    \le\frac12\Bigl(
        \sup_{\mathcal M}\|\nabla^2\kappa\|_{\mathrm{op}}
    \Bigr)d_X(w)^2.
\]
Consequently, any violation of the domination inequality for $v$ at
level $a$ must be controlled on the quadratic scale $d_X^2$ with a small
coefficient.

\smallskip
\noindent\emph{Lax--Oleinik evolutions.}
We encode the orbit data $W$ as extended-real-valued initial functions
on $\mathcal M$ by setting
\[
    U_0(w):=
    \begin{cases}
        W(w),&w\in X,\\
        +\infty,&w\notin X,
    \end{cases}
    \qquad
    V_0(w):=
    \begin{cases}
        W(w),&w\in X,\\
        -\infty,&w\notin X.
    \end{cases}
\]
For every admissible duration $s$, define
\begin{equation}\label{eq:incoming}
\begin{aligned}
    U_s(w)
    &:=(T_s^{a,-}U_0)(w)
      =\min_{x\in X}\{W(x)+A_s^a(x,w)\},\\
    V_s(w)
    &:=(T_s^{a,+}V_0)(w)
      =\max_{y\in X}\{W(y)-A_s^a(w,y)\},
\end{aligned}
\end{equation}
where the endpoints in the minimum and maximum are required to be
compatible with duration $s$.

In all three settings, these functions are finite and continuous on
$\mathcal M$. In the autonomous and discrete settings, this follows from
compactness of $X$ and continuity of the minimal action. In the time-periodic setting, the projection
$X\to\mathbb T$ is a finite covering, so the
extrema in \eqref{eq:incoming} are locally extrema
of finitely many continuous functions.
Moreover, in continuous time, the maps
\[
    (s,w)\longmapsto U_s(w),\qquad
    (s,w)\longmapsto V_s(w)
\]
are jointly continuous on $(0,+\infty)\times\mathcal M$.

\subsection{Finite-time averaging}

We first record a general pathwise averaging estimate.

\begin{lemma}\label{a:lem:boundary}
Let $Y$ be a compact metric space.
\begin{enumerate}
\item[(i)] \emph{Discrete time.} Let $T\ge 1$ be an integer and
$B_1,\ldots,B_{T+1}\in C^0(Y)$. Define
\[
    v(y):=\frac1T\sum_{r=1}^{T}B_r(y).
\]
Let $x,y\in Y$ and $g\in\RR$. Suppose that $B_r(y)-B_{r+1}(x)\le g$ for
all $1\le r\le T$. Then
\[
    v(y)-v(x)\le g+\frac{(B_{T+1}-B_1)(x)}{T}.
\]

\item[(ii)] \emph{Continuous time.} Let $s_0<s_1$, set $T=s_1-s_0$, and
suppose that $(s,y)\mapsto B_s(y)$ is continuous on a neighborhood
of $[s_0,s_1]\times Y$. Define
\[
    v(y):=\frac1T\int_{s_0}^{s_1}B_s(y)\,\d s.
\]
Let $x:[t_1,t_2]\to Y$ be a continuous path and $g\in L^1([t_1,t_2])$.
Suppose that there is an $h_0>0$ such that for every $s\in[s_0,s_1]$
and every subinterval $[t,t+h]\subset[t_1,t_2]$ with $0<h\le h_0$,
\[
    B_s(x(t+h))-B_{s+h}(x(t))\le\int_t^{t+h}g(r)\,\d r .
\]
Then
\[
    v(x(t_2))-v(x(t_1))\le
    \int_{t_1}^{t_2}\left[g(r)
    +\frac{(B_{s_1}-B_{s_0})(x(r))}{T}\right]\d r .
\]
\end{enumerate}
\end{lemma}

\begin{proof}
For~\textup{(i)}, we have
\[
    v(y)-v(x)
    =\frac1T\sum_{r=1}^{T}\bigl[B_r(y)-B_{r+1}(x)\bigr]
     +\frac{(B_{T+1}-B_1)(x)}{T}
    \le g+\frac{(B_{T+1}-B_1)(x)}{T}.
\]

For~\textup{(ii)}, shrink $h_0$ if necessary so that $B$ is defined on
$[s_0,s_1+h_0]\times Y$. Integrating the assumed inequality in $s$,
dividing by $T$, and shifting the integration variable gives
\begin{align*}
 v(x(t+h))-v(x(t))
 \le \int_t^{t+h}g(r)\,\d r +\frac1T\int_0^h
    \bigl[B_{s_1+r}(x(t))-B_{s_0+r}(x(t))\bigr]\,\d r .
\end{align*}
Let $\omega$ be a modulus of continuity in $s$ for $B_s(y)$ on this
compact set, uniform in $y$. The last term is bounded above by
$h(B_{s_1}-B_{s_0})(x(t))/T+2h\omega(h)/T$. Partition $[t_1,t_2]$ into
subintervals of equal length $h\le h_0$ and sum. The left-hand side sums
to $v(x(t_2))-v(x(t_1))$, the integrals of $g$ add up to
$\int_{t_1}^{t_2} g(r)\,\d r$, and the total error is at most
$2(t_2-t_1)\omega(h)/T$. Since $(B_{s_1}-B_{s_0})\circ x$ is continuous,
its left-endpoint sums converge to its integral as $h\downarrow0$. This
proves~\textup{(ii)}.
\end{proof}

\begin{remark}[Hamilton--Jacobi interpretation]
\label{a:rem:boundary-hamilton-jacobi}
In the autonomous setting, take $Y=M$ and suppose that $(s,x)\mapsto B_s(x)$ is $C^1$.
Assume that the short-time inequality holds along every $C^1$ curve
$q$ with $g(t)=L(q(t),\dot q(t))+a$.
The short-time path inequality in Lemma~\ref{a:lem:boundary}\textup{(ii)}
has the infinitesimal form
\[
    -\partial_s B_s(x)+H_L(x,\d(B_s)_x)\le a .
\]
Indeed, applying the short-time inequality to a $C^1$ curve $q$
with $q(0)=x$ and $\dot q(0)=w$, dividing by $h$, and letting
$h\downarrow 0$ gives
\[
    -\partial_s B_s(x)+\d(B_s)_x[w]\le L(x,w)+a .
\]
Taking the supremum over $w\in T_xM$ gives the stated inequality.

Averaging in $s$ and using the convexity of $H_L(x,\cdot)$ gives
\[
    H_L(x,\d v_x)
    \le \frac1T\int_{s_0}^{s_1}H_L(x,\d(B_s)_x)\,\d s
    \le a+\frac1T\int_{s_0}^{s_1}\partial_s B_s(x)\,\d s
    =a+\frac{(B_{s_1}-B_{s_0})(x)}{T}.
\]
This stationary Hamilton--Jacobi inequality is the infinitesimal
form of the conclusion $v\prec L+a+(B_{s_1}-B_{s_0})/T$.
\end{remark}

\begin{proposition}[Finite-time averaging]\label{thm:averaging}
Define $U_s,V_s$ by~\eqref{eq:incoming}, and suppose
that~\eqref{eq:terminal} holds for all $x,y\in X$ compatible with
duration $T+2$, where $T>0$ in the autonomous setting and $T\ge 1$ is an
integer in the time-periodic and discrete settings. Then the following
hold.
\begin{enumerate}
\item[(i)] $U_s$ is nonincreasing and $V_s$ is nondecreasing across
admissible durations $s$, and
\[
    U_s|_X=V_s|_X=W \quad \text{ for all } s\le T+2,\qquad
    V_\tau\le U_s \quad \text{ for all } s+\tau\le T+2.
\]
In particular,
\begin{equation}\label{eq:short}
    W(y)-W(x)\le A_s^a(x,y)
\end{equation}
for every admissible duration $s\le T+2$ and all $x,y\in X$ compatible
with duration $s$.

\item[(ii)] Define
\[
    v:=\frac1T\sum_{r=1}^T V_r
    \quad \text{ in discrete time},\qquad
    v:=\frac1T\int_1^{T+1}V_s\,\d s
    \quad \text{ in continuous time},
\]
and define the \emph{barrier function} by
\begin{equation}\label{eq:barrierdef}
    R(w):=U_1(w)-V_1(w)
         =\min_{x,y\in X}\bigl\{W(x)+A_1^a(x,w)+A_1^a(w,y)-W(y)\bigr\},
\end{equation}
where the pairs $x,w$ and $w,y$ are compatible with duration $1$.
Then $v,R\in C^0(\mathcal M)$, $v|_X=W$, $R\ge 0$, and
$R|_X=0$. In discrete time,
\begin{equation}\label{d:tw:average}
    v(y)-v(x)
    \le \widehat S(x,y)+a+\frac{R(x)}{T}
    \qquad\text{for all }x,y\in\Tor.
\end{equation}
In continuous time,
\begin{equation}\label{eq:continuous-average}
    v(\eta(t_2))-v(\eta(t_1))
    \le \mathcal I^{L,a}(\eta)
        +\frac1T\int_{t_1}^{t_2} R(\eta(t))\,\d t
\end{equation}
for every finite path $\eta:[t_1,t_2]\to\mathcal M$.
In both cases, $v$ satisfies the pathwise domination
inequality at level $a$ with the additional potential $R/T$.
\end{enumerate}
\end{proposition}

\begin{proof}
Set $K:=T+2$.

\smallskip
\noindent\emph{\textbf{Step 1. Monotonicity of the evolutions.}}
For every admissible duration $h$ and every $w=\xi(t)\in X$, testing
$U_h(w)$ with the backward orbit segment $\xi|_{[t-h,t]}$ and testing
$V_h(w)$ with the forward orbit segment $\xi|_{[t,t+h]}$ gives
$U_h(w)\le W(w)\le V_h(w)$ by~\eqref{eq:orbit-action}. Since
$U_0=+\infty$ and $V_0=-\infty$ outside $X$, we obtain
$T_h^{a,-}U_0\le U_0$ and $T_h^{a,+}V_0\ge V_0$. By the semigroup
property and order preservation,
\[
    U_{s+h}=T_s^{a,-}(T_h^{a,-}U_0)\le U_s,\qquad
    V_{s+h}=T_s^{a,+}(T_h^{a,+}V_0)\ge V_s
\]
for all admissible durations $s,h$.

\smallskip
\noindent\emph{\textbf{Step 2. Values on $X$ and comparison of $V_\tau$ with $U_s$.}}
Hypothesis~\eqref{eq:terminal} gives the reverse inequalities
$U_K|_X\ge W\ge V_K|_X$. Together with Step~1, for every admissible
duration $s\le K$ we obtain
\[
    W\le U_K|_X\le U_s|_X\le W,\qquad
    W\le V_s|_X\le V_K|_X\le W,
\]
so $U_s|_X=V_s|_X=W$, which implies~\eqref{eq:short}. Moreover, if
$s,\tau$ are admissible durations with $s+\tau\le K$, then for every
$w\in\mathcal M$ and every $y\in X$ compatible with duration $\tau$
from $w$, the semigroup identity $U_{s+\tau}=T_\tau^{a,-}U_s$ yields
\[
    W(y)=U_{s+\tau}(y)\le U_s(w)+A_\tau^a(w,y).
\]
Rearranging and taking the maximum over $y\in X$ gives
$V_\tau(w)\le U_s(w)$. In particular, $V_{T+1}\le U_1$ and
$R=U_1-V_1\ge 0$ with $R|_X=0$.

\smallskip
\noindent\emph{\textbf{Step 3. Averaging and the endpoint error.}}
Part~\textup{(i)} and the continuity of $U_s,V_s$ established in
Subsection~\ref{subsec:orbit-data} give $v,R\in C^0(\mathcal M)$,
$v|_X=W$, $R\ge 0$, and $R|_X=0$. For all admissible durations $s,h$ and
all $x,y\in\mathcal M$ compatible with duration $h$, the semigroup
identity $V_{s+h}=T_h^{a,+}V_s$ yields
\[
    V_s(y)-V_{s+h}(x)\le A_h^a(x,y).
\]

In discrete time, taking $h=1$ gives
$V_r(y)-V_{r+1}(x)\le \widehat S(x,y)+a$ for all $1\le r\le T$ and
$x,y\in\Tor$. Applying Lemma~\ref{a:lem:boundary}\textup{(i)} with
$B_r=V_r$ and $g=\widehat S(x,y)+a$, and using $V_{T+1}\le U_1$, yields
\[
    v(y)-v(x)
    \le \widehat S(x,y)+a+\frac{(V_{T+1}-V_1)(x)}{T}
    \le \widehat S(x,y)+a+\frac{R(x)}{T},
\]
proving~\eqref{d:tw:average}.

In continuous time, let $\eta:[t_1,t_2]\to\mathcal M$ be a finite path
with spatial component $q$. The case $\mathcal I^{L,a}(\eta)=+\infty$
is immediate, so assume that $\eta$ has finite action. Set
$g(r):=L(q(r),\dot q(r),\theta(r))+a$, omitting the time variable in the
autonomous setting. For $s\in[1,T+1]$ and $[t,t+h]\subset[t_1,t_2]$,
$V_s(y)-V_{s+h}(x)\le A_h^a(x,y)$ gives
\[
    V_s\bigl(\eta(t+h)\bigr)-V_{s+h}\bigl(\eta(t)\bigr)
    \le A_h^a\bigl(\eta(t),\eta(t+h)\bigr)
    \le \int_t^{t+h}g(r)\,\d r.
\]
Applying Lemma~\ref{a:lem:boundary}\textup{(ii)} with $B_s=V_s$ on
$[1,T+1]$ and using $V_{T+1}\le U_1$ gives
\[
    v\bigl(\eta(t_2)\bigr)-v\bigl(\eta(t_1)\bigr)
    \le \int_{t_1}^{t_2}
        \left[g(r)+\frac{(V_{T+1}-V_1)(\eta(r))}{T}\right]\d r
    \le \mathcal I^{L,a}(\eta)
        +\frac1T\int_{t_1}^{t_2}R\bigl(\eta(r)\bigr)\,\d r,
\]
proving~\eqref{eq:continuous-average}.
\end{proof}

\subsection{Quadratic bound for the barrier}\label{subsec:barrier}

Averaging leaves only $(V_{T+1}-V_1)/T$ between the two endpoints of the
averaging interval, and the extra two units of duration
in~\eqref{eq:terminal} ensure $V_{T+1}\le U_1$ at $K=T+2$, bounding the
error in the domination inequality by $R/T$. We next establish a uniform
quadratic upper bound for the barrier function $R$.

\begin{lemma}[Uniform quadratic bound]
\label{lem:barrier}\label{a:lem:barrier}\label{a:prop:quadratic}\label{p:lem:barrier}\label{p:lem:quadratic}\label{d:tw:barrier}
Under the hypotheses of Proposition~\ref{thm:averaging}, there exists a
constant $C_0>0$, depending only on the underlying system and the
Riemannian metric on $\mathcal M$, such that
\begin{equation}\label{eq:quadratic-barrier}
    0\le R(w)\le C_0\,d_X(w)^2
    \quad \text{ for all } w\in\mathcal M.
\end{equation}
In the autonomous setting, $C_0$ can be chosen uniformly for all
potential perturbations $L+\psi$ with $\|\psi\|_{C^2}\le 1$. In
particular, $C_0$ is independent of $\Gamma$, $P$, $a$, $W$, and $T$.
\end{lemma}

\begin{proof}
By Proposition~\ref{a:prop:lo-uniform-regularization}\textup{(ii)} at
$\tau=1$, $U_1$ and $-V_1$ are spatially $C_1$-semiconcave, with $C_1$
uniform across $\|\psi\|_{C^2}\le 1$ in the autonomous setting, so
$R=U_1-V_1$ is spatially $2C_1$-semiconcave. Since $R\ge 0$ and
$R|_X=0$ by Proposition~\ref{thm:averaging}\textup{(ii)},
Lemma~\ref{a:lem:semiconcave-quadratic} gives~\eqref{eq:quadratic-barrier}
with $C_0:=C_1$ in the autonomous and discrete settings, and
\[
    0\le R(q,\theta)\le C_1 d_M(q,X_\theta)^2
\]
in the time-periodic setting, where
$X_\theta:=\{r\in M:(r,\theta)\in X\}$.

In the latter case, by~\eqref{eq:orbit-action} and~\eqref{eq:short},
every unit-time arc of $\Gamma$ minimizes the action, so its spatial
speed is bounded by $B_1$ by Proposition~\ref{p:lem:compact}. Following
the projected orbit from any $(r,\sigma)\in X$ to the time slice
$M\times\{\theta\}$ gives
\[
    d_M(q,X_\theta)
    \le d_M(q,r)+B_1 d_{\mathbb T}(\theta,\sigma)
    \le (1+B_1)d_g((q,\theta),(r,\sigma)).
\]
Taking the infimum over $(r,\sigma)\in X$ yields
\[
    d_M(q,X_\theta)\le (1+B_1)d_X(q,\theta),
\]
and hence~\eqref{eq:quadratic-barrier} holds with
$C_0:=C_1(1+B_1)^2$.
\end{proof}

Combining Proposition~\ref{thm:averaging}\textup{(ii)}
with Lemma~\ref{lem:barrier}, we obtain
\[
    0\le \frac{R}{T}\le \frac{C_0}{T}\,d_X^2.
\]
The long averaging duration $T$ controls the $C^2$ size of the
perturbation, while evaluating the barrier function
$R=U_1-V_1$ at unit duration keeps the quadratic-bound constant $C_0$
independent of $T$ and of the period $P$. The quadratic bound allows the error to be absorbed
by a potential vanishing to first order along $X$.

\subsection{Proof of the closing principle}\label{subsec:closing-criterion}

\begin{proof}[Proof of Proposition~\ref{cor:closing-criterion}]
Let $C_0>0$ be the constant from Lemma~\ref{lem:barrier}, and let
$f_X\in C^2(\mathcal M)$ and $C_{\mathcal M}\ge 1$ be given by
Lemma~\ref{a:lem:majorant} applied on $(\mathcal M,g)$. Set
\[
    \kappa:=\frac{C_0}{T}\,f_X,\qquad
    C:=C_0 C_{\mathcal M}.
\]
Then $\kappa\ge 0$, $\kappa|_X=\d\kappa|_X=0$, and
$\|\kappa\|_{C^2}\le C/T$. In the time-periodic setting,~\textup{(L3)}
ensures that $L_\kappa$ is complete.

Since $f_X\ge d_X^2$, Lemma~\ref{lem:barrier} gives $R/T\le\kappa$ on
$\mathcal M$. In continuous time,~\eqref{eq:continuous-average} yields
\[
    v(\eta(t_2))-v(\eta(t_1))
    \le \mathcal I^{L,a}(\eta)
        +\int_{t_1}^{t_2}\kappa(\eta(t))\,\d t
    =\mathcal I^{L_\kappa,a}(\eta)
\]
for every finite path $\eta:[t_1,t_2]\to\mathcal M$, so
$v\prec L_\kappa+a$. In discrete time,~\eqref{d:tw:average}
and~\eqref{eq:discrete-potential-action} yield
\[
    v(y)-v(x)
    \le \widehat S(x,y)+a+\kappa(x)
    =\widehat{S_\kappa}(x,y)+a
    \quad \text{ for all } x,y\in\Tor,
\]
so $v\prec S_\kappa+a$.

Since $\kappa|_X=0$, the one-period action of $\xi$
at level $a$ remains zero under the perturbation.
Proposition~\ref{prop:zero-action} therefore gives
$\alpha_\kappa=a$ and shows that $\xi$ is static
for the perturbed system.

Its phase-space lift remains unchanged.
This is immediate in continuous time, while in discrete
time,~\eqref{eq:discrete-potential-action} and
$\d\kappa|_X=0$ give
\[
    -D_1\widehat{S_\kappa}(q_i,q_{i+1})
    =-D_1\widehat S(q_i,q_{i+1})-D\kappa(q_i)
    =p_i.
\]
Hence $\Gamma\subset\widetilde{\mathcal A}_\kappa$
in all three settings.\end{proof}

The decoupling of the averaging duration $T$ from the geometry of $X$
relies on the $C^2$ estimates used here. The potentials $f_X$ from
Lemma~\ref{a:lem:majorant} have $C^2$ norms bounded independently of
the tubular radius $r$ of $X$, whereas higher derivatives of
majorants of $d_X^2$ at scale $r$ typically grow as negative powers of
$r$ (such as $r^{-1}$ for third derivatives). Because the tubular radius
of the selected periodic orbit may shrink to zero, the present argument
does not directly yield $C^3$-small closing perturbations.

\section{Closing in discrete and time-periodic systems}\label{sec:fixed-closing}\label{d:tw:closingproof}\label{p:sec:closing}

\begin{proposition}[Closing]
\label{d:tw:closing}
Let $S:\RR^d\times\RR^d\to\RR$ be a $C^2$ generating function of an
exact symplectic twist map $F:\mathbb A^d\to\mathbb A^d$
satisfying~\textup{(S1)--(S3)}. For every $\varepsilon>0$, there exists
$f\in C^2(\Tor)$ satisfying
\[
    f\ge 0 \quad\text{and}\quad \|f\|_{C^2}<\varepsilon
\]
such that $\widetilde{\mathcal A}(S_f)$ contains a periodic orbit.
\end{proposition}

\begin{proposition}[Closing]
\label{p:prop:closing}
Let $M$ be a closed connected smooth manifold, and let
$L:TM\times\mathbb T\to\mathbb R$ be a time-periodic $C^2$
Tonelli Lagrangian satisfying \textup{(L1)--(L3)}. For every
$\varepsilon>0$, there exists $f\in C^2(M\times\mathbb T)$ satisfying
\[
    f\ge 0 \quad\text{and}\quad \|f\|_{C^2}<\varepsilon
\]
such that $\widetilde{\mathcal A}(L_f)$ contains a periodic orbit.
\end{proposition}

When $\widetilde{\mathcal A}$ already contains a periodic orbit, both
propositions hold with $f=0$. Assuming henceforth that
$\widetilde{\mathcal A}$ contains no periodic orbit, we first select a
sequence of periodic orbits $\Gamma_j$ of minimal mean critical action
approaching $\widetilde{\mathcal A}$ in
Subsection~\ref{subsec:orbit-selection}, then verify the finite-time
comparison~\eqref{eq:terminal} at any prescribed integer duration $K=T+2$
for all sufficiently large $j$ in
Subsection~\ref{subsec:finite-comparison}, and finally apply
Proposition~\ref{cor:closing-criterion}.

For every phase point $z$, we denote the projected orbit through $z$ by
\[
    \eta_z(t):=
    \begin{cases}
        \pi\varphi_t^L(z), & \text{time-periodic},\\
        \pi F^t(z), & \text{discrete}.
    \end{cases}
\]

\subsection{Selection of periodic orbits}
\label{subsec:orbit-selection}\label{d:sec:tw-select}\label{p:sec:select}\label{d:subsec:tw-parameters}\label{p:subsec:closing-parameters}

Write $\alpha:=\alpha_S$ in the discrete setting and $\alpha:=\alpha_L$ in
the time-periodic setting. For each integer $P\ge 1$, define the minimal
critical action of a closed path of duration $P$ in $\mathcal M$ by
\[
    c(P):=\min_{x\in\mathcal M} A_P^\alpha(x,x).
\]
By compactness of $\mathcal M$, continuity of $A_P^\alpha$ on compatible
endpoints from Proposition~\ref{prop:endpoint-estimates}, and
Proposition~\ref{prop:tonelli}\textup{(ii)}
in continuous time, this minimum is attained by a closed path.

Since a critical subsolution exists at level $\alpha$, every closed
path of duration $P$ has nonnegative critical action. Because
$\widetilde{\mathcal A}$ contains no periodic orbit,
Proposition~\ref{prop:zero-action} gives $c(P)>0$ for
every integer $P\ge 1$. On the other hand, fixing $x_*\in\mathcal A$ via
Proposition~\ref{a:prop:aubry}\textup{(i)},
Proposition~\ref{a:prop:aubry}\textup{(ii)} yields
\[
    0\le\liminf_{P\to\infty} c(P)
    \le\liminf_{P\to\infty} A_P^\alpha(x_*,x_*)
    =h(x_*,x_*)=0.
\]

\begin{lemma}[Selection of periodic orbits]
\label{lem:orbit-selection}\label{d:tw:selection}\label{p:lem:select}
Assume that $\widetilde{\mathcal A}$ contains no periodic orbit. Then
there exist sequences of integers $P_j\to\infty$, positive numbers
$\lambda_j\to 0$ with $a_j:=\alpha-\lambda_j$, and $P_j$-periodic paths
$\xi_j$ in $\mathcal M$ such that:
\begin{enumerate}
\item[(i)] $\mathcal I^{a_j}(\xi_j|_{[0,P_j]})=0$, and
$\mathcal I^{a_j}(\eta)\ge 0$ for every closed path $\eta$ of duration
$1\le m\le P_j$.

\item[(ii)] Each $\xi_j$ lifts to a periodic orbit $\Gamma_j$ of least
period $P_j$ such that $\pi|_{\Gamma_j}$ is injective onto
$X_j:=\pi(\Gamma_j)\subset\mathcal M$. In the time-periodic setting,
$X_j$ is a $C^2$ embedded circle in $M\times\mathbb T$, while in the
discrete setting $\widehat S$ is $C^2$ near each consecutive pair
$(q_{j,i},q_{j,i+1})$ with $q_{j,i}:=\xi_j(i)$ and
$p_{j,i}:=-D_1\widehat S(q_{j,i},q_{j,i+1})$.

\item[(iii)] We have
\[
    \max_{z\in\Gamma_j}\dist\bigl(z,\widetilde{\mathcal A}\bigr)\longrightarrow 0.
\]
\end{enumerate}
\end{lemma}

\begin{proof}
\emph{\textbf{Step 1. Selection and minimality.}}
Choose a sequence of integers $N_j\to\infty$ such that $c(N_j)\to 0$.
For each $j$, set
\begin{equation}\label{eq:mean-selection}
    \lambda_j:=\min_{1\le m\le N_j}\frac{c(m)}{m},
    \qquad
    a_j:=\alpha-\lambda_j,
\end{equation}
let $P_j\in\{1,\ldots,N_j\}$ be the smallest integer attaining
$\lambda_j$, and set $d_j:=c(P_j)=P_j\lambda_j$. Testing the minimum
in~\eqref{eq:mean-selection} at $m=N_j$ gives
\[
    0<\lambda_j\le\frac{c(N_j)}{N_j},
    \qquad
    0<d_j=P_j\lambda_j\le\frac{P_j}{N_j}\,c(N_j)\le c(N_j)\longrightarrow 0.
\]
Since $c(m)>0$ for every fixed $m\ge 1$, it follows that
$P_j\to\infty$. Passing to a tail of the sequence, we may assume that
$P_j\ge 2$ for all $j$.

Choose a closed minimizing path attaining $c(P_j)$ and denote its
$P_j$-periodic extension by $\xi_j$. At level $a_j=\alpha-\lambda_j$, a
closed path of duration $m$ and critical action $I$ has action
$I-m\lambda_j$. By~\eqref{eq:mean-selection}, $\xi_j|_{[0,P_j]}$ has
action $d_j-P_j\lambda_j=0$ at level $a_j$, while every closed path of
duration $1\le m\le P_j$ has action at least $c(m)-m\lambda_j\ge 0$,
proving~\textup{(i)}.

If $\xi_j(s)=\xi_j(t)$ in $\mathcal M$ for two parameters $s<t$ with
$t-s<P_j$, then $\xi_j|_{[s,t]}$ and $\xi_j|_{[t,s+P_j]}$ are closed
paths of durations $m:=t-s\in\{1,\ldots,P_j-1\}$ and $P_j-m$.
By~\textup{(i)}, both have nonnegative action at level $a_j$, while
their actions sum to $\mathcal I^{a_j}(\xi_j|_{[s,s+P_j]})=0$. Both
therefore vanish, contradicting the choice of smallest duration $P_j$
attaining $\lambda_j$. Thus $\xi_j$ is injective on $[0,P_j)$.

\smallskip
\noindent\emph{\textbf{Step 2. Dynamical realization.}}
For every $s\in\RR$ in the time-periodic setting, or $s\in\ZZ$ in discrete
time, periodicity gives $\mathcal I^\alpha(\xi_j|_{[s,s+P_j]})=c(P_j)$.
Replacing any segment of duration at most $P_j$ by a competitor with the
same duration and endpoints in $\mathcal M$, together with the
complementary part of the period, produces a closed path of duration
$P_j$ whose critical action is at least $c(P_j)$. Every segment of
$\xi_j$ of duration at most $P_j$ therefore minimizes fixed-endpoint
action.

In the time-periodic setting, shifting the time origin so that the
initial time phase is zero, write $\xi_j(t)=(q_j(t),t\bmod 1)$. Applying
Proposition~\ref{prop:tonelli}\textup{(iii)} on overlapping intervals of
length at most $P_j$ shows that $q_j:\RR\to M$ is everywhere a $C^2$
extremal of $L$. Its space--time tangent lift defines a periodic orbit
$\Gamma_j\subset TM\times\mathbb T$. Since $\xi_j$ is injective on
$[0,P_j)$ and the time component has derivative $1$, the map
$\xi_j:\RR/P_j\ZZ\to M\times\mathbb T$ is an injective $C^2$ immersion,
hence a $C^2$ embedding onto the embedded circle $X_j=\pi(\Gamma_j)$,
$\pi|_{\Gamma_j}$ is injective, and $P_j$ is the least period of
$\Gamma_j$. In discrete time, write $q_{j,i}:=\xi_j(i)$. Every
consecutive triple $(q_{j,i-1},q_{j,i},q_{j,i+1})$
satisfies~\eqref{eq:two-step-min}, so Lemma~\ref{lem:discrete-bridge}
shows that $\widehat S$ is $C^2$ near each $(q_{j,i},q_{j,i+1})$ and that
$p_{j,i}:=-D_1\widehat S(q_{j,i},q_{j,i+1})$ defines a periodic orbit
$\Gamma_j=\{(q_{j,i},p_{j,i}):0\le i<P_j\}$ of $F$. Since
$q_{j,0},\ldots,q_{j,P_j-1}$ are pairwise distinct, $\pi|_{\Gamma_j}$ is
injective and $P_j$ is the least period of $\Gamma_j$. This
proves~\textup{(ii)}.

\smallskip
\noindent\emph{\textbf{Step 3. Proximity to $\widetilde{\mathcal A}$.}}
Choose $z_j\in\Gamma_j$ attaining
$\max_{z\in\Gamma_j}\dist\bigl(z,\widetilde{\mathcal A}\bigr)$, so that
$\eta_{z_j}$ is a $P_j$-periodic shift of $\xi_j$ with one-period
critical action $d_j\to 0$.

In the time-periodic setting, since $P_j\ge 2$,
Proposition~\ref{p:lem:compact} at $\tau=1$ bounds the spatial speed of $q_j$
uniformly by $B_1$, so every subsequence admits a further subsequence
along which $z_j\to z$ in $TM\times\mathbb T$. Continuity of
$\varphi_t^L$ gives $\eta_{z_j}\to\eta_z$ locally uniformly on $\RR$, so
$\eta_z$ is a static curve by Proposition~\ref{a:prop:aubry}\textup{(iii)},
and hence $z=z_{\eta_z}(0)\in\widetilde{\mathcal A}(L)$. In discrete
time, compactness of $\Tor$ and diagonal extraction yield, along any
subsequence, a further subsequence such that $\eta_{z_j}$ converges
pointwise on $\ZZ$, and hence locally uniformly, to a configuration
$\eta=(q_k)_{k\in\ZZ}$. By
Proposition~\ref{a:prop:aubry}\textup{(iii)}, $\eta$ is static, so
Lemma~\ref{lem:discrete-bridge} shows that $\widehat S$ is $C^2$ near
$(q_0,q_1)$ and
\[
    z_j=\bigl(\eta_{z_j}(0),-D_1\widehat S(\eta_{z_j}(0),\eta_{z_j}(1))\bigr)
    \longrightarrow\bigl(q_0,-D_1\widehat S(q_0,q_1)\bigr)
    =z_\eta(0)\in\widetilde{\mathcal A}(S).
\]
In both settings, $\max_{z\in\Gamma_j}\dist\bigl(z,\widetilde{\mathcal A}\bigr)\to 0$.
\end{proof}

\subsection{Finite-time action comparison}
\label{subsec:finite-comparison}\label{p:sec:finite-comparison}\label{d:sec:tw-finite}

Suppose that a competitor of integer duration $K$ joins the endpoints of a
shorter orbit segment of integer duration $\Delta$. On the Aubry set,
equality in an action comparison with distinct integer durations forces a
periodic return, so when $\widetilde{\mathcal A}$ contains no periodic orbit,
compactness yields a uniform action gap in a neighborhood.

With the convention $\mathcal I^\alpha(\eta_z|_{[0,0]}):=0$, continuity
of $L$, $\varphi_t^L$, $F$, and $\widehat S$ implies that
$z\mapsto\mathcal I^\alpha(\eta_z|_{[0,\Delta]})$ is continuous for each
fixed integer $\Delta\ge 0$.

\begin{lemma}[Finite-time action gap near the Aubry set]
\label{p:lem:gap}\label{d:tw:timegap}
Fix an integer $K\ge 1$, and assume that the lifted Aubry set
$\widetilde{\mathcal A}$ contains no periodic orbit of integer period at
most $K$. Then there exist an open neighborhood $\mathcal U_K$ of
$\widetilde{\mathcal A}$ and a constant $g_K>0$ such that
\[
    A_K^\alpha\bigl(\eta_z(0),\eta_z(\Delta)\bigr)
    \ge \mathcal I^\alpha\bigl(\eta_z|_{[0,\Delta]}\bigr)+g_K
\]
for every $z\in\mathcal U_K$ and every integer $0\le\Delta<K$.
\end{lemma}

\begin{proof}
Fix a critical subsolution $u$ and an integer $0\le\Delta<K$. For
$z\in\widetilde{\mathcal A}$, calibration along the orbit and domination
give
\[
    \mathcal I^\alpha\bigl(\eta_z|_{[0,\Delta]}\bigr)
    =u\bigl(\eta_z(\Delta)\bigr)-u\bigl(\eta_z(0)\bigr)
    \le A_K^\alpha\bigl(\eta_z(0),\eta_z(\Delta)\bigr).
\]
In the time-periodic setting, $\eta_z(0)$ and $\eta_z(\Delta)$ share the
same time phase because $\Delta$ is an integer, so they are compatible
with duration $K$.

If equality held, a minimizer of duration $K$ from $\eta_z(0)$ to
$\eta_z(\Delta)$ would be calibrated by $u$ and start at
$\eta_z(0)\in\mathcal A$. By Proposition~\ref{a:prop:aubry}\textup{(v)},
it would follow the unique Aubry orbit through $\eta_z(0)$, giving
$\eta_z(K)=\eta_z(\Delta)$. Since the lifted orbit of $z$ lies in
$\widetilde{\mathcal A}$, injectivity of $\pi$ on $\widetilde{\mathcal A}$
forces the phase-space points at times $K$ and $\Delta$ to coincide, and
invertibility of $\varphi_t^L$ or $F$ then makes $z$ periodic of integer
period $K-\Delta\le K$, contrary to assumption. For each $\Delta$, the difference
$A_K^\alpha(\eta_z(0),\eta_z(\Delta))-\mathcal I^\alpha(\eta_z|_{[0,\Delta]})$
is continuous by Proposition~\ref{prop:endpoint-estimates}.
The $K$ differences are strictly positive on the compact set
$\widetilde{\mathcal A}$. Half their common minimum gives a $g_K>0$
valid on an open neighborhood $\mathcal U_K$ of $\widetilde{\mathcal A}$.
\end{proof}

\begin{figure}[htbp]
\centering
\includegraphics[width=0.92\linewidth]{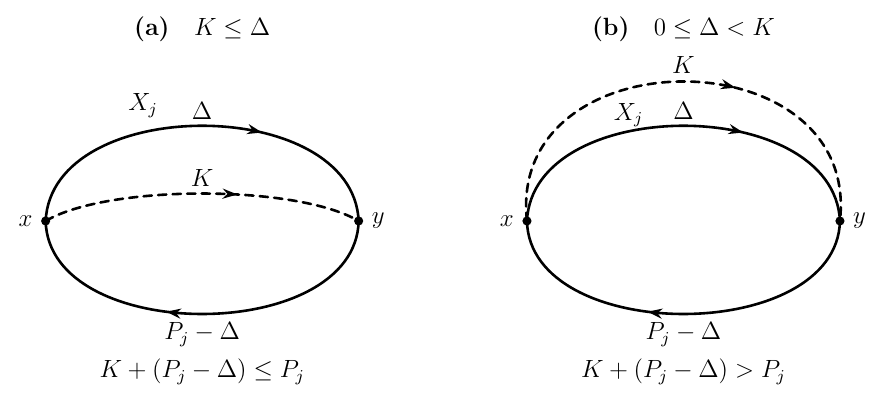}
\caption{The dashed curve is a competing path of duration $K$. Closing it
by the return orbit segment gives a loop of duration $K+P_j-\Delta$.
Minimal mean action applies when $K\le\Delta$, whereas the finite-time action gap
applies when $\Delta<K$.}
\label{p:fig:clock-arcs}
\end{figure}

For each $j$, let $\xi_j$, $\Gamma_j$, $X_j$, $P_j$, $\lambda_j$, and
$a_j$ be given by Lemma~\ref{lem:orbit-selection}, and let
$W_j:X_j\to\RR$ be the continuous function, unique up to an additive
constant, determined by~\eqref{eq:orbit-action}:
\[
    W_j\bigl(\xi_j(t)\bigr)-W_j\bigl(\xi_j(s)\bigr)
    =\mathcal I^{a_j}(\xi_j|_{[s,t]})
    \qquad\text{for all }s<t.
\]

\begin{proposition}[Finite-time action comparison]
\label{prop:finite-comparison}\label{d:tw:nodal}\label{p:prop:finite}
For every fixed integer $K\ge 1$, there exists $j_0$ such that for all
$j\ge j_0$,
\[
    W_j(y)-W_j(x)\le A_K^{a_j}(x,y)
\]
for all $x,y\in X_j$ compatible with duration $K$.
\end{proposition}

\begin{proof}
Fix an integer $K\ge 1$, and let $\mathcal U_K$ and $g_K>0$ be given by
Lemma~\ref{p:lem:gap}. By Lemma~\ref{lem:orbit-selection}, there exists
$j_0$ such that for all $j\ge j_0$,
\[
    P_j>K,\qquad
    \Gamma_j\subset\mathcal U_K,\qquad
    K\lambda_j\le\frac{g_K}{2}.
\]
Fix $j\ge j_0$, and let $x,y\in X_j$ be compatible with duration $K$. Let
$z\in\Gamma_j$ be the unique point with $\pi z=x$. Since $\Gamma_j$ has
least period $P_j$, $\pi|_{\Gamma_j}$ is injective, and $x,y$ are
compatible with integer duration $K$, there is a unique integer
$\Delta\in\{0,\ldots,P_j-1\}$ such that $y=\eta_z(\Delta)$.

\smallskip
\noindent\emph{\textbf{Case 1. $K\le\Delta$.}}
Append the complementary orbit segment of duration $P_j-\Delta$ from $y$
to $x$ to a minimizing path of duration $K$ from $x$ to $y$. See
Figure~\ref{p:fig:clock-arcs}\textup{(a)}. The resulting closed path in
$\mathcal M$ has integer duration $K+(P_j-\Delta)\le P_j$, and hence
nonnegative action at level $a_j$ by
Lemma~\ref{lem:orbit-selection}\textup{(i)}. Since the complementary orbit
segment has action $W_j(x)-W_j(y)$ by~\eqref{eq:orbit-action}, we obtain
$A_K^{a_j}(x,y)+W_j(x)-W_j(y)\ge 0$, so $W_j(y)-W_j(x)\le A_K^{a_j}(x,y)$.

\smallskip
\noindent\emph{\textbf{Case 2. $0\le\Delta<K$.}}
Since $y=\eta_z(\Delta)$,~\eqref{eq:orbit-action} at level
$a_j=\alpha-\lambda_j$ gives
\[
    W_j(y)-W_j(x)
    =\mathcal I^\alpha\bigl(\eta_z|_{[0,\Delta]}\bigr)-\Delta\lambda_j,
\]
which holds trivially when $\Delta=0$. See
Figure~\ref{p:fig:clock-arcs}\textup{(b)}. Because $z\in\mathcal U_K$ and
$A_K^{a_j}(x,y)=A_K^\alpha(x,y)-K\lambda_j$, Lemma~\ref{p:lem:gap} yields
\begin{align*}
    A_K^{a_j}(x,y)-\bigl(W_j(y)-W_j(x)\bigr)
    &=A_K^\alpha\bigl(\eta_z(0),\eta_z(\Delta)\bigr)
      -\mathcal I^\alpha\bigl(\eta_z|_{[0,\Delta]}\bigr)
      -(K-\Delta)\lambda_j\\
    &\ge g_K-K\lambda_j
     \ge\frac{g_K}{2}>0.
\end{align*}
This proves the comparison in both cases.
\end{proof}

\begin{proof}[Proof of Propositions~\ref{d:tw:closing} and~\ref{p:prop:closing}]
Given $\varepsilon>0$, let $C>0$ be the constant from
Proposition~\ref{cor:closing-criterion}, choose an integer
$T>C/\varepsilon$, and apply Proposition~\ref{prop:finite-comparison} with
$K:=T+2$. For any $j\ge j_0$, the periodic orbit $\Gamma_j$, its
projection $X_j$, and the level $a_j$ from
Lemma~\ref{lem:orbit-selection}, together with $W_j\in C^0(X_j)$ as
defined above, satisfy all hypotheses of
Proposition~\ref{cor:closing-criterion}, including~\eqref{eq:terminal}.
Proposition~\ref{cor:closing-criterion} therefore yields
$f\in C^2(\mathcal M)$ with $f\ge 0$ and $\|f\|_{C^2}\le C/T<\varepsilon$
such that $\Gamma_j\subset\widetilde{\mathcal A}_f$.
\end{proof}

\section{Free-time variational principles}
\label{a:sec:free-time}

In the autonomous setting, competing durations can approach one
another, so the positive-gap argument of Section~\ref{sec:fixed-closing}
does not apply. We instead compare actions locally with free travel
time. This comparison holds at the energy of the orbit. On the other
hand, the closing principle requires the one-period action at that same
level to be zero.

We prove two results below. Lemma~\ref{a:prop:uniform-free-time} gives
local free-time minimality near Aubry arcs.
Lemma~\ref{a:lem:local-mean-action} deforms a periodic orbit so that its
action vanishes at its own energy. Both use the time-reparametrization
formulas in Lemma~\ref{a:lem:time-reparametrization}.

\begin{lemma}[Time-reparametrization formulas]
\label{a:lem:time-reparametrization}
Let $L:TM\to\mathbb R$ be an autonomous $C^2$ Tonelli Lagrangian and
$a\in\mathbb R$. For $(x,w)\in TM$ and $\rho>0$, set
\[
    G_a(x,w,\rho)
    :=\rho\bigl[L(x,w/\rho)+a\bigr].
\]
Let $Q:[0,1]\to M$ be a $C^1$ curve and $\rho:[0,1]\to(0,\infty)$ a
continuous time density. Define the elapsed physical time
$t(r):=\int_0^r \rho(\sigma)\,\d\sigma$ and the reparametrized curve
$q:[0,t(1)]\to M$ by $q(t(r))=Q(r)$. Then
\[
    \mathcal I^{L,a}(q)
    =\int_0^1 G_a\bigl(Q(r),Q'(r),\rho(r)\bigr)\,\d r,
\]
and the first two derivatives of $G_a$ with respect to $\rho$ are
\begin{align}
    \partial_\rho G_a(x,w,\rho)
    &=a-E_L(x,w/\rho),
    \label{a:eq:time-density-first}\\
    \partial_{\rho\rho}^2 G_a(x,w,\rho)
    &=\frac{1}{\rho^3}D^2_{vv}L(x,w/\rho)[w,w].
    \label{a:eq:time-density-second}
\end{align}
Specializing to a constant density $\rho\equiv S>0$, the rescaled curve
$Q_S(t):=Q(t/S)$ for $0\le t\le S$ has duration $S$ and satisfies
\begin{equation}\label{a:eq:duration-derivative}
    \frac{\d}{\d S}\mathcal I^{L,a}(Q_S)
    =\int_0^1 \bigl[a-E_L(Q(r),Q'(r)/S)\bigr]\,\d r.
\end{equation}
In particular, if $Q_S$ is an extremal of energy $e$ at duration $S$,
the derivative of its $(L+a)$-action with respect to duration equals
$a-e$.
\end{lemma}

\begin{proof}
Since $\d t=\rho(r)\,\d r$ and $\dot q(t(r))=Q'(r)/\rho(r)$, changing
variables from $t$ to $r$ gives the integral formula for
$\mathcal I^{L,a}(q)$. Differentiating
$G_a(x,w,\rho)=\rho L(x,w/\rho)+a\rho$ with respect to $\rho$ yields
\[
    \partial_\rho G_a(x,w,\rho)
    =L(x,w/\rho)+a-D_vL(x,w/\rho)[w/\rho]
    =a-E_L(x,w/\rho),
\]
which proves~\eqref{a:eq:time-density-first}. Since
$D_v E_L(x,v)[u]=D^2_{vv}L(x,v)[v,u]$, the chain rule with $v=w/\rho$
gives~\eqref{a:eq:time-density-second}. Finally, setting $\rho\equiv S$
and differentiating under the integral sign
gives~\eqref{a:eq:duration-derivative}.
\end{proof}

Identity~\eqref{a:eq:time-density-first} gives the first variation in
duration, and~\eqref{a:eq:time-density-second} gives convexity in the
time density. We also use both identities in
Subsection~\ref{a:sec:isolation} to reduce the second variation to the
energy level. The proofs of Lemmas~\ref{a:prop:uniform-free-time}
and~\ref{a:lem:local-mean-action} are given in
Appendix~\ref{a:app:free-time-proofs}.

\subsection{Uniform free-time local minimality}
\label{a:app:free-time-local-minimality}

In Proposition~\ref{a:prop:finite}, a competing curve and an orbit arc
converge to the same Aubry arc of $L$ of duration $K$, but their
durations may differ. For a nearby Lagrangian $L+\psi$, we therefore
need a local action comparison at the energy of the $(L+\psi)$-extremal.
Both the curve and its duration may vary with fixed endpoints, and the
size of the neighborhood must be uniform over all Aubry arcs of
duration $K$ (for a related result without conjugate points, see
Contreras~\cite[Proposition~9.1]{Contreras2006}).

As in Lemma~\ref{a:lem:time-reparametrization}, for any
$X\in C^1([0,1],M)$ and $S>0$ we write $X_S(t):=X(t/S)$ for
$0\le t\le S$, so its $(L+\psi+e)$-action is
\[
    \mathcal I^{L+\psi,e}(X_S)
    =S\int_0^1
      \left[L\!\left(X(s),\frac{X'(s)}{S}\right)+\psi(X(s))+e\right]\d s.
\]
For a reference curve $Q\in C^1([0,1],M)$, we use exponential
coordinates along $Q$: if $U$ is a $C^1$ vector field along $Q$, write
$(\exp_Q U)(s):=\exp_{Q(s)}U(s)$ and set
\begin{align*}
    \|U\|_{C^1}
    &:= \sup_{s\in[0,1]}|U(s)|_g
       +\sup_{s\in[0,1]}|\nabla_s U(s)|_g,\\
    \|U\|_{H^1}^2
    &:= \int_0^1
        \bigl(|U(s)|_g^2+|\nabla_s U(s)|_g^2\bigr)\,\d s,
\end{align*}
where pointwise norms are taken in $T_{Q(s)}M$ with respect to
$g_{Q(s)}$. Given $K>0$ and $0<r<\operatorname{inj}_g(M)$, define
\[
    \mathcal N_r(Q,K)
    :=\bigl\{(\exp_Q U,S):
        U\in C^1(Q^*TM),\ S>0,\
        \|U\|_{C^1}+|S-K|<r\bigr\}.
\]

\begin{figure}[htbp]
    \centering
    \includegraphics[width=.92\linewidth]{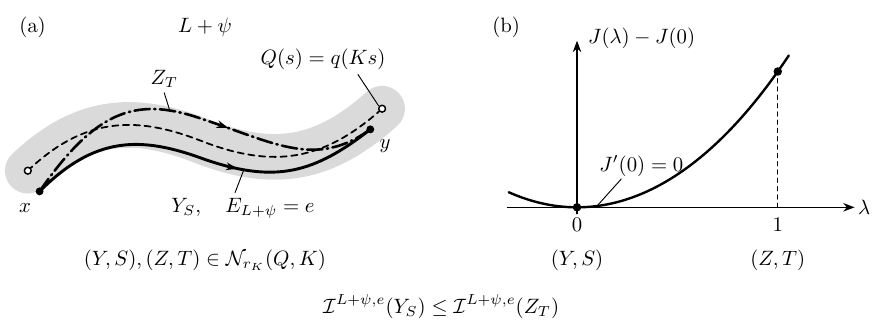}
    \caption{Uniform free-time local minimality in Lemma~\ref{a:prop:uniform-free-time}.
    \textup{(a)}~An $(L+\psi)$-extremal $Y_S$ of energy $e$ and a competing curve $Z_T$
    sharing endpoints inside $\mathcal N_{r_K}(Q,K)$.
    \textup{(b)}~Along the segment from $(Y,S)$ to $(Z,T)$, stationarity $J'(0)=0$
    and uniform second-variation coercivity yield $\mathcal I^{L+\psi,e}(Y_S)\le\mathcal I^{L+\psi,e}(Z_T)$.}
    \label{a:fig:lemma26-free-time}
\end{figure}

\begin{lemma}[Uniform free-time local minimality]
\label{a:prop:uniform-free-time}
Assume that $\widetilde{\mathcal A}(L)$ contains no equilibrium.
For every $K>0$, there exist $b_K,r_K>0$, depending only on
$L$, $K$, and $(M,g)$, with the following property.

Let $q:\mathbb R\to M$ be a static curve of $L$, and set
$Q(s):=q(Ks)$ for $s\in[0,1]$. Let $\psi\in C^2(M)$ satisfy
$\|\psi\|_{C^2}\le b_K$, and suppose that
$(Y,S),(Z,T)\in\mathcal N_{r_K}(Q,K)$ satisfy
\[
    Y(0)=Z(0),\qquad Y(1)=Z(1).
\]
If $Y_S$ is an extremal of $L+\psi$ of energy $e$, then (Figure~\ref{a:fig:lemma26-free-time})
\begin{equation}\label{a:eq:uniform-free-time-comparison}
    \mathcal I^{L+\psi,e}(Y_S)\le \mathcal I^{L+\psi,e}(Z_T).
\end{equation}
The common endpoints of $Y$ and $Z$ need not coincide with those of $Q$.
\end{lemma}

The proof in Appendix~\ref{a:subsec:proof-uniform-free-time} starts
from the quadratic lower bound
\[
    \mathcal I^{L,\alpha}(X_S)-\mathcal I^{L,\alpha}(Q_K)
    \ge c_K\bigl(\|U\|_{H^1}^2+|S-K|^2\bigr)
\]
for nearby pairs $(X,S)=(\exp_Q U,S)$ with the same endpoints as $Q_K$.
Calibration of $Q_K$ by a $C^{1,1}$ critical subsolution and fibrewise
convexity of $L$ give a quadratic defect in the action. Because
$\widetilde{\mathcal A}(L)$ has no equilibrium, the fixed endpoints also
bound $|S-K|$. Hence the second variation at $(0,K)$ is uniformly
coercive over all Aubry arcs of duration $K$. By continuity, this
coercivity still holds on $\mathcal N_{r_K}(Q,K)$ (even when the
endpoints differ from those of $Q$) and for $C^2$-small potentials
$\psi$. Since $Y_S$ is an $(L+\psi)$-extremal of energy $e$, its first
variation vanishes by~\eqref{a:eq:endpoint-first-variation}
and~\eqref{a:eq:duration-derivative}. Taylor's formula from $(Y,S)$ to
$(Z,T)$ then gives~\eqref{a:eq:uniform-free-time-comparison}.

\subsection{Local minimization of the mean action}
\label{a:subsec:mean-action-periodic-graph}

Let $\mathcal B$ and $\mathcal T$ denote the action and duration of a
closed curve near a reference curve of period $P$ with $D\mathcal B(0)=0$
and $\mu:=\mathcal B(0)>0$. At the reference curve itself, no level
shift $\ell$ can make $\mathcal B-\ell\mathcal T$ both zero and
stationary: vanishing requires $\ell=\mu/P>0$, while stationarity
requires $\ell=0$. We therefore seek a nearby curve $U_*$ and a number
$\ell\in\mathbb R$ such that
\[
    (\mathcal B-\ell\mathcal T)(U_*)=0,
    \qquad
    D(\mathcal B-\ell\mathcal T)(U_*)=0.
\]
When $\mathcal T(U_*)>0$, the quotient rule shows that this is equivalent
to
\[
    \ell=\frac{\mathcal B(U_*)}{\mathcal T(U_*)},
    \qquad
    D\!\left(\frac{\mathcal B}{\mathcal T}\right)(U_*)=0.
\]
We therefore minimize the mean action $\mathcal B/\mathcal T$ in normal
coordinates with variable time density.

Fix $d\ge 1$, a period $P\ge 2$, and an orthogonal matrix $A\in O(d)$
describing how a parallel normal frame changes after one period. We consider pairs $U=(u,b)$ consisting of
a normal displacement $u:\mathbb R\to\mathbb R^d$ satisfying the twisted
periodicity $u(t+P)=Au(t)$ and a $P$-periodic function
$b:\mathbb R\to\mathbb R$. Writing $Y_U:=(u,u',b)$, define the Hilbert
space
\[
  \mathcal H_A
  :=\bigl\{u\in H^1(0,P;\mathbb R^d):u(P)=Au(0)\bigr\}\times L^2(0,P),
  \qquad
  \|U\|_{\mathcal H_A}:=\|Y_U\|_{L^2(0,P)},
\]
and the Banach space
\begin{gather*}
  \mathcal X_A
  :=\bigl\{(u,b)\in C^1(\mathbb R;\mathbb R^d)\times C^0(\mathbb R):
      u(t+P)=Au(t),\ b(t+P)=b(t)\bigr\},\\
  \|U\|_{\mathcal X_A}:=\|u\|_\infty+\|u'\|_\infty+\|b\|_\infty.
\end{gather*}
Since $A$ is orthogonal, all three suprema and
$\|Y_U\|_\infty:=\sup_{t\in[0,P]}|Y_U(t)|\le\|U\|_{\mathcal X_A}$ may
be taken over $[0,P]$, and we identify each pair in $\mathcal X_A$ with
its restriction to $[0,P]$.

Given $r_0>0$, write $y=(u,z,b)\in\mathbb R^{2d+1}$ and
$R_A y:=(Au,Az,b)$, and let $B:\mathbb R\times\{|y|<r_0\}\to\mathbb R$
be a variational integrand satisfying $B(t+P,R_A y)=B(t,y)$ such that
$B$, $D_yB$, and $D_y^2B$ are continuous. On the open set of admissible
pairs with positive time density $1+b>0$,
\[
  \mathcal U_{r_0}
  :=\bigl\{U=(u,b)\in\mathcal X_A:
      \|Y_U\|_\infty<r_0,\ 1+b>0\text{ on }\mathbb R\bigr\},
\]
the one-period duration and total action are defined by the $C^1$
functionals
\[
  \mathcal T(U):=P+\int_0^P b(t)\,\d t,
  \qquad
  \mathcal B(U):=\int_0^P B\bigl(t,Y_U(t)\bigr)\,\d t.
\]
Note that holding $u=0$ fixed and setting $b\equiv s>0$ gives
$\mathcal B(0,s)=\mu+o(s)$ and $\mathcal T(0,s)=P(1+s)$, lowering
$\mathcal B/\mathcal T$ strictly below $\mu/P$ whenever
$D\mathcal B(0)=0$ and $\mu:=\mathcal B(0)>0$.

We impose the following variational assumptions on $B$, with constants
$\Lambda,\nu>0$ and a modulus of continuity $\omega$:
\begin{enumerate}
\item[(B1)] \emph{Uniform $C^2$ regularity at $0$.}
For all $t\in\mathbb R$ and $|y|<r_0$,
\[
  \|D_y^2B(t,0)\|\le\Lambda,\qquad
  \|D_y^2B(t,y)-D_y^2B(t,0)\|\le\omega(|y|).
\]
\item[(B2)] \emph{Strict local minimality at $0$.}
The reference pair $U=0$ is stationary for $\mathcal B$ with coercive
second variation on $\mathcal H_A$: for every $V\in\mathcal H_A$,
\begin{equation}\label{a:eq:mean-action-variations}
  \int_0^P D_yB(t,0)Y_V\,\d t=0,\qquad
  \int_0^P D_y^2B(t,0)[Y_V,Y_V]\,\d t
     \ge \nu\|V\|_{\mathcal H_A}^2.
\end{equation}
\item[(B3)] \emph{Legendre convexity in $(z,b)$.}
For every $t\in\mathbb R$, $D^2_{(z,b)}B(t,0)\ge\nu I$.
\end{enumerate}

\begin{lemma}[Local minimization of the mean action]
\label{a:lem:local-mean-action}
Assume~\textup{(B1)}--\textup{(B3)}. There exist $C,\delta>0$,
depending only on $d,r_0,\Lambda,\omega,\nu$ and independent of $P$
and $A$, with the following property. If
\[
  \mu:=\mathcal B(0)>0,\qquad
  \frac{\mu}{\sqrt P}<\delta,
\]
then the mean action $\mathcal B/\mathcal T$ attains a local minimum on
$\mathcal U_{r_0}$ at some $U_*=(u_*,b_*)\in\mathcal U_{r_0}$. Writing
$\mathcal T_*:=\mathcal T(U_*)$ and $\ell:=\mathcal B(U_*)/\mathcal T_*$,
we have
\begin{equation}\label{a:eq:mean-action-estimates}
  0<\ell<\frac{\mu}{P},\qquad
  0<\mathcal T_*-P\le C\mu,\qquad
  \|U_*\|_{\mathcal X_A}\le C\frac{\mu}{\sqrt P},
\end{equation}
and
\begin{equation}\label{a:eq:mean-action-matching}
  \mathcal B(U_*)-\ell\mathcal T_*=0,\qquad
  D(\mathcal B-\ell\mathcal T)(U_*)=0,\qquad
  D_bB\bigl(t,Y_{U_*}(t)\bigr)=\ell\quad \text{for all } t\in\mathbb R.
\end{equation}
\end{lemma}

The scale $\mu/\sqrt P$ in~\eqref{a:eq:mean-action-estimates} comes from
comparing $U_*=(u_*,b_*)$ with $0$, where
$(\mathcal B/\mathcal T)(0)=\mu/P$, together with the coercive lower
bound $\mathcal B(U_*)\ge\mu+c\|U_*\|_{\mathcal H_A}^2$
from~\eqref{a:eq:mean-action-variations}:
\[
  c\|U_*\|_{\mathcal H_A}^2
  \le \mathcal B(U_*)-\mu
  \le \frac{\mu}{P}\int_0^P b_*(t)\,\d t
  \le \frac{\mu}{\sqrt P}\|U_*\|_{\mathcal H_A}.
\]
In Appendix~\ref{a:subsec:proof-local-mean-action}, a global strongly
convex extension of $B$ and the weak Euler--Lagrange equation bootstrap
regularity, turning this $\mathcal H_A$-bound into the $\mathcal X_A$-bound
in~\eqref{a:eq:mean-action-estimates}.

\section{Closing in autonomous systems}\label{a:sec:proof-closing}

\begin{proposition}[Closing]
\label{a:prop:closing}
Let $M$ be a closed connected smooth manifold, and let
$L:TM\to\mathbb R$ be an autonomous $C^2$ Tonelli
Lagrangian.
For every $\varepsilon>0$, there exists
$f\in C^2(M)$ satisfying
\[
  f\ge 0 \quad\text{and}\quad \|f\|_{C^2}<\varepsilon
\]
such that $\widetilde{\mathcal A}(L_f)$ contains
a nonconstant periodic orbit or an equilibrium.
\end{proposition}

Fix a target perturbation size $0<\varepsilon\le 1$, and recall
$\alpha:=\alpha_L$. If $\widetilde{\mathcal A}(L)$ already contains a
periodic orbit or an equilibrium, Proposition~\ref{a:prop:closing} holds
with $f=0$. Throughout this section, we therefore assume that
$\widetilde{\mathcal A}(L)$ contains neither. In particular,
$\dim M\ge 2$: if $M\cong\mathbb S^1$, the nonvanishing Lipschitz vector
field $V_u$ of Proposition~\ref{a:prop:aubry}\textup{(vi)} and the Aubry
graph property would force every static curve to close into a periodic
orbit in $\widetilde{\mathcal A}(L)$.

\subsection{Choice of parameters}
\label{a:subsec:closing-parameters}

Let $C=C(L,M,g)>0$ be the constant from Proposition~\ref{cor:closing-criterion}.
Fix $T>0$ satisfying
\[
    T>\frac{2C}{\varepsilon},\qquad K:=T+2.
\]
For this $K$, let $b_K,r_K>0$ be the constants from
Lemma~\ref{a:prop:uniform-free-time}, let $C_M\ge 1$ be the constant from
Lemma~\ref{a:lem:majorant}, and set
\[
    \sigma:=\min\left\{\frac{b_K}{C_M},\frac{\varepsilon}{2C_M}\right\}>0.
\]
All of these parameters depend only on $\varepsilon$, $L$, and $(M,g)$.
We construct the closing potential as $f=\psi+\kappa$, where the first
potential $\psi$ has coefficient $\sigma$ and satisfies
$\|\psi\|_{C^2}\le C_M\sigma\le\min\{b_K,\varepsilon/2\}$, while the
second potential $\kappa$ is produced by
Proposition~\ref{cor:closing-criterion} at time $T$ and satisfies
$\|\kappa\|_{C^2}\le C/T<\varepsilon/2$.

\subsection{Selection and geometric separation}

We work with long closed curves whose total critical action tends to
zero, so that Proposition~\ref{a:prop:aubry}\textup{(iii)} applies to
local uniform limits of their periodic extensions, including
concatenated loops with corners.

\begin{figure}[H]
    \centering
    \includegraphics[width=0.9\linewidth]{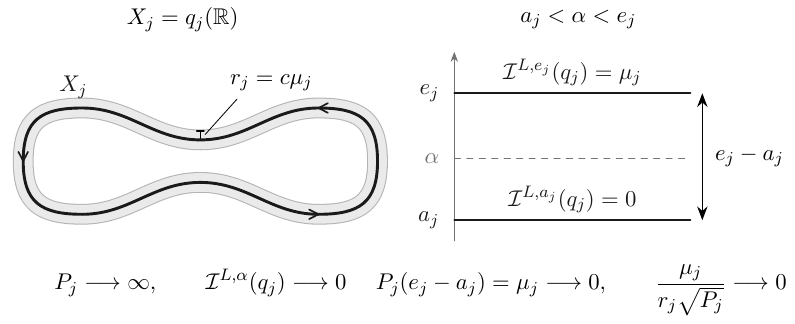}
    \caption{The selected curve and its normal tube. Its one-period
    action vanishes at level $a_j$ and equals $\mu_j$ at
    energy $e_j$.}
    \label{a:fig:closing-selection}
\end{figure}

For any closed curve $q$ of duration $P\ge 1$ and any supercritical
level $e>\alpha$,
\[
    \mathcal I^{L,e}(q)=\mathcal I^{L,\alpha}(q)+(e-\alpha)P.
\]
Adding $(e-\alpha)P$ makes the total $(L+e)$-action coercive as
$P\to\infty$ without an upper cutoff on the period, while the lower
bound $P\ge 1$ prevents collapse to zero duration. As $e\downarrow\alpha$,
long loops of small critical action force the minimum $\mu(e)$ over
closed curves of duration $P\ge 1$ to tend to zero and the minimizing
periods $P$ to diverge. Once $P>1$, stationarity in duration identifies
the energy of the minimizer $q$ with $e$, while subtracting $\mu(e)/P$
gives the lower level $a:=e-\mu(e)/P$ at which $q$ has zero action
(Figure~\ref{a:fig:closing-selection}). Because the minimization ranges over all durations $P\ge 1$, every
closed curve of duration at least $1$ has $(L+e)$-action at least
$\mu(e)$. This gives a lower bound on the distance between distant arcs
of $q$ (Lemma~\ref{a:lem:selected-tubular-neighborhoods}).

Since $\widetilde{\mathcal A}(L)$ contains neither a periodic orbit nor
an equilibrium, Proposition~\ref{prop:zero-action} implies that every
closed curve $q$ of positive duration satisfies
\begin{equation}\label{a:eq:positive-loop-action}
    \mathcal I^{L,\alpha}(q)>0.
\end{equation}
On the other hand, Proposition~\ref{a:prop:aubry}\textup{(i)--(ii)}
shows that $\mathcal A(L)$ is nonempty and $h_L(x,x)=0$ for every
$x\in\mathcal A(L)$, so there exist closed curves of arbitrarily large
duration with arbitrarily small total critical action. For each
supercritical level $e>\alpha$, define
\[
    \mu(e)
    :=\inf_{P\ge 1}\;
      \inf_{q:[0,P]\to M,\,q(0)=q(P)}\;
      \mathcal I^{L,e}(q),
\]
where $q$ ranges over all absolutely continuous closed curves of
duration $P\ge 1$ and the base point $q(0)=q(P)$ varies freely in $M$.

\begin{proposition}\label{a:prop:selection}
For every $e>\alpha$, the infimum $\mu(e)$ is attained, and
$\mu(e)\to 0$ as $e\downarrow\alpha$. Whenever $e>\alpha$ is
sufficiently close to $\alpha$, every minimizer $q_e:[0,P_e]\to M$ has
period $P_e>2$, with $P_e\to\infty$ as $e\downarrow\alpha$, and extends
periodically to a $P_e$-periodic extremal of $L$ of energy $e$. Setting
$a_e:=e-\mu(e)/P_e$, we have $\mathcal I^{L,a_e}(q_e)=0$ and
\begin{equation}\label{a:eq:selection-parameters}
    0<\mathcal I^{L,\alpha}(q_e)<\mu(e),\qquad
    a_e<\alpha<e,\qquad
    P_e(e-a_e)=\mu(e).
\end{equation}

Moreover, every closed curve $\zeta$ of duration $S\ge 1$ satisfies
\begin{equation}\label{a:eq:selection-energy-comparison}
    \mathcal I^{L,e}(\zeta)\ge\mu(e),
\end{equation}
with equality for $\zeta=q_e$, and every closed curve $\zeta$ of
duration $S\in(0,P_e]$ satisfies
\begin{equation}\label{a:eq:selection-short-loop-comparison}
    \mathcal I^{L,a_e}(\zeta)\ge 0\quad \text{for all } 0<S\le P_e,
    \qquad
    \mathcal I^{L,a_e}(\zeta)>0\quad \text{for all } 0<S<P_e.
\end{equation}
\end{proposition}

\begin{proof}
For each $P>0$, define $c(P):=\min_{x\in M}A_P^{L,\alpha}(x,x)$. By
Propositions~\ref{prop:endpoint-estimates}
and~\ref{prop:tonelli}\textup{(ii)} together with~\eqref{a:eq:positive-loop-action},
$c$ is continuous and strictly positive on $(0,\infty)$. Fixing
$x\in\mathcal A(L)$, Proposition~\ref{a:prop:aubry}\textup{(ii)} gives
$h_L(x,x)=0$, and $0<c(P)\le A_P^{L,\alpha}(x,x)$ yields
$\liminf_{P\to\infty}c(P)=0$.

For every $e>\alpha$, minimizing first at fixed duration $P$ gives
$\mu(e)=\inf_{P\ge 1}\{c(P)+(e-\alpha)P\}$, which is attained at some
$P_e\ge 1$ because $P\mapsto c(P)+(e-\alpha)P$ is continuous and
coercive on $[1,\infty)$. For any fixed $P\ge 1$, the bound
$0<\mu(e)\le c(P)+(e-\alpha)P$ gives
$\limsup_{e\downarrow\alpha}\mu(e)\le c(P)$, so
$\liminf_{P\to\infty}c(P)=0$ implies $\mu(e)\to 0$ as
$e\downarrow\alpha$. Since $c$ has a positive minimum on $[1,R]$ for
each $R\ge 1$ and every minimizer $q_e:[0,P_e]\to M$ satisfies
$c(P_e)\le\mathcal I^{L,\alpha}(q_e)<\mu(e)\to 0$, we obtain
$P_e\to\infty$, and in particular $P_e>2$ for $e$ close to $\alpha$.

Fix such an $e$ and any minimizer $q_e:[0,P_e]\to M$. Minimality at
fixed duration and endpoints makes $q_e$ a $C^2$ extremal of $L$ by
Proposition~\ref{prop:tonelli}\textup{(iii)}. Varying $q_e$ through
closed curves of duration $P_e$, with variation field $U$ satisfying
$U(0)=U(P_e)\in T_{q_e(0)}M$, the first-variation
formula~\eqref{a:eq:endpoint-first-variation} gives
$D_vL(q_e(P_e),\dot q_e(P_e))=D_vL(q_e(0),\dot q_e(0))$, so injectivity
of the Legendre map yields $\dot q_e(P_e)=\dot q_e(0)$ and $q_e$ extends
to a $P_e$-periodic extremal. Let $E_e$ denote its constant energy, and
set $q_S(t):=q_e(P_et/S)$ for $0\le t\le S$. Since $P_e>2$, varying $S$
near $P_e$ in~\eqref{a:eq:duration-derivative} gives
\[
    0=\left.\frac{\d}{\d S}\right|_{S=P_e}\mathcal I^{L,e}(q_S)=e-E_e,
\]
so $q_e$ has energy $e$. Writing
$\mu(e)=\mathcal I^{L,\alpha}(q_e)+(e-\alpha)P_e$ and
$a_e=e-\mu(e)/P_e=\alpha-\mathcal I^{L,\alpha}(q_e)/P_e$ then gives
$\mathcal I^{L,a_e}(q_e)=0$ and~\eqref{a:eq:selection-parameters}
by~\eqref{a:eq:positive-loop-action}.

For any closed curve $\zeta$ of duration $S\ge 1$, the definition of
$\mu(e)$ gives~\eqref{a:eq:selection-energy-comparison}, with equality
for $\zeta=q_e$. Subtracting $(e-a_e)S=\mu(e)S/P_e$ yields
\[
    \mathcal I^{L,a_e}(\zeta)
    =\mathcal I^{L,e}(\zeta)-\frac{\mu(e)}{P_e}S
    \ge\mu(e)\left(1-\frac{S}{P_e}\right),
\]
which directly proves~\eqref{a:eq:selection-short-loop-comparison} for
$1\le S\le P_e$. If $0<S<1$, setting $k:=\lceil 1/S\rceil$ gives
$1\le kS<2<P_e$, and applying the same estimate to the $k$-fold
repetition of $\zeta$ yields
$\mathcal I^{L,a_e}(\zeta)\ge(\mu(e)/k)(1-kS/P_e)>0$.
\end{proof}

Choose $e_j>\alpha$ with $e_j\downarrow\alpha$ in the range of
Proposition~\ref{a:prop:selection}, pick a corresponding minimizer
$q_j:=q_{e_j}$ of period $P_j:=P_{e_j}$, and set $a_j:=a_{e_j}$ and
$\mu_j:=\mu(e_j)=\mathcal I^{L,e_j}(q_j)$. Since $\mu(e)$ increases with
$e$, we have $\mu_j\downarrow 0$, and~\eqref{a:eq:selection-parameters}
gives
\begin{equation}\label{a:eq:selected-sequence-identities}
    \mathcal I^{L,a_j}(q_j)=0,\qquad
    0<\mathcal I^{L,\alpha}(q_j)<\mu_j,\qquad
    e_j-a_j=\frac{\mu_j}{P_j},\qquad
    P_j\to\infty.
\end{equation}

Let $\Gamma_j\subset TM$ denote the lifted periodic orbit of $q_j$, with
projection $X_j:=\pi(\Gamma_j)=q_j(\mathbb R)$.
Lemma~\ref{a:lem:selected-orbit-geometry} establishes embeddedness and
uniform speed and acceleration bounds for $q_j$, while
Lemma~\ref{a:lem:selected-tubular-neighborhoods} rules out near returns
between distant orbit segments to produce a $C^2$ squared-distance tube
of radius $r_j=c\mu_j$.

\begin{lemma}\label{a:lem:selected-orbit-geometry}
There exist constants $v_-,v_+,a_+>0$ such that, for all sufficiently
large $j$, the map $q_j:\mathbb R/P_j\mathbb Z\to M$ is a $C^2$
embedding satisfying
\[
 v_-\le |\dot q_j(t)|_g\le v_+,\qquad
 |\nabla_t\dot q_j(t)|_g\le a_+\quad \text{for all } t\in\mathbb R.
\]
Moreover,
\begin{equation}\label{a:eq:selected-aubry-convergence}
 \max_{z\in\Gamma_j}
 \operatorname{dist}_{TM}\bigl(z,\widetilde{\mathcal A}(L)\bigr)
 \longrightarrow 0 \quad \text{as } j\to\infty.
\end{equation}
\end{lemma}

\begin{proof}
Applying~\eqref{a:eq:positive-loop-action} to constant loops of duration
$1$ gives $\alpha>\max_{x\in M}E_L(x,0)$. Since $q_j$ has energy
$e_j\to\alpha$ and the sublevel sets of $E_L$ are compact in $TM$, the
lifts $(q_j(t),\dot q_j(t))$ lie in a fixed compact subset of $TM$
disjoint from the zero section for all large $j$, giving the uniform
speed bounds $v_-\le|\dot q_j|_g\le v_+$ and, by the Euler--Lagrange
equation, the acceleration bound $|\nabla_t\dot q_j|_g\le a_+$.

Since $|\dot q_j|_g\ge v_->0$, $q_j$ is an immersion. Any
self-intersection on $\mathbb R/P_j\mathbb Z$ would split $q_j$ into two
closed curves of durations in $(0,P_j)$, whose $(L+a_j)$-actions would
both be strictly positive by~\eqref{a:eq:selection-short-loop-comparison},
contradicting $\mathcal I^{L,a_j}(q_j)=0$. Hence $q_j$ is a $C^2$
embedding. Finally, the speed and acceleration bounds make any family of
translates $q_j(t_j+\cdot)$ precompact in $C^1_{\mathrm{loc}}(\mathbb R,M)$,
and~\eqref{a:eq:selected-sequence-identities} with
Proposition~\ref{a:prop:aubry}\textup{(iii)} forces every subsequential
limit to be static for $L$, proving~\eqref{a:eq:selected-aubry-convergence}.
\end{proof}

\begin{lemma}\label{a:lem:selected-tubular-neighborhoods}
There exists a constant $c>0$ such that, for all sufficiently large $j$,
the normal exponential map maps the open normal bundle
$\{(x,v)\in NX_j:|v|_g<r_j\}$ of radius $r_j:=c\mu_j$ by a $C^1$
diffeomorphism onto $\{d_{X_j}<r_j\}$. In particular, the nearest-point
projection
\[
    \pi_j:\{d_{X_j}<r_j\}\longrightarrow X_j,
    \qquad
    \pi_j(\exp_x v)=x
    \quad\bigl((x,v)\in NX_j,\ |v|_g<r_j\bigr),
\]
is single-valued and $C^1$, satisfies $d_{X_j}(\exp_x v)=|v|_g$ for all
$(x,v)\in NX_j$ with $|v|_g<r_j$, and $d_{X_j}^2$ is $C^2$ on
$\{d_{X_j}<r_j\}$ with $\|\nabla^2(d_{X_j}^2)\|_{\mathrm{op}}\le 3$.
\end{lemma}

\begin{proof}
Let $v_-,v_+,a_+>0$ be as in Lemma~\ref{a:lem:selected-orbit-geometry}.

\smallskip
\noindent\emph{\textbf{Step 1. Local convexity along short arcs.}}
The half-squared distance $h_p(w):=\tfrac12 d_g(p,w)^2$ satisfies
$\nabla^2 h_p(p)=g_p$, so compactness of $M$ yields a radius
$b\in(0,\operatorname{inj}_g(M))$ with $a_+b\le v_-^2/4$ such that
$\tfrac34 g\le\nabla^2 h_p\le\tfrac32 g$ on $B_g(p,b)$ for every
$p\in M$. Along $H_j(t,z):=h_z(q_j(t))$, using $|\nabla h_z|_g=d_g(z,\cdot)$
gives $\partial_{tt}H_j(t,z)\ge\tfrac34 v_-^2-a_+b\ge\tfrac12 v_-^2$
whenever $d_g(q_j(t),z)<b$. Fix $\tau\in(0,1)$ with $v_+\tau<b/2$.

\smallskip
\noindent\emph{\textbf{Step 2. Quantitative separation of distant visits.}}
Let $x,y\in X_j$ be two points whose complementary arcs of $q_j$ have
durations $S_1,S_2\ge\tau$, with $S_1+S_2=P_j$. Since $q_j$ is an
embedding, $d:=d_g(x,y)>0$. Adjoining a unit-speed minimizing geodesic
between $x$ and $y$, traversed once in each direction, closes these two
arcs into loops $\ell_1$ and $\ell_2$ of durations $T_i:=S_i+d$
(Figure~\ref{a:fig:lifted-aubry-approach}). For all large $j$,
$|e_j|\le|\alpha|+1$, so
$B:=1+|\alpha|+\max_{(p,v)\in TM,\,|v|_g=1}|L(p,v)|$ bounds the
$(L+e_j)$-action per unit length of both connecting geodesics, and
$\mathcal I^{L,e_j}(\ell_1)+\mathcal I^{L,e_j}(\ell_2)\le\mu_j+2Bd$.
On the other hand, $T_1+T_2>P_j>2$, so one loop, say $\ell_1$, has
duration $T_1>1$ and satisfies $\mathcal I^{L,e_j}(\ell_1)\ge\mu_j$
by~\eqref{a:eq:selection-energy-comparison}, while setting
$N:=\lceil 1/\tau\rceil$ gives $NT_2\ge N\tau\ge 1$ and hence
$\mathcal I^{L,e_j}(\ell_2)\ge\mu_j/N$ by~\eqref{a:eq:selection-energy-comparison}
applied to the $N$-fold iterate of $\ell_2$. Combining both bounds gives
\[
    \mu_j+\frac{\mu_j}{N}
    \le \mathcal I^{L,e_j}(\ell_1)+\mathcal I^{L,e_j}(\ell_2)
    \le \mu_j+2Bd,
\]
which forces the linear separation $d_g(x,y)\ge\mu_j/(2BN)$.

\begin{figure}[!htb]
    \centering
    \includegraphics[width=.91\linewidth]{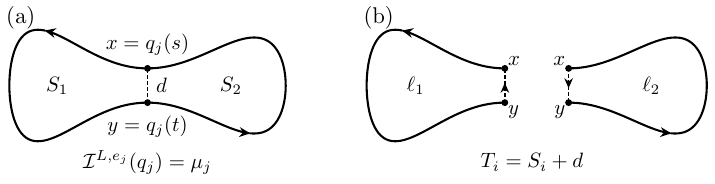}
    \caption[Cutting the selected orbit at a near return]{Cutting the
    selected orbit at a near return. In \textup{(a)} the complementary
    arcs have durations $S_1,S_2\ge\tau$ and together carry the
    one-period $(L+e_j)$-action $\mu_j$. In \textup{(b)} the
    same unit-speed minimizing geodesic of length $d=d_g(x,y)$ runs
    from $y$ to $x$ in $\ell_1$ and from $x$ to $y$ in $\ell_2$.
    Its two traversals contribute at most $2Bd$ in total. Since
    $P_j>2$, one loop has duration greater than one and contributes at
    least $\mu_j$. For the other, at most $N=\lceil1/\tau\rceil$
    traversals suffice to reach duration at least one, giving a lower
    bound of $\mu_j/N$ for a single traversal.}
    \label{a:fig:lifted-aubry-approach}
\end{figure}

\smallskip
\noindent\emph{\textbf{Step 3. Embedded normal tube and $C^2$ regularity of $d_{X_j}^2$.}}
Set $R_j:=\mu_j/(6BN)<b/2$ for large $j$, and write
$N_{<R_j}X_j:=\{(x,v)\in NX_j:|v|_g<R_j\}$. If two normal geodesics of
length less than $R_j$ meet at $z$, their footpoints lie within
$2R_j<\mu_j/(2BN)$, so the shorter orbit arc between them has duration
less than $\tau$ by Step~2 and stays inside $B_g(z,b)$. Both footpoints
are critical points of the strictly convex function $H_j(\cdot,z)$ on
that arc and therefore coincide, proving injectivity of the normal
exponential map on $N_{<R_j}X_j$. Since every $z\in\{d_{X_j}<R_j\}$
attains its distance to $X_j$ at a normal footpoint, the normal
exponential map is a bijection $N_{<R_j}X_j\to\{d_{X_j}<R_j\}$ with
$d_{X_j}(\exp_x v)=|v|_g$. Locally writing $\pi_j(z)=q_j(t(z))$, the
implicit function theorem applied to $\partial_t H_j(t(z),z)=0$ with
$\partial_{tt}H_j\ge\tfrac12 v_-^2>0$ shows that $\pi_j$ is $C^1$.
Differentiating $\tfrac12 d_{X_j}^2(z)=H_j(t(z),z)$ then gives
$\d(\tfrac12 d_{X_j}^2)_z=\d(h_{\pi_j(z)})_z$, which is $C^1$ in $z$,
so $d_{X_j}^2$ is $C^2$ on $\{d_{X_j}<R_j\}$.

\smallskip
\noindent\emph{\textbf{Step 4. Uniform Hessian bound.}}
Set $r_j:=R_j/2=c\mu_j$ with $c:=(12BN)^{-1}$. For any $z$ with
$0<\rho:=d_{X_j}(z)<r_j$ and footpoint $x:=\pi_j(z)$, Step~3 implies
that $y:=\exp_x(2\exp_x^{-1}(z))$ satisfies $d_{X_j}(y)=2\rho$ and
$d_g(y,z)=\rho$. For every $w\in M$, squaring $2\rho\le d_{X_j}(w)+d_g(w,y)$ gives
$2\rho^2\le d_{X_j}(w)^2+d_g(w,y)^2$. Together with $x\in X_j$, this
gives
\[
    \rho^2-h_y(w)\le \tfrac12 d_{X_j}(w)^2\le h_x(w)
    \quad \text{for all } w\in M,
\]
with equality at $w=z$. Comparing Hessians at $z$ and applying Step~1 on
$B_g(x,b)$ and $B_g(y,b)$ gives
$-\tfrac32 g_z\le\nabla^2(\tfrac12 d_{X_j}^2)(z)\le\tfrac32 g_z$, which
extends to $X_j$ by continuity and proves
$\|\nabla^2(d_{X_j}^2)\|_{\mathrm{op}}\le 3$ on $\{d_{X_j}<r_j\}$.
\end{proof}

\begin{corollary}\label{a:cor:selected-potential}
Let $r_j=c\mu_j$ be the tube radius from Lemma~\ref{a:lem:selected-tubular-neighborhoods}. For all sufficiently large $j$, the potential $f_{X_j}\in C^2(M)$ of Lemma~\ref{a:lem:majorant} can be chosen so that
\begin{equation}\label{a:eq:distance-majorant-j}
\begin{gathered}
 d_{X_j}^2\le f_{X_j}\le C_Md_{X_j}^2,\qquad
 |\nabla f_{X_j}|_g\le C_Md_{X_j},\qquad \|f_{X_j}\|_{C^2}\le C_M,\\
 f_{X_j}|_{X_j}=0,\qquad \d f_{X_j}|_{X_j}=0,
\end{gathered}
\end{equation}
and moreover
\begin{equation}\label{a:eq:selected-gap-radius-ratio}
    f_{X_j}=d_{X_j}^2 \quad\text{on }\{d_{X_j}<r_j/3\}.
\end{equation}
\end{corollary}

\begin{proof}
By Lemma~\ref{a:lem:selected-tubular-neighborhoods}, $d_{X_j}^2$ is $C^2$ on $\{d_{X_j}<r_j\}$ with $\|\nabla^2(d_{X_j}^2)\|_{\mathrm{op}}\le 3$, so Lemma~\ref{a:lem:majorant} applies directly with $r=r_j$.
\end{proof}

\subsection{Matching the zero-action level with the energy}
\label{a:subsec:closing-first-perturbation}
\label{a:subsec:energy-deformation}

\begin{figure}[!htb]
\centering
\resizebox{.9\linewidth}{!}{%
 \includegraphics{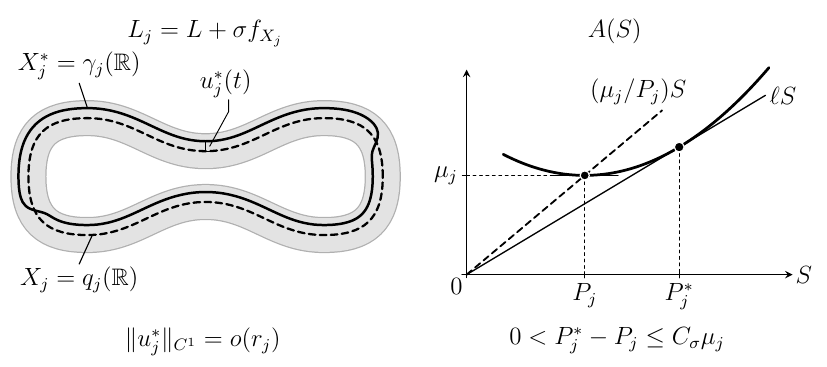}
}
\caption{The deformed normal graph $u_j^*(t)$ (left) and a schematic
local constrained-action profile $A(S)$ (right) over nearby normal
graphs with variable time density and prescribed duration $S$. The
reference pair is a strict local minimizer of the total action, shown by
the horizontal tangent at $(P_j,\mu_j)$. The deformed pair locally
minimizes the mean action at duration $P_j^*>P_j$, where the ray from
the origin of slope $\ell<\mu_j/P_j$ is tangent, so
$A(P_j^*)-\ell P_j^*=0$. Stationarity in the time density gives
$e_j^*=e_j-\ell$, the energy of $\gamma_j$.}
\label{a:fig:closing-energy}
\end{figure}

With $\sigma>0$ fixed as in Subsection~\ref{a:subsec:closing-parameters},
set
\[
   \psi_j:=\sigma f_{X_j},\qquad L_j:=L+\psi_j .
\]
By Corollary~\ref{a:cor:selected-potential},
\[
   \psi_j\ge 0,\qquad \|\psi_j\|_{C^2}\le C_M\sigma,\qquad
   \psi_j=\sigma d_{X_j}^2\quad\text{on }\{d_{X_j}<r_j/3\}.
\]
Since $\psi_j$ and $\d\psi_j$ vanish on $X_j$, the selected curve $q_j$
remains a periodic extremal of $L_j$ of energy $e_j$ with one-period
$(L_j+e_j)$-action $\mu_j$ and zero-action level $a_j=e_j-\mu_j/P_j$.
The quadratic term $\sigma d_{X_j}^2$ also makes $q_j$ a strict local
minimizer of $\mathcal I^{L_j,e_j}$ in the normal directions, with
coercivity independent of $P_j$. We can therefore apply
Lemma~\ref{a:lem:local-mean-action} to minimize the mean
$(L_j+e_j)$-action over normal graphs with variable time density
(Figure~\ref{a:fig:closing-energy}).

The deformed orbit stays inside the shrinking tube $\{d_{X_j}<r_j/3\}$
where $\psi_j=\sigma d_{X_j}^2$. Indeed, the tube radius and the
excess action are both controlled by $\mu_j$:
Lemma~\ref{a:lem:selected-tubular-neighborhoods} gives $r_j=c\mu_j$,
while Lemma~\ref{a:lem:local-mean-action} gives
$\|U_j^*\|_{\mathcal X_{A_j}}\le C_\sigma\mu_j/\sqrt{P_j}$. The factor
$\mu_j$ cancels in the ratio,
\[
    \frac{C_\sigma\mu_j/\sqrt{P_j}}{r_j}
    =\frac{C_\sigma}{c\sqrt{P_j}}\longrightarrow 0
    \quad \text{as } j\to\infty,
\]
so the deformed orbit stays inside $\{d_{X_j}<r_j/3\}$ for all large
$j$. This step only matches the zero-action level with the energy for
Subsection~\ref{a:sec:A3}. Global domination and membership in the
Aubry set follow in
Subsection~\ref{a:subsec:closing-second-perturbation}.

\begin{proposition}[Zero action at the energy of the orbit]
\label{a:prop:zero_action_continuation}
With $\psi_j=\sigma f_{X_j}$ and $L_j=L+\psi_j$ as above, for all sufficiently
large $j$, $L_j$ admits a periodic extremal $\gamma_j$ whose lifted
orbit $\Gamma_j^*\subset TM$ has embedded $C^2$ projection
$X_j^*:=\pi(\Gamma_j^*)=\gamma_j(\mathbb R)$, energy $e_j^*\in(a_j,\alpha)$,
and period $P_j^*>P_j$ such that
\begin{align}
    \mathcal I^{L_j,e_j^*}(\gamma_j)&=0,
    \label{a:eq:zero_action}\\
    P_j^*-P_j&\longrightarrow 0\quad \text{as } j\to\infty.
    \label{a:eq:period_bound}
\end{align}
Moreover, setting $d_j:=(\alpha-e_j^*)P_j^*$, we have
\begin{equation}\label{a:eq:continued-critical-budget}
    0<\mathcal I^{L,\alpha}(\gamma_j)
    \le d_j
    =\mathcal I^{L,\alpha}(\gamma_j)
     +\int_0^{P_j^*}\psi_j(\gamma_j(t))\,\d t
    \longrightarrow 0\quad \text{as } j\to\infty.
\end{equation}
\end{proposition}

\begin{proof}
\emph{\textbf{Step 1. Normal coordinates and a fixed-domain model.}}
Write $d:=\dim M-1\ge 1$, and choose a $C^1$ orthonormal frame
$N_j(t):\mathbb R^d\to N_{q_j(t)}X_j$ along $q_j$ that is parallel for
the normal connection, $\nabla_t(N_j e_i)=-\langle N_j e_i,\nabla_t v_j\rangle_g v_j$
with $v_j:=\dot q_j/|\dot q_j|_g$. Periodicity of $q_j$ gives an
orthogonal matrix $A_j\in O(d)$ such that $N_j(t+P_j)A_j=N_j(t)$, so
sections of $NX_j$ correspond to maps $u:\mathbb R\to\mathbb R^d$
satisfying $u(t+P_j)=A_j u(t)$. For $t\in\mathbb R$ and
$u,z\in\mathbb R^d$, set
\[
 \Phi_j(t,u):=\exp_{q_j(t)}\bigl(N_j(t)u\bigr),\qquad
 w_j(t,u,z):=\partial_t\Phi_j(t,u)+D_u\Phi_j(t,u)z.
\]
Fix $r_0:=\min\{\tfrac12,\tfrac12\operatorname{inj}_g(M)\}>0$, and for
$y=(u,z,b)\in\mathbb R^{2d+1}$ with $|y|<r_0$, define the model
integrand
\[
 B_j(t,y):=(1+b)\left[
 L\!\left(\Phi_j(t,u),\frac{w_j(t,u,z)}{1+b}\right)
       +\sigma|u|^2+e_j\right].
\]
Using $\sigma|u|^2$ rather than $\psi_j(\Phi_j(t,u))$ keeps $B_j$
defined on the fixed ball $\{|y|<r_0\}$ independently of the shrinking
tube radius $r_j$, with a uniform modulus of continuity for $D_y^2B_j$.
Outside $\{d_{X_j}<r_j/3\}$, $B_j$ need not match $L_j$. Inside the
tube, Lemma~\ref{a:lem:selected-tubular-neighborhoods} and
Corollary~\ref{a:cor:selected-potential} show that $B_j(t,u,u',b)$ is
the $(L_j+e_j)$-action density for $\d s=(1+b(t))\,\d t$ whenever
$|u|<r_j/3$ and $1+b>0$. By Lemma~\ref{a:lem:selected-orbit-geometry},
$(q_j,\dot q_j,\nabla_t\dot q_j)$ and $(N_j,\nabla_t N_j)$ stay in a
fixed compact set, and $e_j\to\alpha$, so $B_j(t+P_j,R_{A_j}y)=B_j(t,y)$
satisfies~\textup{(B1)} in
Subsection~\ref{a:subsec:mean-action-periodic-graph} with $\Lambda>0$
and $\omega$ independent of $j$.

\smallskip
\noindent\emph{\textbf{Step 2. Uniform coercivity.}}
Let $\mathcal H_{A_j}$ and $\mathcal X_{A_j}$ be the spaces of
Subsection~\ref{a:subsec:mean-action-periodic-graph} at period $P_j>2$.
For any smooth pair $V=(h,k)\in\mathcal H_{A_j}$ and small $|\lambda|$,
the curve associated with $(\lambda h,\lambda k)$ is closed of duration
above $1$, so~\eqref{a:eq:selection-energy-comparison} yields
\[
 \int_0^{P_j} B_j(t,\lambda h,\lambda h',\lambda k)\,\d t
 \ge \mu_j+
     \sigma\lambda^2\int_0^{P_j}(1+\lambda k)|h|^2\,\d t,
\]
with equality at $\lambda=0$. Thus the first variation at $0$ vanishes,
and the normal penalty $\sigma|u|^2$ gives the period-independent
zeroth-order bound
\[
 Q_j(h,k):=\int_0^{P_j}D_y^2B_j(t,0)[Y_V,Y_V]\,\d t
 \ge 2\sigma\|h\|_2^2.
\]
Next, since $N_j(t)w\perp_g\dot q_j(t)$ and
$|\dot q_j(t)|_g\ge v_->0$, the norm of $N_j(t)w-s\dot q_j(t)$ is
comparable to $|w|+|s|$. Fibrewise convexity of $L$ therefore gives
\[
\begin{aligned}
    D^2_{(z,b)}B_j(t,0)[(w,s),(w,s)]
    &= D^2_{vv}L\bigl(q_j(t),\dot q_j(t)\bigr)
       \bigl[N_j(t)w-s\dot q_j(t),\,N_j(t)w-s\dot q_j(t)\bigr] \\
    &\ge m\bigl(|w|^2+s^2\bigr)
\end{aligned}
\]
with $m>0$ independent of $j$. Using $\|D_y^2B_j(t,0)\|\le\Lambda$ to
bound the mixed and $u$-terms gives
$Q_j(h,k)\ge\tfrac{m}{2}(\|h'\|_2^2+\|k\|_2^2)-C\|h\|_2^2$, and
combining this with $Q_j(h,k)\ge 2\sigma\|h\|_2^2$ yields
$Q_j(h,k)\ge\nu_0\|V\|_{\mathcal H_{A_j}}^2$ with $\nu_0>0$ independent
of $j$. Density extends both variation formulas to $\mathcal H_{A_j}$,
verifying~\textup{(B2)}--\textup{(B3)} with $\nu:=\min\{m,\nu_0\}>0$
independent of $j$.

\smallskip
\noindent\emph{\textbf{Step 3. Mean-action minimization inside the tube.}}
Let $C_\sigma,\delta_\sigma>0$ be the constants of
Lemma~\ref{a:lem:local-mean-action} for $(d,r_0,\Lambda,\omega,\nu)$,
and recall $r_j=c\mu_j$. Since $\mu_j\to 0$ and
$P_j\to\infty$, for all sufficiently large $j$ we have
$\mu_j/\sqrt{P_j}<\delta_\sigma$ and $C_\sigma/\sqrt{P_j}<c/3$. Applying Lemma~\ref{a:lem:local-mean-action}
to $\mathcal B_j(U):=\int_0^{P_j}B_j(t,Y_U(t))\,\d t$ gives a local
minimizer $U_j^*=(u_j^*,b_j^*)\in\mathcal U_{r_0}\subset\mathcal X_{A_j}$
of $\mathcal B_j/\mathcal T$ with duration $P_j^*:=\mathcal T(U_j^*)$
and minimum value $\ell:=\mathcal B_j(U_j^*)/P_j^*$ satisfying
\[
    0<\ell<\frac{\mu_j}{P_j},\qquad
    0<P_j^*-P_j\le C_\sigma\mu_j\longrightarrow 0,\qquad
    \|U_j^*\|_{\mathcal X_{A_j}}\le\frac{C_\sigma\mu_j}{\sqrt{P_j}}
    <\frac{r_j}{3}.
\]
In particular, $|u_j^*(t)|<r_j/3$ and $1+b_j^*(t)>0$ for all
$t\in\mathbb R$, so $B_j$ agrees with the $(L_j+e_j)$-action density on
a neighborhood of $U_j^*$. Define physical time by
$s(t):=\int_0^t(1+b_j^*(\tau))\,\d\tau$, set
$\gamma_j(s(t)):=\Phi_j(t,u_j^*(t))$, and put
$e_j^*:=e_j-\ell\in(a_j,e_j)$. By~\eqref{a:eq:mean-action-matching}
and~\eqref{a:eq:time-density-first},
\[
    \mathcal B_j(U_j^*)-\ell P_j^*=0,
    \qquad
    D_bB_j\bigl(t,Y_{U_j^*}(t)\bigr)
    =\ell
    =e_j-E_{L_j}\bigl(\gamma_j(s(t)),\dot\gamma_j(s(t))\bigr).
\]

\smallskip
\noindent\emph{\textbf{Step 4. Recovery of the periodic extremal and its energy.}}
Since $s(t+P_j)=s(t)+P_j^*$ with $\dot s=1+b_j^*>0$, the curve
$\gamma_j$ is $C^1$ and $P_j^*$-periodic. By
Lemma~\ref{a:lem:selected-tubular-neighborhoods},
$\pi_j(\gamma_j(s(t)))=q_j(t)$, so differentiating shows that
$\dot\gamma_j$ never vanishes and
$\gamma_j:\mathbb R/P_j^*\mathbb Z\to M$ is a $C^1$ embedding. Now let $\tilde\gamma\in C^1([0,P_j^*],M)$ be $C^1$-close to
$\gamma_j|_{[0,P_j^*]}$ and agree with $\gamma_j$ near $0$ and $P_j^*$.
Since the projected phase $\tau_j:=s^{-1}$ of $\gamma_j$ along $q_j$ has
strictly positive derivative $\dot\tau_j=(1+b_j^*\circ\tau_j)^{-1}>0$,
the same holds for the projected phase of $\tilde\gamma$ via $\pi_j$.
Inverting this phase map represents $\tilde\gamma$ as a normal graph
over $q_j$ with positive time density, giving a pair
$\tilde U\in\mathcal X_{A_j}$ of duration $\mathcal T(\tilde U)=P_j^*$. This pair lies
in the $\mathcal X_{A_j}$-neighborhood of $U_j^*$ where
$\mathcal B_j(\tilde U)=\mathcal I^{L_j,e_j}(\tilde\gamma)$. By local
minimality of $U_j^*$ for $\mathcal B_j/\mathcal T$ at duration $P_j^*$,
the first variation vanishes under compactly supported variations.
Proposition~\ref{prop:tonelli}\textup{(i)} therefore makes
$\gamma_j$ a $C^2$ extremal on $[0,P_j^*]$. Since $\gamma_j$ is $C^1$
and periodic, its Legendre lift has matching endpoint values, and
integrating Hamilton's equations up to both endpoints shows that the
periodic lift solves them across the junction. Thus
$\gamma_j:\mathbb R/P_j^*\mathbb Z\to M$ is a $C^2$ embedded periodic
extremal of $L_j$.

The two identities at the end of Step~3 now directly give
$\mathcal I^{L_j,e_j^*}(\gamma_j)=0$ and
$E_{L_j}(\gamma_j,\dot\gamma_j)\equiv e_j-\ell=e_j^*$, proving
\eqref{a:eq:zero_action} and~\eqref{a:eq:period_bound}. Finally,
rewriting~\eqref{a:eq:zero_action} as
\[
    d_j=(\alpha-e_j^*)P_j^*
    =\mathcal I^{L,\alpha}(\gamma_j)
     +\int_0^{P_j^*}\psi_j(\gamma_j(t))\,\d t
\]
and using $\psi_j\ge 0$ together with~\eqref{a:eq:positive-loop-action}
gives $0<\mathcal I^{L,\alpha}(\gamma_j)\le d_j$, so $e_j^*<\alpha$.
Since $e_j^*>a_j$ and $\mathcal I^{L,a_j}(q_j)=0$, we also have
$d_j\le(\alpha-a_j)P_j^*=(P_j^*/P_j)\mathcal I^{L,\alpha}(q_j)<(P_j^*/P_j)\mu_j\to 0$
by~\eqref{a:eq:selected-sequence-identities} and~\eqref{a:eq:period_bound},
which proves~\eqref{a:eq:continued-critical-budget}.
\end{proof}

\subsection{Exact finite-time action comparison on the perturbed orbit}
\label{a:sec:A3}

Fix $K>0$ and $\sigma>0$ from Subsection~\ref{a:subsec:closing-parameters},
and let $\gamma_j$, $X_j^*=\gamma_j(\mathbb R)$, and $e_j^*$ be given by
Proposition~\ref{a:prop:zero_action_continuation} for all sufficiently
large $j$. Since $\gamma_j:\mathbb R/P_j^*\mathbb Z\to M$ is an
embedding and $\mathcal I^{L_j,e_j^*}(\gamma_j)=0$
by~\eqref{a:eq:zero_action}, there is a continuous function
$W_j^*:X_j^*\to\mathbb R$, unique up to an additive constant, determined
by~\eqref{eq:orbit-action}:
\[
    W_j^*\bigl(\gamma_j(t)\bigr)-W_j^*\bigl(\gamma_j(s)\bigr)
    =\mathcal I^{L_j,e_j^*}\bigl(\gamma_j|_{[s,t]}\bigr)
    \qquad\text{for all }s<t.
\]

We next compare $W_j^*$ with all competing paths of duration $K$. If a
strictly cheaper competitor exists, closing it with the complementary
orbit arc produces a long loop of vanishing critical $L$-action, so
Proposition~\ref{a:prop:aubry}\textup{(iii)} and the Aubry graph
property force both arcs to converge to the same static segment of $L$
of duration $K$, contradicting Lemma~\ref{a:prop:uniform-free-time}.

\begin{proposition}[Finite-time action comparison on the perturbed orbit]
\label{a:prop:finite}
\label{a:prop:periodic-finite-time-comparison}
\label{a:cor:prescribed_duration}
There exists $j_0$ such that for all $j\ge j_0$ and all
$x,y\in X_j^*$,
\begin{equation}\label{a:eq:periodic-finite-time-comparison}
    W_j^*(y)-W_j^*(x)
    \le A_K^{L_j,e_j^*}(x,y).
\end{equation}
\end{proposition}

\begin{proof}
\emph{\textbf{Step 1. A concatenated loop of vanishing critical action.}}
Since $L_j=L+\psi_j\ge L$ and $e_j^*>a_j$,
inequality~\eqref{a:eq:selection-short-loop-comparison} gives
\begin{equation}\label{a:eq:abstract-short-loops}
    \mathcal I^{L_j,e_j^*}(\xi)\ge 0
    \qquad\text{whenever }0<S\le P_j
\end{equation}
for every closed absolutely continuous curve $\xi$ of duration $S$.
In particular, once $P_j\ge K$, every time-$K$ curve from $x$ to $x$ has
nonnegative $(L_j+e_j^*)$-action. Suppose
that~\eqref{a:eq:periodic-finite-time-comparison} fails along a
subsequence. Then there exist distinct points $x_j,y_j\in X_j^*$ and, by
Proposition~\ref{prop:tonelli}\textup{(ii)--(iii)}, a time-$K$ minimizer
$\zeta_j$ of $L_j$ from $x_j$ to $y_j$ such that
\begin{equation}\label{a:eq:abstract-violating-competitor}
    \mathcal I^{L_j,e_j^*}(\zeta_j)
    <W_j^*(y_j)-W_j^*(x_j).
\end{equation}
Shift the time origin of $\gamma_j$ so that $\gamma_j(0)=x_j$, and write
$y_j=\gamma_j(\Delta_j)$ with $0<\Delta_j<P_j^*$. The concatenated
closed curve $\eta_j:=\zeta_j*\gamma_j|_{[\Delta_j,P_j^*]}$ has duration
$S_j:=K+P_j^*-\Delta_j$ and satisfies
\[
    \mathcal I^{L_j,e_j^*}(\eta_j)
    =\mathcal I^{L_j,e_j^*}(\zeta_j)
      +W_j^*(x_j)-W_j^*(y_j)<0.
\]
By~\eqref{a:eq:abstract-short-loops}, we must have $S_j>P_j$, and
therefore
\[
    S_j\longrightarrow\infty,
    \qquad
    0<\Delta_j<K+(P_j^*-P_j).
\]
Moreover, since $\psi_j\ge 0$, $\alpha-e_j^*=d_j/P_j^*>0$, and
$S_j<P_j^*+K$, the total critical action of $\eta_j$ for $L$ vanishes
by~\eqref{a:eq:continued-critical-budget} and $P_j^*\to\infty$:
\[
\begin{aligned}
    0\le\mathcal I^{L,\alpha}(\eta_j)
    &=\mathcal I^{L_j,e_j^*}(\eta_j)
      -\int_0^{S_j}\psi_j(\eta_j(t))\,\d t+(\alpha-e_j^*)S_j\\
    &<(\alpha-e_j^*)(P_j^*+K)
     =d_j\Bigl(1+\frac{K}{P_j^*}\Bigr)\longrightarrow 0.
\end{aligned}
\]

\smallskip
\noindent\emph{\textbf{Step 2. Convergence to a common static arc and duration.}}
Since $\|\psi_j\|_{C^2}\le 1$, we have
$E_L(\gamma_j,\dot\gamma_j)=e_j^*+\psi_j(\gamma_j)\le\alpha+1$.
Compactness of the sublevel sets of $E_L$ and
Proposition~\ref{p:lem:compact} therefore give a uniform speed bound for
$\gamma_j$ and $\zeta_j$. The Euler--Lagrange equation for $L+\psi_j$
then gives a uniform acceleration bound. Passing to a
subsequence via the Arzel\`a--Ascoli theorem and~\eqref{a:eq:period_bound},
we obtain $\Delta_j\to\Delta\in[0,K]$,
$\gamma_j\to q$ in $C^1_{\mathrm{loc}}(\mathbb R,M)$, and
$\zeta_j\to\zeta$ in $C^1([0,K],M)$. The $S_j$-periodic extensions
$\bar\eta_j$ of $\eta_j$, which satisfy $\bar\eta_j|_{[0,K]}=\zeta_j$,
are uniformly Lipschitz and converge locally uniformly along a further
subsequence to a curve $\eta:\mathbb R\to M$. Because both $\gamma_j$
and $\bar\eta_j$ have diverging periods and vanishing one-period
critical $L$-actions by Step~1 and~\eqref{a:eq:continued-critical-budget},
Proposition~\ref{a:prop:aubry}\textup{(iii)} identifies both $q$ and
$\eta$ as static curves of $L$.

Since $q(0)=\lim_{j\to\infty}x_j=\eta(0)$, the Aubry graph property in
Proposition~\ref{a:prop:aubry}\textup{(i)} gives $\dot q(0)=\dot\eta(0)$,
so $\eta=q$ and hence $\zeta=q|_{[0,K]}$. Matching terminal points
yields $q(\Delta)=\lim_{j\to\infty}\gamma_j(\Delta_j)=\lim_{j\to\infty}\zeta_j(K)=q(K)$.
If $\Delta\ne K$, the Aubry graph property would force
$\dot q(\Delta)=\dot q(K)$, producing a periodic orbit or an equilibrium
in $\widetilde{\mathcal A}(L)$. Hence $\Delta=K$.

\smallskip
\noindent\emph{\textbf{Step 3. Ruling out the competitor by uniform free-time local minimality.}}
Set $Q(s):=q(Ks)$ on $[0,1]$. Since $\gamma_j\to q$ in
$C^1_{\mathrm{loc}}$, $\zeta_j\to q|_{[0,K]}$ in $C^1$, and
$\Delta_j\to K$, both rescaled pairs
$(\gamma_j(\Delta_j\,\cdot),\Delta_j)$ and $(\zeta_j(K\,\cdot),K)$
converge to $(Q,K)$ in $C^1([0,1],M)\times\mathbb R$ and share their
endpoints for each $j$. For all sufficiently large $j$, both pairs lie
in $\mathcal N_{r_K}(Q,K)$, and since $\gamma_j$ is an $L_j$-extremal of
energy $e_j^*$ with $\|\psi_j\|_{C^2}\le C_M\sigma\le b_K$,
Lemma~\ref{a:prop:uniform-free-time} gives
\[
    W_j^*(y_j)-W_j^*(x_j)
    =\mathcal I^{L_j,e_j^*}(\gamma_j|_{[0,\Delta_j]})
    \le\mathcal I^{L_j,e_j^*}(\zeta_j),
\]
contradicting~\eqref{a:eq:abstract-violating-competitor}.
\end{proof}

\subsection{The closing perturbation}
\label{a:subsec:closing-second-perturbation}

We now complete the proof of Proposition~\ref{a:prop:closing}. With $T$,
$K=T+2$, and $\sigma$ chosen as in
Subsection~\ref{a:subsec:closing-parameters}, fix an index $j\ge j_0$ from
Proposition~\ref{a:prop:finite}.
Since $\|\psi_j\|_{C^2}\le C_M\sigma\le\varepsilon/2<1$,
Proposition~\ref{a:prop:finite} directly verifies the comparison
hypothesis~\eqref{eq:terminal} for $L_j=L+\psi_j$, the periodic orbit
$\Gamma_j^*$ with projection $X_j^*:=\pi(\Gamma_j^*)$, the level
$e_j^*$, and the function $W_j^*\in C^0(X_j^*)$.
Proposition~\ref{cor:closing-criterion} therefore yields
$\kappa\in C^2(M)$ with $\kappa\ge 0$ and $\|\kappa\|_{C^2}\le C/T$
such that $\Gamma_j^*$ remains a periodic orbit of $L_j+\kappa$ with
$\alpha_{L_j+\kappa}=e_j^*$ and
$\Gamma_j^*\subset\widetilde{\mathcal A}(L_j+\kappa)$. Setting
$f:=\psi_j+\kappa$, we have $L_f=L_j+\kappa$, $f\ge 0$, $\Gamma_j^*$ is a
nonconstant periodic orbit of $L_f$ contained in
$\widetilde{\mathcal A}(L_f)$, and
\[
    \|f\|_{C^2}\le\|\psi_j\|_{C^2}+\|\kappa\|_{C^2}
    \le C_M\sigma+\frac{C}{T}
    <\frac{\varepsilon}{2}+\frac{\varepsilon}{2}=\varepsilon.
\]

\section{Isolation and hyperbolicity}\label{sec:hyperbolicity}

\begin{proposition}[Isolation and hyperbolicity]
\label{prop:isolation-hyperbolicity}\label{a:prop:isolation-hyperbolicity}\label{p:prop:isolation-hyperbolicity}\label{d:tw:isolation}
Consider one of the three variational settings of
Section~\ref{sec:framework}. In the time-periodic setting,
assume~\textup{(L3)}.

Let $\Gamma\subset\widetilde{\mathcal A}$ be a periodic orbit. In the
autonomous setting, $\Gamma$ may also be an equilibrium. Set
$X:=\pi(\Gamma)$.
Then, for every $\varepsilon>0$, there exists a potential
$f\in C^2(\mathcal M)$ satisfying
\[
    f\ge 0,\qquad
    \|f\|_{C^2}<\varepsilon,\qquad
    f^{-1}(0)=X,\qquad
    \d f|_X=0,
\]
such that
\[
    \alpha_f=\alpha,\qquad
    \widetilde{\mathcal A}_f=\Gamma.
\]
Moreover, $\Gamma$ is hyperbolic for the perturbed system in the sense
of Subsection~\ref{subsec:hyperbolicity}.
\end{proposition}

A single potential $f=\delta f_X$ (with $f_X$ given by
Lemma~\ref{a:lem:majorant}) performs all three tasks in
Proposition~\ref{prop:isolation-hyperbolicity} through its successive
orders along $X$:
\begin{enumerate}
\item[(i)] Since $f|_X=0$ and $\d f|_X=0$, $\Gamma$ remains an orbit with
zero action at level $\alpha$, while $f\ge 0$ preserves domination at
level $\alpha$.
\item[(ii)] Since $f>0$ on $\mathcal M\setminus X$, no other static orbit
can stay at zero excess action, which isolates $\Gamma$ as the entire
lifted Aubry set $\widetilde{\mathcal A}_f$.
\item[(iii)] Since $\nabla^2 f|_X=2\delta\,\Pi_{NX}$, $f$ adds a positive
normal term to the second variation, yielding full spatial coercivity of
the fixed-duration form in discrete time, for time-periodic orbits, and
at autonomous equilibria, and normal coercivity of the reduced form along
nonconstant autonomous periodic orbits.
\end{enumerate}
Subsections~\ref{subsec:isolation-orbit}--\ref{a:sec:isolation} carry out
these steps, after which Propositions~\ref{prop:coercivity-hyperbolicity}
and~\ref{prop:reduced-coercivity-hyperbolicity} yield hyperbolicity.

\begin{remark}[Higher-regularity isolation and hyperbolicity]\label{rem:higher-regularity-isolation}
The perturbation in Proposition~\ref{prop:isolation-hyperbolicity} can be
chosen arbitrarily small in the $C^k$ topology, provided that
$X=\pi(\Gamma)$ is a $C^k$ embedded submanifold, where
$2\le k\le\infty$.

Indeed, for each fixed $X$, one may choose $h_X\in C^k(\mathcal M)$ such
that
\[
    h_X\ge 0,\qquad
    h_X^{-1}(0)=X,\qquad
    \d h_X|_X=0,\qquad
    \nabla^2 h_X|_X=2\,\Pi_{NX},
\]
and take $f=\delta h_X$ with $\delta>0$ arbitrarily small.

In the discrete setting, $X$ is finite
and hence smooth even when $S$ is only $C^2$. For a continuous-time periodic orbit, $X$ is $C^k$ whenever $L$ is $C^k$.
\end{remark}

\subsection{Common perturbation and isolation}\label{subsec:isolation-orbit}

We first choose $f$ and prove $\alpha_f=\alpha$ and
$\widetilde{\mathcal A}_f=\Gamma$ simultaneously in all three settings.

We first verify that $X$ is a compact embedded $C^2$ submanifold of
$\mathcal M$ without boundary, as required for the construction of $f_X$.
The projection $\pi$ is injective on $\Gamma$ by the Aubry graph property
(Proposition~\ref{a:prop:aubry}\textup{(i)}).
\begin{itemize}
\item In the discrete setting, $\Gamma=\{z_0,\ldots,z_{P-1}\}$ has least
period $P\ge 1$ under $F$, and $X=\{q_0,\ldots,q_{P-1}\}\subset\Tor$
consists of $P$ distinct points.
\item In the time-periodic setting, $\Gamma$ has least period
$P\in\mathbb N$ with $P$-periodic spatial projection $q:\mathbb R\to M$.
Since $(\dot q,1)$ never vanishes, $X$ is a $C^2$ embedded circle in
$M\times\mathbb T$.
\item In the autonomous setting, $X=\{x_0\}$ is a single point when
$\Gamma$ is an equilibrium. For a nonconstant periodic orbit of least
period $P>0$, uniqueness for $\dot q=V_u(q)$ in
Proposition~\ref{a:prop:aubry}\textup{(vi)} prevents $\dot q$ from
vanishing, so $X$ is a $C^2$ embedded circle in $M$.
\end{itemize}

Fix $\varepsilon>0$. Let $f_X\in C^2(\mathcal M)$ and $C_{\mathcal M}\ge 1$
be given by Lemma~\ref{a:lem:majorant} on $(\mathcal M,g)$, and set
\[
    f:=\delta f_X
    \qquad\text{with } 0<\delta<\frac{\varepsilon}{C_{\mathcal M}}.
\]
Then $f\ge 0$, $\|f\|_{C^2}<\varepsilon$, $f^{-1}(0)=X$, $\d f|_X=0$, and
by~\eqref{a:eq:normal_hessian},
\begin{equation}\label{eq:perturbation-hessian}
    \nabla^2 f(x)[w,w]=2\delta\,\bigl|\Pi_{N_xX}w\bigr|_g^2
    \quad \text{for all } x\in X,\ w\in T_x\mathcal M.
\end{equation}
In the time-periodic setting,~\textup{(L3)} implies that $L_f$ is
complete, and in the discrete setting, $S_f$
satisfies~\textup{(S1)--(S3)} by~\eqref{d:tw:kick}.

Since $\d f|_X=0$, $\Gamma$ remains an orbit of the perturbed system. Fix
a critical subsolution $u$ at level $\alpha$. Because $f\ge 0$, $u$
remains dominated at level $\alpha$ for the perturbed system. Calibration
along $\Gamma$ gives zero action over one period (or over any positive
duration at an autonomous equilibrium), and $f|_X=0$ preserves this zero
action. Proposition~\ref{prop:zero-action} therefore gives
$\alpha_f=\alpha$ and $\Gamma\subset\widetilde{\mathcal A}_f$.

Conversely, every static curve $\xi$ of the perturbed system is
calibrated by $u$ at the common critical level $\alpha$. Letting $D_u\ge 0$
denote the domination defect of $u$ for the unperturbed system at level
$\alpha$, we have for every finite segment $\xi|_{[s,t]}$ in continuous
time
\begin{equation}\label{a:eq:isolation}
    0
    =\mathcal I^{L_f,\alpha}(\xi|_{[s,t]})-\bigl[u(\xi(t))-u(\xi(s))\bigr]
    =D_u(\xi|_{[s,t]})+\int_s^t f(\xi(r))\,\d r,
\end{equation}
and for every step $(x,y)=(\xi(i),\xi(i+1))$ in discrete time,
by~\eqref{eq:discrete-potential-action},
\[
    0
    =\widehat{S_f}(x,y)+\alpha-\bigl[u(y)-u(x)\bigr]
    =D_u(x,y)+f(x).
\]
Since both terms on the right-hand side are nonnegative in each case, the
potential term vanishes, forcing $\xi(t)\in X$ for all $t\in\RR$ in
continuous time and $\xi(i)\in X$ for all $i\in\ZZ$ in discrete time.
Hence $\widetilde{\mathcal A}_f$ projects into $X$, contains $\Gamma$,
and is a graph over its projection by
Proposition~\ref{a:prop:aubry}\textup{(i)}, so
$\widetilde{\mathcal A}_f=\Gamma$.

\subsection{Full spatial coercivity}\label{d:tw:isoproof}\label{p:sec:isolation}

By Proposition~\ref{prop:coercivity-hyperbolicity}, it
suffices to obtain a positive lower bound for the fixed-duration second
variation in every spatial direction. The unperturbed second variation is
nonnegative by static minimality, while the potential contributes its
spatial Hessian along $X$.

\smallskip
\noindent\emph{\textbf{Discrete periodic orbits.}}
Write $z_i=(q_i,p_i)$ along $\Gamma$ with indices read modulo $P$, so
that the $P$-periodic configuration $\xi=(q_i)_{i\in\ZZ}$ in $\Tor$ is
static for $S$. By Lemma~\ref{lem:discrete-bridge}
and~\eqref{eq:discrete-potential-action}, $\widehat S$ and
$\widehat{S_f}(q',Q')=\widehat S(q',Q')+f(q')$ are $C^2$ near each pair $(q_i,q_{i+1})$
and locally generate $F$ and $F_f$ near $z_i$. Let $Q_S(U,U)$ and
$Q_{S_f}(U,U)$ denote the second variations of $\mathcal I^{S,0}$ and
$\mathcal I^{S_f,0}$ along $\xi$ on finitely supported real sequences
$U=(U_i)_{i\in\ZZ}$ in $\RR^d$ via
$q_i(\lambda):=q_i+\lambda U_i\pmod{\ZZ^d}$. Every finite segment of
$\xi$ minimizes $\mathcal I^{S,0}$ with fixed endpoints in $\Tor$, so
$Q_S(U,U)\ge 0$. Since $\dim X=0$,~\eqref{eq:perturbation-hessian} gives
$D^2f(q_i)=2\delta\,\id$ for all $i\in\ZZ$, and therefore
\begin{equation}\label{d:tw:coercive}
    Q_{S_f}(U,U)=Q_S(U,U)+2\delta\sum_{i\in\ZZ}|U_i|^2
          \ge 2\delta\sum_{i\in\ZZ}|U_i|^2.
\end{equation}

\smallskip
\noindent\emph{\textbf{Time-periodic orbits.}}
Let $q:\mathbb R\to M$ be the $P$-periodic spatial projection of
$\Gamma$, and let $Q_L(U,U)$ and $Q_{L_f}(U,U)$ denote the fixed-time
second variations of $L$ and $L_f$ along $q$ on compactly supported
$C^1$ real spatial variation fields $U$ via $q_s(t)=\exp_{q(t)}(sU(t))$. Since
every finite subarc of $q$ minimizes the fixed-time $L$-action with fixed
endpoints, $Q_L(U,U)\ge 0$. Such a variation lifts to
$(U,0)\in T_x(M\times\mathbb T)$ at $x=(q(t),t\bmod 1)\in X$, where
$T_xX=\mathbb R(\dot q(t),1)$. Since the tangent direction to $X$ has
time component $1$, no nonzero purely spatial variation is tangent to
$X$. Quantitatively,
\[
    \bigl|\Pi_{N_xX}(U,0)\bigr|_g^2
    =|U|_g^2-\frac{|\langle U,\dot q\rangle|^2}{1+|\dot q|_g^2}
    \ge \frac{|U|_g^2}{1+\sup_t|\dot q(t)|_g^2}.
\]
Because $\d f|_X=0$,~\eqref{eq:perturbation-hessian} and $Q_L(U,U)\ge 0$
yield
\begin{equation}\label{p:eq:spectral-gap}
    Q_{L_f}(U,U)
    =Q_L(U,U)+\int_{\mathbb R}\nabla^2 f(x)\bigl[(U,0),(U,0)\bigr]\,\d t
    \ge c_0\int_{\mathbb R}|U(t)|_g^2\,\d t,
\end{equation}
where $c_0:=2\delta/\bigl(1+\sup_t|\dot q(t)|_g^2\bigr)>0$.

\smallskip
\noindent\emph{\textbf{Autonomous equilibria.}}
At an equilibrium $\Gamma=\{(x_0,0)\}$, let $Q_L(U,U)$ and $Q_{L_f}(U,U)$
denote the fixed-time second variations of $L$ and $L_f$ along
$q(t)\equiv x_0$.
Since $X=\{x_0\}$ and $N_{x_0}X=T_{x_0}M$,
\eqref{eq:perturbation-hessian} and $Q_L(U,U)\ge 0$ give
\[
    Q_{L_f}(U,U)
    =Q_L(U,U)+2\delta\int_{\mathbb R}|U(t)|_g^2\,\d t
    \ge 2\delta\int_{\mathbb R}|U(t)|_g^2\,\d t.
\]

Proposition~\ref{prop:coercivity-hyperbolicity} therefore gives the
hyperbolicity of $\Gamma$ in all three cases.

\subsection{Energy-level reduction for autonomous periodic orbits}\label{a:sec:isolation}

Let $\Gamma$ be a nonconstant autonomous periodic orbit of least period
$P>0$, with spatial projection $q$, nowhere-vanishing velocity
$v:=\dot q$, and orthogonal projection $\Pi_N(t)$ onto
$N_{q(t)}X=v(t)^\perp$. Since $T_{q(t)}X=\mathbb R v(t)$,
\eqref{eq:perturbation-hessian} gives
\[
    \nabla^2 f(q(t))[w,w]=2\delta\,|\Pi_N(t)w|_g^2
    \quad \text{for all } w\in T_{q(t)}M.
\]
Time-translation invariance leaves the flow direction neutral, while the
added Hessian controls the normal directions. We therefore verify the
reduced coercivity criterion. Following
\cite[\S5]{CI1999}, we use free-time minimality to show
that the reduced second variation is nonnegative for $L$ and gains normal
coercivity from $f$.

Set $m(t):=D^2_{vv}L(q(t),v(t))[v(t),v(t)]>0$. For a compactly supported
$C^1$ real spatial variation field $U$ along $q$, set
$q_s(t):=\exp_{q(t)}(sU(t))$, let $Q_L(U,U)$ and $Q_{L_f}(U,U)$ denote the
fixed-time second variations of $L$ and $L_f$ along $q$, and define
\[
    \mathcal E(U)(t)
    :=\left.\frac{\d}{\d s}\right|_{s=0}
      E_L\bigl(q_s(t),\dot q_s(t)\bigr).
\]
For $h\in C_c^0(\RR)$, vary the path as $q_s$ and the time density as
$\rho_s=1+sh$. On a finite interval containing the supports of $U$ and
$h$, the static curve $q$ minimizes the $(L+\alpha)$-action with free
duration. Applying the time-reparametrization formulas of
Lemma~\ref{a:lem:time-reparametrization} at $\rho=1$ gives, upon
completing the square in $h$,
\[
\begin{aligned}
    0
    &\le Q_L(U,U)-2\int_{\mathbb R} h\,\mathcal E(U)\,\d t
         +\int_{\mathbb R} m h^2\,\d t \\
    &= \widehat Q_L(U,U)
       +\int_{\mathbb R} m\left(h-\frac{\mathcal E(U)}{m}\right)^2\d t,
\end{aligned}
\]
where
\[
    \widehat Q_L(U,U):=Q_L(U,U)-\int_{\mathbb R}\frac{\mathcal E(U)^2}{m}\,\d t.
\]
Minimizing over $h$ by taking $h=\mathcal E(U)/m\in C_c^0(\RR)$ gives
$\widehat Q_L(U,U)\ge 0$.

Since $f$ is independent of velocity and $\d f|_X=0$, the coefficient $m$
and the first variation of energy $\mathcal E(U)$ are the same for $L$
and $L_f$. Consequently,
\begin{equation}\label{a:eq:reduced-coercivity}
\begin{aligned}
    \widehat Q_{L_f}(U,U)
    &:= Q_{L_f}(U,U)-\int_{\mathbb R}\frac{\mathcal E(U)^2}{m}\,\d t \\
    &= \widehat Q_L(U,U)+2\delta\int_{\mathbb R}|\Pi_N U|_g^2\,\d t
     \ge 2\delta\int_{\mathbb R}|\Pi_N U|_g^2\,\d t.
\end{aligned}
\end{equation}
Thus the reduced second variation of $L_f$ satisfies the coercivity
hypothesis of Proposition~\ref{prop:reduced-coercivity-hyperbolicity}.
Hence $\Gamma$ is hyperbolic in its energy level, completing the proof of
Proposition~\ref{prop:isolation-hyperbolicity}.

\section{Stability}\label{sec:stability}

To deduce openness in Theorems~\ref{a:thm:main}, \ref{p:thm:main},
and~\ref{d:tw:main}, it would suffice to establish stability under
potential perturbations $f\in C^2(\mathcal M)$. We instead prove
stability under general perturbations in the broader system spaces
below.

We consider the following spaces of systems:
\begin{enumerate}
\item[(i)] $\mathscr L_{\mathrm{aut}}$, the space of autonomous $C^2$
Tonelli Lagrangians on $M$,
\item[(ii)] $\mathscr L_{\mathrm{per}}$, the space of complete
time-periodic $C^2$ Tonelli Lagrangians on $M$, and
\item[(iii)] $\mathscr F$, the space of $C^1$ exact symplectic twist
diffeomorphisms of $\mathbb A^d$ admitting a $C^2$ generating function
satisfying~\textup{(S1)--(S3)}.
\end{enumerate}
The first two spaces carry the relative $C^2$ compact-open topology, and
$\mathscr F$ carries the relative $C^1$ compact-open topology.

In the continuous-time spaces $\mathscr L_{\mathrm{aut}}$ and
$\mathscr L_{\mathrm{per}}$, write $\mathcal L_{L'}$, $H_{L'}$,
$\Phi_t^{L'}$, and $\alpha_{L'}$ for the Legendre transformation, dual
Hamiltonian, Hamiltonian flow, and critical value of $L'$. By fibrewise
strict convexity, superlinearity, completeness of the limiting flow, and
continuous dependence for ODEs, convergence $L'\to L$ in
$\mathscr L_{\mathrm{aut}}$ or $\mathscr L_{\mathrm{per}}$ implies
\[
    \mathcal L_{L'}^{\pm 1}\to\mathcal L_L^{\pm 1}\text{ in }C^1_{\mathrm{loc}},\qquad
    H_{L'}\to H_L\text{ in }C^2_{\mathrm{loc}},\qquad
    X_{H_{L'}}\to X_{H_L}\text{ in }C^1_{\mathrm{loc}},
\]
together with $\Phi_t^{L'}\to\Phi_t^L$ and $\varphi_t^{L'}\to\varphi_t^L$
in $C^1_{\mathrm{loc}}$ uniformly on bounded time intervals.

\begin{proposition}[Stability]
\label{prop:stability}\label{a:prop:hyperbolic-aubry-stability}\label{p:prop:hyperbolic-aubry-stability}\label{d:tw:stability}
Consider a system in one of the spaces $\mathscr L_{\mathrm{aut}}$,
$\mathscr L_{\mathrm{per}}$, or $\mathscr F$. Suppose that its lifted
Aubry set consists of a single hyperbolic periodic orbit $\Gamma$, or of
a single hyperbolic equilibrium in the autonomous setting.

Then the lifted Aubry set of every sufficiently close system in the same
space consists of a single hyperbolic orbit of the same type as $\Gamma$.
In the time-periodic and discrete settings, its least period is the same
as that of $\Gamma$.
\end{proposition}

\begin{proof}
The key point is the persistence and local isolation of hyperbolic
orbits~\cite[Chapter 5]{brin2002introduction}. Hyperbolicity provides a nearby
hyperbolic continuation and a fixed neighborhood in which this
continuation is the maximal invariant set. For a nonconstant autonomous
periodic orbit, this isolation holds within each nearby energy level.
Upper semicontinuity (Appendix~\ref{app:usc-continuous}) then confines
the perturbed Aubry set to the isolating neighborhood, and its
nonemptiness and invariance force it to coincide with the continued
orbit.

\smallskip
\noindent\emph{\textbf{Step 1. Hyperbolic continuation and local isolation.}}
We first record the local consequence of hyperbolicity that will
identify the perturbed Aubry set. For a local diffeomorphism $G$ defined
on an open set $U$ and its inverse $G^{-1}$, write
\[
    \operatorname{Inv}(U,G)
    :=\{z\in U:G^k(z)\in U\text{ for every }k\in\mathbb Z\}
\]
for the maximal $G$-invariant subset of $U$.
Let $\Gamma_0=\{z_0,\ldots,z_{n-1}\}$ be a hyperbolic periodic orbit of
least period $n\ge 1$, with $G_0(z_i)=z_{i+1}$ and indices read modulo
$n$, of a $C^1$ local diffeomorphism $G_0$. By hyperbolic continuation
\cite[Proposition~5.5.3]{brin2002introduction}, there exists a
relatively compact open neighborhood $\mathcal U$ of $\Gamma_0$ such
that every local diffeomorphism $G$ sufficiently $C^1$-close to $G_0$ on
$\overline{\mathcal U}$ admits a continued hyperbolic periodic orbit
$\Gamma_G=\{z_0(G),\ldots,z_{n-1}(G)\}$ of the same least period $n$
with $G(z_i(G))=z_{i+1}(G)$, $z_i(G)\to z_i$ as $G\to G_0$, and
\begin{equation}\label{eq:hyperbolic-isolating}
    \operatorname{Inv}(\mathcal U,G)=\Gamma_G.
\end{equation}
Indeed, take $\mathcal U:=\bigcup_{i=0}^{n-1}U_i$ with pairwise disjoint
open neighborhoods $U_i$ of $z_i$ within the uniform shadowing
uniqueness radius \cite[Theorem~5.3.1]{brin2002introduction} satisfying
$G_0(\overline{U_i})\cap\overline{U_j}=\varnothing$ for $j\ne i+1$. For
$G$ sufficiently $C^1$-close to $G_0$ on $\overline{\mathcal U}$, we
have $z_i(G)\in U_i$ and $G(U_i)\cap\mathcal U\subset U_{i+1}$, so every
full $G$-orbit in $\mathcal U$ visits the $U_i$ in cyclic order and
coincides with $\Gamma_G$ by shadowing uniqueness.

\smallskip
\noindent\emph{\textbf{Step 2. Localization of the Aubry set.}}
We now use upper semicontinuity to place the perturbed Aubry set in the
isolating neighborhood. Two points $x,y\in\mathcal A$ belong to the same
\emph{static class} if
\[
    h(x,y)+h(y,x)=0.
\]
By Proposition~\ref{a:prop:aubry}\textup{(ii),(iv)}, the projection of
every Aubry orbit is contained in a single static class. Since
$\widetilde{\mathcal A}=\Gamma$, the projected Aubry set $\mathcal A$
therefore consists of one static class.
Proposition~\ref{lem:continuous-usc}, together with metrizability of the
chosen topologies, gives upper semicontinuity of the lifted Aubry set at
the unperturbed system.

In the autonomous setting, setting $\Gamma^*:=\mathcal L_L(\Gamma)$ and
$\widetilde{\mathcal A}^*(L'):=\mathcal L_{L'}(\widetilde{\mathcal A}(L'))$,
the local convergence $\mathcal L_{L'}\to\mathcal L_L$ implies that
upper semicontinuity also holds in $T^*M$.

\smallskip
\noindent\emph{\textbf{Step 3. Identification with the continued orbit.}}
We first combine Steps~1 and~2 in the three cases where the isolating
map acts on a fixed phase space or a fixed time section:
\begin{itemize}
\item \emph{Twist maps.} Applying~\eqref{eq:hyperbolic-isolating} to $F$
along the hyperbolic periodic orbit $\Gamma\subset\mathbb A^d$ of least
period $P$ gives an open neighborhood $\mathcal U\subset\mathbb A^d$ of
$\Gamma$ and, for every $G\in\mathscr F$ sufficiently close to $F$, a
continued hyperbolic periodic orbit $\Gamma_G$ of least period $P$ with
$\operatorname{Inv}(\mathcal U,G)=\Gamma_G$. By Step~2 and
$G$-invariance of $\widetilde{\mathcal A}(S_G)$, every sufficiently
close $G\in\mathscr F$ (with generating function $S_G$) satisfies
\[
    \varnothing\ne\widetilde{\mathcal A}(S_G)
    \subset\operatorname{Inv}(\mathcal U,G)
    =\Gamma_G.
\]

\item \emph{Time-periodic Lagrangians.} Let $\mathcal P$ and
$\mathcal P_{L'}$ denote the time-$1$ maps of $\varphi_t^L$ and
$\varphi_t^{L'}$ on $\Sigma_0:=TM\times\{0\}$, so
$\mathcal P_{L'}\to\mathcal P$ in $C^1_{\mathrm{loc}}$ on $\Sigma_0$ as
$L'\to L$. Applying~\eqref{eq:hyperbolic-isolating} to $\mathcal P$
along the hyperbolic $P$-cycle $\Gamma\cap\Sigma_0$ gives an open
neighborhood $\mathcal U\subset\Sigma_0$ and, for every
$L'\in\mathscr L_{\mathrm{per}}$ sufficiently close to $L$, a continued
hyperbolic periodic orbit $\Gamma_{L'}$ of least integer period $P$ with
$\operatorname{Inv}(\mathcal U,\mathcal P_{L'})=\Gamma_{L'}\cap\Sigma_0$.
Choosing an open neighborhood $W$ of $\Gamma$ in $TM\times\mathbb T$
with $W\cap\Sigma_0\subset\mathcal U$, Step~2 and
$\mathcal P_{L'}$-invariance of $\widetilde{\mathcal A}(L')\cap\Sigma_0$
yield, for all $L'\in\mathscr L_{\mathrm{per}}$ sufficiently close to
$L$,
\[
    \varnothing\ne\widetilde{\mathcal A}(L')\cap\Sigma_0
    \subset\operatorname{Inv}(\mathcal U,\mathcal P_{L'})
    =\Gamma_{L'}\cap\Sigma_0.
\]

\item \emph{Autonomous equilibria.} When $\Gamma^*=\{z_0\}$ is a
hyperbolic equilibrium, $1$ is not an eigenvalue of $D\Phi_1^L(z_0)$, so
$DX_{H_L}(z_0)$ is invertible and the implicit function theorem gives a
unique nearby hyperbolic equilibrium $z_{L'}$ of $X_{H_{L'}}$ with
$z_{L'}\to z_0$. Applying~\eqref{eq:hyperbolic-isolating} with $n=1$ to
$\Phi_1^L$ at $z_0$ gives an open neighborhood $U\subset T^*M$ of $z_0$
with $\operatorname{Inv}(U,\Phi_1^{L'})=\{z_{L'}\}$ for every
$L'\in\mathscr L_{\mathrm{aut}}$ sufficiently close to $L$. By Step~2
and $\Phi_1^{L'}$-invariance of $\widetilde{\mathcal A}^*(L')$, every
such $L'$ satisfies
\[\varnothing\ne\widetilde{\mathcal A}^*(L')\subset\operatorname{Inv}(U,\Phi_1^{L'})=\{z_{L'}\}.\]
\end{itemize}

\smallskip
\noindent\emph{Autonomous periodic orbits.}
Unlike an equilibrium, a hyperbolic autonomous periodic orbit is locally
isolated only within its energy level, since it continues to a periodic
orbit on each nearby energy level. By Proposition~\ref{lem:continuous-usc},
$\alpha_{L'}\to\alpha_L$ as $L'\to L$, so we work in the perturbed
critical energy levels $H_{L'}^{-1}(\alpha_{L'})$.

When $\Gamma^*$ has least period $P>0$, choose a smooth local
hypersurface $\Sigma\subset T^*M$ transverse to $X_{H_L}(z_0)$ at
$z_0\in\Gamma^*$ with $\Gamma^*\cap\overline\Sigma=\{z_0\}$. Since
$H_L|_\Sigma$ is a submersion at $z_0$,
$H_{L'}-\alpha_{L'}\to H_L-\alpha_L$ in $C^2_{\mathrm{loc}}$, and
$X_{H_{L'}}\to X_{H_L}$ in $C^1_{\mathrm{loc}}$, the energy slices
$\Sigma\cap H_{L'}^{-1}(\alpha_{L'})$ converge in $C^2$ to
$\Sigma\cap H_L^{-1}(\alpha_L)$ near $z_0$ as $L'\to L$. After
identifying these energy slices with a fixed disk on small neighborhoods
$D_1\Subset D_0\subset\Sigma$ of $z_0$, the corresponding Poincar\'e
return maps
$\mathcal P_{L'}^{\pm 1}:D_1\cap H_{L'}^{-1}(\alpha_{L'})\to D_0\cap H_{L'}^{-1}(\alpha_{L'})$
converge in $C^1$ to $\mathcal P_L^{\pm 1}$.
Applying~\eqref{eq:hyperbolic-isolating} with $n=1$ to $\mathcal P_L$
gives, for all $L'\in\mathscr L_{\mathrm{aut}}$ sufficiently close to
$L$, a continued hyperbolic fixed point
$z_{L'}\in D_1\cap H_{L'}^{-1}(\alpha_{L'})$ with
$\operatorname{Inv}\bigl(D_1\cap H_{L'}^{-1}(\alpha_{L'}),\mathcal P_{L'}\bigr)=\{z_{L'}\}$,
whose $\Phi_t^{L'}$-orbit $\Gamma^*_{L'}\subset H_{L'}^{-1}(\alpha_{L'})$
is a nonconstant hyperbolic periodic orbit. Choose an open neighborhood
$U$ of $\Gamma^*$ in $T^*M$ with $U\cap D_0\subset D_1$ such that
$\Phi_t^{L'}(z)$ enters $D_1$ within time $(0,2P)$ for all $z\in U$ and
all $L'$ sufficiently close to $L$. By Step~2,
$\varnothing\ne\widetilde{\mathcal A}^*(L')\subset U\cap H_{L'}^{-1}(\alpha_{L'})$
for all $L'$ sufficiently close to $L$, so every $\Phi_t^{L'}$-orbit in
$\widetilde{\mathcal A}^*(L')$ meets $D_1\cap H_{L'}^{-1}(\alpha_{L'})$,
and by invariance of $\widetilde{\mathcal A}^*(L')$ all of its forward
and backward return iterates under $\mathcal P_{L'}$ remain in
$\widetilde{\mathcal A}^*(L')\cap D_0\subset U\cap D_0\subset D_1$.
Therefore, for all $L'$ sufficiently close to $L$,
\[
    \varnothing\ne\widetilde{\mathcal A}^*(L')\cap D_1
    \subset\operatorname{Inv}\bigl(D_1\cap H_{L'}^{-1}(\alpha_{L'}),\mathcal P_{L'}\bigr)
    =\{z_{L'}\}.
\]
Hence every orbit in $\widetilde{\mathcal A}^*(L')$ passes through
$z_{L'}$, so $\widetilde{\mathcal A}^*(L')=\Gamma^*_{L'}$, and
$\Gamma_{L'}:=\mathcal L_{L'}^{-1}(\Gamma^*_{L'})$ is a nonconstant
hyperbolic periodic orbit of $L'$.

In every case, a nonempty invariant subset of a single periodic orbit or
equilibrium coincides with the entire orbit. Flowing for one unit of time
in the time-periodic setting and conjugating via $\mathcal L_{L'}^{-1}$
in the autonomous setting completes the proof.
\end{proof}

\begin{proof}[Proof of Theorems~\ref{a:thm:main}, \ref{p:thm:main}, and~\ref{d:tw:main}]
\emph{Density.}
Fix $f_0\in C^2(\mathcal M)$ and $\varepsilon>0$. The system with
potential $f_0$ satisfies the same hypotheses: in particular,
\textup{(L3)} is invariant under adding potentials, and
\textup{(S1)--(S3)} are preserved by~\eqref{d:tw:kick}.

Applying the appropriate closing proposition
\textup{(}Proposition~\ref{d:tw:closing}, \ref{p:prop:closing},
or~\ref{a:prop:closing}\textup{)} to this system gives a potential $f_1$
with $\|f_1\|_{C^2}<\varepsilon/2$ such that the lifted Aubry set of the
system with potential $f_0+f_1$ contains a periodic orbit $\Gamma$, or
possibly an equilibrium in the autonomous setting.
Proposition~\ref{prop:isolation-hyperbolicity} then gives a further
potential $f_2$ with $\|f_2\|_{C^2}<\varepsilon/2$ such that the system
with potential $f:=f_0+f_1+f_2$ has lifted Aubry set exactly $\Gamma$,
and $\Gamma$ is hyperbolic. Since
\[
    \|f-f_0\|_{C^2}
    \le \|f_1\|_{C^2}+\|f_2\|_{C^2}
    <\varepsilon,
\]
this proves density.

\smallskip
\noindent\emph{Openness.}
The maps $f\mapsto L_f$ in continuous time and
$f\mapsto F_f=F\circ K_f$ in discrete time are continuous from the $C^2$
potential space into the corresponding system spaces of this section.
Proposition~\ref{prop:stability} therefore gives openness.
\end{proof}

\section{Consequences}\label{sec:consequences}
We collect several consequences of the main theorems and of
the arguments developed in their proofs.

\subsection{Cohomology classes}\label{subsec:cohomology}

\begin{corollary}\label{cor:cohomology}\label{a:cor:cohomology}\label{p:cor:cohomology}\label{d:tw:mane-problem-iii}
Consider any of the three settings:
\begin{enumerate}
\item[(i)] an autonomous $C^2$ Tonelli Lagrangian $L:TM\to\mathbb R$ on a
closed connected smooth manifold $M$, with potential space $C^2(M)$,
cohomology space $V=H^1(M;\mathbb R)$, and $L_{f,c}:=L_f-\eta_c$ for a
smooth closed $1$-form $\eta_c$ representing $c\in V$,
\item[(ii)] a time-periodic $C^2$ Tonelli Lagrangian
$L:TM\times\mathbb T\to\mathbb R$ satisfying~\textup{(L1)--(L3)}, with
potential space $C^2(M\times\mathbb T)$, cohomology space
$V=H^1(M;\mathbb R)$, and $L_{f,c}:=L_f-\eta_c$, or
\item[(iii)] a $C^2$ generating function $S:\RR^d\times\RR^d\to\RR$ of an
exact symplectic twist map $F:\mathbb A^d\to\mathbb A^d$
satisfying~\textup{(S1)--(S3)}, with potential space $C^2(\Tor)$,
cohomology space $V=H^1(\Tor;\RR)=\RR^d$, and
$S_{f,c}(\widetilde q,\widetilde Q):=S_f(\widetilde q,\widetilde Q)-\langle c,\widetilde Q-\widetilde q\rangle$
for $c\in V$.
\end{enumerate}
Then there exists a residual subset $\mathcal O\subset C^2(\mathcal M)$
such that, for every $f\in\mathcal O$, the set $\mathcal H(f)\subset V$ of
cohomology classes $c$ at which the lifted Aubry set consists of a
single hyperbolic periodic orbit \textup{(}or, in~\textup{(i)}, a single
hyperbolic equilibrium\textup{)} is open and dense in $V$.
\end{corollary}

\begin{proof}
For each fixed cohomology class $c\in V$, applying
Theorem~\ref{a:thm:main}, \ref{p:thm:main}, or~\ref{d:tw:main} to
$L_{0,c}$ or $S_{0,c}$ gives an open and dense set of potentials.
Intersect these sets over a countable dense subset $D\subset V$ to
obtain a residual set $\mathcal O\subset C^2(\mathcal M)$. For every
$f\in\mathcal O$, the set $\mathcal H(f)$ contains $D$ and is therefore
dense. Choosing smooth closed representatives $\eta_c$
linearly in $c\in V$ in continuous time makes $c\mapsto L_{f,c}$ (and
likewise $c\mapsto S_{f,c}$ in discrete time) continuous, so openness of
$\mathcal H(f)$ follows from Proposition~\ref{prop:stability}.
\end{proof}

In particular, Corollary~\ref{cor:cohomology}\textup{(i)} answers
affirmatively Problem~III of Ma\~n\'e~\cite{Mane1996} in the $C^2$
topology.

\subsection{Twist maps on the annulus}\label{subsec:one-dimension}

We next consider exact symplectic twist maps in dimension $d=1$, where
the phase space is the annulus $\mathbb A^1=\mathbb T\times\RR$ and
$S_{f,c}(\widetilde q,\widetilde Q):=S_f(\widetilde q,\widetilde Q)-c(\widetilde Q-\widetilde q)$
for $c\in\RR$. The generating equations~\textup{(S2)} for
$S_{f,c}$ shift the momentum by $-c$, so the twist map $F_{f,c}$
generated by $S_{f,c}$ satisfies
$F_{f,c}=\tau_{-c}\circ F_f\circ\tau_c$, where
$\tau_c(q,p):=(q,p+c)$. Throughout this subsection, we identify
lifted Aubry sets and minimizing measures of $S_{f,c}$ with
$F_f$-invariant subsets and measures in $\mathbb A^1$ via $\tau_c$,
writing $\widetilde{\mathcal A}_{f,c}:=\tau_c\bigl(\widetilde{\mathcal A}(S_{f,c})\bigr)$.
For the lift
$\widetilde F_f:\RR\times\RR\to\RR\times\RR$ generated by $S_f$, the
displacement $(q,p)\mapsto \pi_1(\widetilde F_f(\widetilde q,p))-\widetilde q$
descends to a continuous function on $\mathbb A^1$, and the rotation
number of a compactly supported $F_f$-invariant Borel probability
measure $\mu$ is defined by
$\rho(\mu):=\int_{\mathbb A^1}\bigl(\pi_1(\widetilde F_f(\widetilde q,p))-\widetilde q\bigr)\,\d\mu(q,p)$.
Arnaud and Zavidovique~\cite[Theorem~1.2]{AZ23a} constructed a locally
Lipschitz selection of normalized backward weak KAM solutions across all
cohomology classes. Generically, the normalized solution is unique at
every class, so their locally Lipschitz selection is canonically
determined, yet fails to be $C^1$.

\begin{corollary}\label{cor:one-dimension}\label{d:cor:unique-selection}
Assume $d=1$, and let $S:\RR\times\RR\to\RR$ be a $C^2$ generating
function of an exact symplectic twist map $F:\mathbb A^1\to\mathbb A^1$
satisfying~\textup{(S1)--(S3)}. For every
$2\le k\le\infty$, there exists a residual subset
$\mathcal R^k\subset C^k(\mathbb T)$ \textup{(}endowed with its $C^k$
topology\textup{)} such that, for every $f\in\mathcal R^k$, the
following hold:
\begin{enumerate}
\item[(a)] For every $c\in\RR$, the system at cohomology class $c$
admits a unique $c$-minimizing measure,
\[
    \mathfrak M_{f,c}=\{\mu_{f,c}\},
\]
with rotation number $\rho_f(c):=\rho(\mu_{f,c})$. Its
support, the lifted Mather set
$\widetilde{\mathcal M}_{f,c}:=\operatorname{supp}(\mu_{f,c})$, is a
single hyperbolic periodic orbit whenever $\rho_f(c)\in\mathbb Q$, and
an invariant circle or a minimal Cantor set whenever
$\rho_f(c)\in\RR\setminus\mathbb Q$. Furthermore, the projected Aubry
set $\mathcal A_{f,c}$ consists of a single static class, and there
exists a unique backward weak KAM solution $u_{f,c}\in C^0(\mathbb T)$
for $S_{f,c}$ normalized by $u_{f,c}(0)=0$.
\item[(b)] The unique normalized solutions form a locally Lipschitz map
\[
    u_f:\mathbb T\times\RR\longrightarrow\RR,
    \qquad
    (q,c)\longmapsto u_{f,c}(q),
\]
satisfying
\[
    \|u_{f,c}-u_{f,c'}\|_{C^0(\mathbb T)}\le |c-c'|
    \qquad\text{for all }c,c'\in\RR.
\]
Moreover, $F_f$ is not $C^0$-integrable, and consequently
$u_f\notin C^1(\mathbb T\times\RR)$.
\end{enumerate}
\end{corollary}

\begin{proof}
Fix $2\le k\le\infty$. Because one-dimensional
Aubry--Mather theory already provides minimizing periodic orbits at
every rational rotation number, no $C^2$ closing step is
needed.

For each $r\in\mathbb Q$, let $\mathcal G_r^k\subset C^k(\mathbb T)$
consist of the potentials $f$
for which there exists $c\in\RR$ such that
$\widetilde{\mathcal A}_{f,c}$ is a single hyperbolic periodic orbit of
rotation number $r$. To prove density in $C^k(\mathbb T)$,
fix $f_0\in C^k(\mathbb T)$ and choose an $r$-minimizing periodic orbit
$\Gamma$ together with a supporting class $c\in\partial\beta_{f_0}(r)$
for Mather's minimal average action $\beta_{f_0}$, so that
$\Gamma\subset\widetilde{\mathcal A}_{f_0,c}$
\cite{Bangert1988,Gol01,Zavidovique2025}. Since $X=\pi(\Gamma)$ is
finite, Proposition~\ref{prop:isolation-hyperbolicity} and
Remark~\ref{rem:higher-regularity-isolation} yield a smooth perturbation
$g\in C^\infty(\mathbb T)$, arbitrarily small in $C^k(\mathbb T)$, such
that $\widetilde{\mathcal A}_{f_0+g,c}=\Gamma$ and $\Gamma$ is hyperbolic
for $F_{f_0+g}$. Thus $\mathcal G_r^k$ is dense in $C^k(\mathbb T)$. It is also open: for
$f\in\mathcal G_r^k$, fix a corresponding class $c$ and apply
Proposition~\ref{prop:stability} (together with the
continuity of the inclusion
$C^k(\mathbb T)\hookrightarrow C^2(\mathbb T)$). For every nearby
potential, the Aubry set at this same class is the hyperbolic
continuation of the original orbit. Its period and winding number are
unchanged, so its rotation number remains $r$.
Set
\[
    \mathcal R^k:=\bigcap_{r\in\mathbb Q}\mathcal G_r^k,
\]
which is residual in $C^k(\mathbb T)$, and fix $f\in\mathcal R^k$. For
each rational $r$, choose $c_r$ and $\Gamma_r$ as above. The invariant
probability measure on $\Gamma_r$ is $c_r$-minimizing and has rotation
number $r$, so $c_r\in\partial\beta_f(r)$. Every $r$-minimizing measure
is therefore $c_r$-minimizing and hence supported on $\Gamma_r$.
Consequently, the $r$-minimizing measure is unique and its support is a
hyperbolic periodic orbit.

By classical one-dimensional Aubry--Mather
theory~\cite{Bangert1988,Gol01,Zavidovique2025}, for each $c\in\RR$ all
$c$-minimizing measures share a single rotation number $\rho_f(c)$ and
are hence $\rho_f(c)$-minimizing, and when $\rho_f(c)\in\RR\setminus\mathbb Q$
the minimizing measure is unique and supported on an invariant circle or
a minimal Cantor set. Combined with the rational case above, this yields
$\mathfrak M_{f,c}=\{\mu_{f,c}\}$ for every $c\in\RR$ with the asserted
support.

Each static class supports an ergodic $c$-minimizing measure
\cite[Section~8]{GaribaldiThieullen2011}. Hence $\mathcal A_{f,c}$ has a
single static class, and therefore the backward weak KAM solution
$u_{f,c}$ normalized by $u_{f,c}(0)=0$ is
unique~\cite[Corollary~9.2]{GaribaldiThieullen2011}, proving~\textup{(a)}.

The normalized locally Lipschitz selection constructed in
\cite[Theorem~1.2]{AZ23a} must therefore coincide with $u_f$. This gives
the asserted local Lipschitz regularity and the $1$-Lipschitz estimate
in $c$. Finally, $f\in\mathcal G_0^k$ implies that $F_f$ has a hyperbolic
fixed point, which excludes $C^0$-integrability~\cite{Arn09}.
By~\cite[Theorem~1.6]{AZ23a}, it follows that
$u_f\notin C^1(\mathbb T\times\RR)$.
\end{proof}

\subsection{Regular critical subsolutions}\label{subsec:regular-subsolutions}

\begin{corollary}\label{cor:regular-subsolutions}\label{a:cor:regular-subsolutions}
Let $2\le k\le\infty$, let $M$ be a closed connected smooth manifold,
and let $L:TM\to\mathbb R$ be an autonomous $C^k$ Tonelli Lagrangian
with dual Hamiltonian $H$. There exists a subset
$\mathcal U_k\subset C^k(M)$, open and dense in the relative $C^2$
topology, such that for every $f\in\mathcal U_k$ the critical
Hamilton--Jacobi equation
\[
    H(q,\d u_q)-f(q)=\alpha_f
\]
admits a critical subsolution $u\in C^k(M)$ strict outside
$\mathcal A(L_f)$.
\end{corollary}

\begin{proof}
Take $\mathcal U_k:=HP(L)\cap C^k(M)$, which is open and dense in the
relative $C^2$ topology by Theorem~\ref{a:thm:main} and density of
$C^k(M)$ in $C^2(M)$. Regularity of the critical subsolution then
follows from~\cite[Theorem~1]{Ber07smooth}.
\end{proof}

In particular, Corollary~\ref{cor:regular-subsolutions}
answers affirmatively the conjecture of Figalli and Rifford
\cite[Conjecture~6.4]{FR13} on the existence of smooth critical
subsolutions for a $C^2$-dense set of smooth potentials.

\subsection{Genericity in spaces of systems}\label{subsec:spaces-of-systems}

\begin{corollary}\label{cor:open-dense}\label{a:cor:lagrangian-open-dense}\label{p:cor:lagrangian-open-dense}\label{d:tw:twist-open-dense}
In each of the system spaces $\mathscr L_{\mathrm{aut}}$,
$\mathscr L_{\mathrm{per}}$, and $\mathscr F$ introduced in
Section~\ref{sec:stability}, the systems whose lifted Aubry set consists
of a single hyperbolic periodic orbit \textup{(}or, in
$\mathscr L_{\mathrm{aut}}$, a single hyperbolic equilibrium\textup{)}
form an open and dense subset.
\end{corollary}

\begin{proof}
Openness follows from Proposition~\ref{prop:stability}. Density follows
from Theorems~\ref{a:thm:main}, \ref{p:thm:main}, and~\ref{d:tw:main} and
continuity of potential perturbations in the topologies of
$\mathscr L_{\mathrm{aut}}$, $\mathscr L_{\mathrm{per}}$, and
$\mathscr F$. In $\mathscr L_{\mathrm{per}}$, first use
Corollary~\ref{p:cor:L3-density} to approximate a complete Tonelli
Lagrangian by a strongly complete one.
\end{proof}

\subsection{Smooth and analytic perturbations}\label{subsec:smooth-perturbations}

\begin{corollary}\label{cor:smooth-closing}\label{a:cor:smooth-closing}\label{p:cor:smooth-closing}\label{d:tw:trig-closing}
Consider one of the three variational settings of
Section~\ref{sec:framework}, assuming~\textup{(L3)} in the time-periodic
setting, and let $\mathcal M$ be the corresponding base manifold. For
every $\varepsilon>0$, there exists a potential $f\in C^\infty(\mathcal M)$
satisfying $\|f\|_{C^2}<\varepsilon$ and $\alpha_f=\alpha$ such that
$\widetilde{\mathcal A}_f$ consists of a single hyperbolic periodic
orbit \textup{(}or, in the autonomous setting, a single hyperbolic
equilibrium\textup{)}. Moreover, $f$ may be chosen in
$C^\omega(\mathcal M)$ whenever $\mathcal M$ carries a compatible
real-analytic structure, and as a real trigonometric polynomial whenever
$\mathcal M$ is a torus.
\end{corollary}

\begin{proof}
By Theorems~\ref{a:thm:main}, \ref{p:thm:main}, and~\ref{d:tw:main} and
density of the indicated class in $C^2(\mathcal M)$, choose a potential
$h$ in that class with $\|h\|_{C^2}<\varepsilon/2$ and the required
Aubry set, and set $f:=h+\alpha_h-\alpha$. Adding a constant preserves
the dynamics and $\widetilde{\mathcal A}_f$, while $\alpha_f=\alpha$ and
$\|f\|_{C^2}\le\|h\|_{C^2}+|\alpha_h-\alpha|\le 2\|h\|_{C^2}<\varepsilon$.
\end{proof}

\appendix

\section{Potentials comparable to squared distance}\label{a:app:estimates}

On any closed Riemannian manifold $(M,g)$, we construct for each
nonempty compact embedded $C^2$ submanifold $X\subset M$ without
boundary a potential $f_X\in C^2(M)$ satisfying two requirements
simultaneously: its $C^2$ norm is bounded by a constant independent of
$X$, and it coincides with the squared distance
$d_X(z)^2:=\operatorname{dist}_g(z,X)^2$ on a prescribed tubular
neighborhood of $X$.

For $r>0$, set $U_r:=\{z\in M:d_X(z)<r\}$, and for $x\in X$ let
$\Pi_{N_xX}:T_xM\to N_xX:=(T_xX)^{\perp_g}$ denote the $g$-orthogonal
projection, with $\Pi_{N_xX}=\operatorname{Id}_{T_xM}$ when $X$ is a
finite set. By tubular-neighborhood regularity
\cite[Proposition~4.2]{MantegazzaMennucci2003}, $d_X^2$ is $C^2$ near
$X$ with $d_X^2|_X=0$, $\nabla(d_X^2)|_X=0$, $|\nabla(d_X^2)|_g=2d_X$,
and
\begin{equation}\label{a:eq:distance-normal-hessian}
    \nabla^2(d_X^2)(x)[u,v]=2\langle\Pi_{N_xX}u,\Pi_{N_xX}v\rangle
    \quad \text{ for all } x\in X,\ u,v\in T_xM.
\end{equation}
In particular, by compactness of $X$, there always exists $r>0$ such
that $d_X^2\in C^2(U_r)$ and
$\sup_{z\in U_r}\|\nabla^2(d_X^2)(z)\|_{\mathrm{op}}\le 3$.

\begin{lemma}
\label{a:lem:majorant}\label{a:prop:distance-majorant}
There exists a constant $C_M\ge 1$, depending only on $(M,g)$, with the
following property. Let $X\subset M$ be a nonempty compact embedded
$C^2$ submanifold without boundary, and let $r>0$ be any radius such
that $d_X^2\in C^2(U_r)$ and
\begin{equation}\label{a:eq:tube-hessian-condition}
    \sup_{z\in U_r}\bigl\|\nabla^2(d_X^2)(z)\bigr\|_{\mathrm{op}}\le 3
\end{equation}
\textup{(}such a radius always exists\textup{)}. Then there exists a
function $f_X\in C^2(M)$ satisfying
\begin{equation}\label{a:eq:distance-majorant}
\begin{gathered}
    d_X^2\le f_X\le C_M d_X^2,\qquad
    |\nabla f_X|_g\le C_M d_X,\qquad
    \|f_X\|_{C^2}\le C_M,\\
    f_X|_X=0,\qquad \d f_X|_X=0,
\end{gathered}
\end{equation}
and
\begin{equation}\label{a:eq:exact}
    f_X=d_X^2\qquad\text{on }U_{r/3}.
\end{equation}
In particular, at every point $x\in X$ and for all $u,v\in T_xM$,
\begin{equation}\label{a:eq:normal_hessian}
    \nabla^2 f_X(x)[u,v]
    =2\langle\Pi_{N_xX}u,\Pi_{N_xX}v\rangle.
\end{equation}
\end{lemma}

\begin{proof}
If $X=M$, then $d_X\equiv 0$ and we simply take $f_X\equiv 0$. Assume
therefore that $X\ne M$. Throughout the proof, $C>0$ denotes a constant
depending only on $(M,g)$ whose value may increase from line to line.

\smallskip
\noindent\emph{\textbf{Step 1. Constructing a global smooth outer upper bound $b_X$.}}
Choose, independently of $X$, finitely many nested coordinate
neighborhoods $V_i\Subset U_i$ such that the $V_i$ cover the manifold,
with coordinate maps $\phi_i$ defined near $\overline{U_i}$ and a
partition of unity supported in the $V_i$.
Apply Fraenkel's regularized-distance construction
\cite[Theorem~1]{Fraenkel1979} to $E_i:=\phi_i(X\cap\overline{U_i})$
when $E_i\ne\varnothing$, and take the local function to be $1$
otherwise. Patching these local functions via the partition of unity
yields $\rho_X\in C^\infty(M\setminus X)$ satisfying
\[
    c\,d_X\le\rho_X\le C\,d_X,\qquad
    |\nabla\rho_X|_g\le C,\qquad
    \|\nabla^2\rho_X\|_{\mathrm{op}}\le C\,d_X^{-1},
\]
with $c,C>0$ depending only on $(M,g)$. Setting $b_X:=c^{-2}\rho_X^2$
cancels the $d_X^{-1}$ singularity in the second derivative and gives
$d_X^2\le b_X\le C\,d_X^2$, $|\nabla b_X|_g\le C\,d_X$, and
$\|\nabla^2 b_X\|_{\mathrm{op}}\le C$ on $M\setminus X$.

\smallskip
\noindent\emph{\textbf{Step 2. Gluing $d_X^2$ to $b_X$ across
$\{r/3\le d_X\le 2r/3\}$.}}
Fix a smooth function $\chi:[0,\infty)\to[0,1]$ with
$\chi\equiv 1$ on $[0,1/9]$ and $\chi\equiv 0$ on $[4/9,\infty)$, and
define $\chi_X\in C^2(M)$ by setting
$\chi_X(z):=\chi(d_X^2(z)/r^2)$ on $U_r$ and $\chi_X(z):=0$ outside
$U_r$. Set
\[
    f_X(z):=
    \begin{cases}
        \chi_X(z)\,d_X^2(z)+\bigl(1-\chi_X(z)\bigr)b_X(z), & z\notin X,\\
        0, & z\in X.
    \end{cases}
\]
Then $f_X=d_X^2$ on $U_{r/3}$ (yielding~\eqref{a:eq:exact},
$f_X|_X=\d f_X|_X=0$, and~\eqref{a:eq:normal_hessian}
by~\eqref{a:eq:distance-normal-hessian}) and $f_X=b_X$ outside $U_{2r/3}$,
so $f_X\in C^2(M)$ and $d_X^2\le f_X\le C\,d_X^2$ everywhere on $M$.

On the annulus $\Omega_X:=\{r/3\le d_X\le 2r/3\}$, where
$d_X$ is comparable to $r$, the chain rule and
\eqref{a:eq:tube-hessian-condition} give $|\nabla\chi_X|_g\le C\,r^{-1}$
and $\|\nabla^2\chi_X\|_{\mathrm{op}}\le C\,r^{-2}$. Meanwhile, the
difference $E:=d_X^2-b_X$ satisfies $|E|\le C\,r^2$ and
$|\nabla E|_g\le C\,r$ on $\Omega_X$. Differentiating
$f_X=b_X+\chi_X E$ shows that all cross terms have matching powers of $r$
that cancel out, giving $|\nabla f_X|_g\le C\,d_X$ and
$\|\nabla^2 f_X\|_{\mathrm{op}}\le C$ on $\Omega_X$. Combined with
the bounds on $U_{r/3}$ and $M\setminus U_{2r/3}$, this yields
\eqref{a:eq:distance-majorant} with a constant $C_M\ge 1$ depending only
on $(M,g)$.
\end{proof}

\section{A priori compactness and regularity of the minimal action}
\label{app:compact}\label{d:tw:appendix-superlinearity}\label{a:app:extremal-estimates}\label{p:app:extremal-estimates}\label{subsec:endpoint-estimates}

Throughout Appendices~\ref{app:compact}
and~\ref{a:subsec:semiconcavity-quadratic-contact}, we consider one of
the three systems of Section~\ref{sec:framework}, assuming~\textup{(L3)}
in the time-periodic setting. For the unperturbed system
($f=0$), all statements in Appendices~\ref{app:compact}
and~\ref{a:subsec:semiconcavity-quadratic-contact} require only
completeness of the background flow $\varphi^L$ rather
than~\textup{(L3)}. For $f\in C^2(\mathcal M)$ and $a\in\RR$,
we write $A_t^{f,a}$ and $T_t^{f,a,\pm}$ for the minimal action and
Lax--Oleinik operators of the perturbed system $L_f$ or $S_f$ at level
$a$.

The following a priori compactness bounds are standard
\textup{(}see~\cite{Mather1991,Fathi2008,Bernard2002Connecting,CISM2013}
and~\cite[Appendix~B]{Bernard2008Pseudographs} in continuous time,
and~\cite{GaribaldiThieullen2011,Zavidovique2025}
in discrete time\textup{)}.

\begin{proposition}
\label{p:lem:compact}\label{d:tw:displacement-bound}
For every $\tau>0$, there exist $\varepsilon_\tau\in(0,1]$ and
$B_\tau<\infty$, depending only on the background system, $\tau$, and
the spatial metric, such that for every $f\in C^2(\mathcal M)$ with
$\|f\|_{C^2}\le\varepsilon_\tau$:
\begin{enumerate}
\item[(i)]
In continuous time, every action-minimizing curve
$\gamma:[t_0,t_1]\to M$ for $L_f$, with $t_1-t_0\ge\tau$, satisfies
\[
    |\dot\gamma(s)|_g\le B_\tau
    \qquad(s\in[t_0,t_1]).
\]

\item[(ii)]
In discrete time, the minimum defining $\widehat{S_f}(q,Q)$ is attained for
every $q,Q\in\Tor$, and every realizing lift satisfies
\[
    |\widetilde Q-\widetilde q|\le B_\tau.
\]
\end{enumerate}
In the autonomous and discrete settings one may take
$\varepsilon_\tau=1$.
\end{proposition}

\begin{proof}
We outline how the uniform bounds follow for small $C^2$ potentials.

For~\textup{(i)}, cover $[t_0,t_1]$ by subintervals $[a,a+\tau]$ of
length $\tau$. On each subinterval, compare $\gamma|_{[a,a+\tau]}$ with
a constant-speed minimizing geodesic joining $\gamma(a)$ to
$\gamma(a+\tau)$, whose speed is at most $\operatorname{diam}_g(M)/\tau$.
For $\|f\|_{C^0}\le 1$, superlinearity of $L$ bounds the average
$L$-action of $\gamma|_{[a,a+\tau]}$ uniformly. Hence there exists
$s_*\in[a,a+\tau]$ with $|\dot\gamma(s_*)|_g\le R_\tau$, where $R_\tau$
depends only on $L$, $\tau$, and $g$.

In the autonomous setting, energy $H_f=H-f$ is conserved along $\gamma$.
Since $\|f\|_{C^0}\le 1$ and $H$ is superlinear, this yields
$|\dot\gamma(s)|_g\le B_\tau$ on $[a,a+\tau]$ with $\varepsilon_\tau=1$.

In the time-periodic setting, set
$K_\tau:=\{(q,v,\theta)\in TM\times\mathbb T:|v|_g\le R_\tau\}$.
Completeness of the background flow $\varphi^L$ places the
image of $K_\tau$ over $[-\tau,\tau]$ in a compact subset of
$TM\times\mathbb T$. For nonzero $f$, we use~\textup{(L3)} to ensure
that Proposition~\ref{prop:tonelli}\textup{(iii)} applies to the
minimizers of $L_f$ as well. Because $L_f=L+f$ preserves the
Legendre transform $\mathcal L_L$ and satisfies $H_f=H-f$, the
Hamiltonian vector fields $X_{H_f}$ converge to $X_H$ in
$C^1_{\mathrm{loc}}$ as $\|f\|_{C^2}\to 0$. By continuous dependence of
flows on compact sets over $[-\tau,\tau]$, there exist
$\varepsilon_\tau\in(0,1]$ and $B_\tau<\infty$ such that, whenever
$\|f\|_{C^2}\le\varepsilon_\tau$, every extremal of $L_f$ meeting
$K_\tau$ at some $s_*\in[a,a+\tau]$ satisfies $|\dot\gamma(s)|_g\le B_\tau$
for all $s\in[a,a+\tau]$.

For~\textup{(ii)}, identity~\eqref{eq:discrete-potential-action} shows
that the realizing lifts of $\widehat{S_f}(q,Q)$ coincide with those of
$\widehat S(q,Q)$ for every $f\in C^2(\Tor)$. Comparing with a lift satisfying
$|\widetilde Q-\widetilde q|\le\sqrt{d}$ and using~\textup{(S1)} and
superlinearity~\eqref{eq:discrete-coercivity} yields attainment and a
uniform bound $|\widetilde Q-\widetilde q|\le B_\tau$ with
$\varepsilon_\tau=1$.
\end{proof}

From Proposition~\ref{p:lem:compact}, standard endpoint-variation
estimates yield uniform Lipschitz and second-difference bounds for the
minimal action
\textup{(}see~\cite{Fathi2008,Bernard2008Pseudographs,FathiFigalli2010,CISM2013}
in continuous time and~\cite{GaribaldiThieullen2011,Zavidovique2025} in
discrete time\textup{)}.

\begin{proposition}
\label{prop:endpoint-estimates}\label{a:lem:action-continuity}
Fix $\tau>0$, and let $\varepsilon_\tau$ be as in
Proposition~\ref{p:lem:compact}. There exists $C_\tau>0$, depending only
on the background system, $\tau$, and $(\mathcal M,g)$, such that for
every $f\in C^2(\mathcal M)$ with $\|f\|_{C^2}\le\varepsilon_\tau$ and
every $a\in\RR$:
\begin{enumerate}
\item[(i)] For all compatible triples $(t,x,y)$ and $(t',x',y')$ with
admissible durations $t,t'\ge\tau$,
\[
    \bigl|A_t^{f,a}(x,y)-A_{t'}^{f,a}(x',y')\bigr|
    \le (C_\tau+|a|)|t-t'|+C_\tau\bigl(d_g(x,x')+d_g(y,y')\bigr).
\]

\item[(ii)] For every admissible duration $t\ge\tau$, every compatible
pair $(x,y)\in\mathcal M\times\mathcal M$, and every spatial tangent
vector $w\in T_y\mathcal M$ \textup{(}meaning $w\in T_qM\times\{0\}$
when $y=(q,\theta)$ in the time-periodic setting\textup{)} with
$|w|_g<\operatorname{inj}_g(\mathcal M)/4$,
\[
    A_t^{f,a}(x,\exp_y w)+A_t^{f,a}(x,\exp_y(-w))-2A_t^{f,a}(x,y)
    \le C_\tau|w|_g^2,
\]
and the same inequality holds when varying $x$ by $\exp_x(\pm w)$ with
$y$ fixed.
\end{enumerate}
\end{proposition}

\begin{proof}
Since $A_t^{f,a}(x,y)=A_t^{f,0}(x,y)+at$, the term $at$ cancels
in~\textup{(ii)} and contributes at most $|a|\,|t-t'|$ in~\textup{(i)}.
Thus we may assume $a=0$.

In continuous time, set $\delta:=\tau/4$ and let
$\gamma:[t_0,t_1]\to M$ realize $A_t^{f,0}(x,y)$ with
$t=t_1-t_0\ge\tau=4\delta$, writing $q_0,q_1\in M$ for the spatial
coordinates of $x,y$. By Proposition~\ref{p:lem:compact}\textup{(i)},
$|\dot\gamma|_g\le B_\tau$ on $[t_0,t_1]$. Since
$t_0+\delta\le t_1-\delta$, we keep $\gamma$ unchanged on
$[t_0+\delta,t_1-\delta]$ and localize all variations to
$[t_0,t_0+\delta]$ and $[t_1-\delta,t_1]$.

For~\textup{(ii)}, let $W$ be the parallel transport of $w$ along
$\gamma|_{[t_1-\delta,t_1]}$ and define the competitor curves on
$[t_1-\delta,t_1]$ by
$\gamma_\pm(s):=\exp_{\gamma(s)}\bigl(\pm\frac{s-(t_1-\delta)}{\delta}W(s)\bigr)$,
with the symmetric construction on $[t_0,t_0+\delta]$ when varying $x$. For~\textup{(i)} locally, suppose
$|t_0'-t_0|\le\delta/2$, $|t_1'-t_1|\le\delta/2$, and
$d_M(q_0,q_0'),\,d_M(q_1,q_1')$ are less than
$\operatorname{inj}_g(M)/4$, where $q_0',q_1'\in M$ are the spatial
coordinates of $x',y'$. Reparametrize
$\gamma|_{[t_0,t_0+\delta]}$ affinely onto $[t_0',t_0+\delta]$ and
$\gamma|_{[t_1-\delta,t_1]}$ affinely onto $[t_1-\delta,t_1']$ (both
intervals have lengths in $[\delta/2,3\delta/2]$), and apply the same
parallel-transport spatial perturbations on these two boundary subarcs
to match $q_0'$ and $q_1'$. In both cases, the competitors stay in a
compact subset of $TM$ or $TM\times\mathbb T$ determined only by
$B_\tau$, $\tau$, and $(M,g)$, on which $L_f=L+f$ has uniformly bounded
$C^2$ norm for $\|f\|_{C^2}\le\varepsilon_\tau$. First- and second-order
Taylor estimates on the two boundary subarcs therefore
give~\textup{(ii)} and, by symmetry between $(t_0,q_0,t_1,q_1)$ and
$(t_0',q_0',t_1',q_1')$, the local bound
\[
    \bigl|A_{t'}^{f,0}(x',y')-A_t^{f,0}(x,y)\bigr|
    \le C_\tau\bigl(|t_0'-t_0|+|t_1'-t_1|+d_M(q_0,q_0')+d_M(q_1,q_1')\bigr),
\]
with $C_\tau$ independent of $t,t'\ge\tau$ and $f$.

For the global bound in~\textup{(i)}, take $t_0=t_0'=0$, $t_1=t$, and
$t_1'=t'$ in the autonomous setting. In the time-periodic setting,
choose lifts $t_0,t_0'$ of the time phases $\theta_0,\theta_0'$ of
$x,x'$ with $|t_0'-t_0|=d_{\mathbb T}(\theta_0,\theta_0')$, and set
$t_1:=t_0+t$ and $t_1':=t_0'+t'$, so that
$|t_1'-t_1|\le|t_0'-t_0|+|t'-t|$. Join $(t_0,q_0,t_1,q_1)$ to
$(t_0',q_0',t_1',q_1')$ by linear interpolation in $(t_0,t_1)$ and
minimizing geodesics in $M$ for $(q_0,q_1)$. Along this path, the
duration $(1-s)t+st'$ remains at least $\tau$ and compatibility is
preserved. Subdividing $[0,1]$ into steps small enough to satisfy the
local hypotheses and summing the local bound yields
\begin{align*}
    \bigl|A_{t'}^{f,0}(x',y')-A_t^{f,0}(x,y)\bigr|
    &\le C_\tau\bigl(|t_0'-t_0|+|t_1'-t_1|+d_M(q_0,q_0')+d_M(q_1,q_1')\bigr)\\
    &\le C_\tau'\bigl(|t'-t|+d_g(x,x')+d_g(y,y')\bigr).
\end{align*}

In discrete time, any minimizing sequence for $A_t^{f,a}(x,y)$
($t\in\mathbb N$) ends with a one-step transition whose realizing lift
satisfies $|\widetilde Q-\widetilde q|\le B_1$ by
Proposition~\ref{p:lem:compact}\textup{(ii)}. Varying only the final or
initial endpoint keeps the arguments of $S_f=S+f$ in a fixed compact
set, where its $C^2$ norm is uniformly bounded for $\|f\|_{C^2}\le 1$.
This gives~\textup{(ii)} and the spatial Lipschitz bound in~\textup{(i)}.
The time Lipschitz bound follows from the uniform bound on the one-step
action $\widehat{S_f}(q,Q)$.
\end{proof}

\section{Semiconcavity}
\label{a:subsec:semiconcavity-quadratic-contact}

The main reference on semiconcave functions is the
book~\cite{CannarsaSinestrari2004}. Below we use an intrinsic,
coordinate-free definition along minimizing geodesics. In the
time-periodic setting, all regularity estimates below are spatial, with
the time phase fixed and the constants independent of the phase.

\begin{definition}\label{a:def:semiconcavity}
Let $(M,g)$ be a closed connected Riemannian manifold. A continuous
function $u:M\to\RR$ is called \emph{$K$-semiconcave}, with $K\ge 0$, if
\[
    u\bigl(\sigma(s)\bigr)
    \ge (1-s)u\bigl(\sigma(0)\bigr)+s\,u\bigl(\sigma(1)\bigr)
        -\frac{K}{2}s(1-s)\,d_g\bigl(\sigma(0),\sigma(1)\bigr)^2
\]
for every constant-speed minimizing geodesic $\sigma:[0,1]\to M$ and
every $s\in[0,1]$.
\end{definition}

Equivalently, along every such geodesic $\sigma$ of speed $r$, the
function
\[
    s\longmapsto u\bigl(\sigma(s)\bigr)-\frac{K}{2}r^2s^2
\]
is concave. For $u\in C^2(M)$, this is equivalent to $\nabla^2 u\le Kg$.

\begin{proposition}[Semiconcavity and Lax--Oleinik regularization]
\label{a:prop:lo-uniform-regularization}
\label{p:prop:lo-uniform-regularization}
\label{d:tw:semiconcavity}
Fix $\tau>0$, and let $\varepsilon_\tau$ and $C_\tau$ be as in
Appendix~\ref{app:compact}. For every $f\in C^2(\mathcal M)$ with
$\|f\|_{C^2}\le\varepsilon_\tau$, every $a\in\RR$, and every admissible
duration $t\ge\tau$, the following hold.
\begin{enumerate}
\item[(i)]
The minimal action $A_t^{f,a}$ is $C_\tau$-semiconcave in each spatial
endpoint, with the other arguments fixed.

\item[(ii)]
Let $u,-v:\mathcal M\to\RR\cup\{+\infty\}$ be bounded below and each
finite somewhere \textup{(}at each fixed time phase in the time-periodic
setting\textup{)}. Then
\[
    T_t^{f,a,-}u
    \qquad\text{and}\qquad
    -T_t^{f,a,+}v
\]
are finite, spatially $C_\tau$-Lipschitz, and spatially
$C_\tau$-semiconcave.
\end{enumerate}
\end{proposition}

\begin{proof}
For~\textup{(i)}, fix $x\in\mathcal M$ and let
$\sigma:[0,1]\to\mathcal M$ be a constant-speed minimizing spatial
geodesic of speed $r$ compatible with $(x,t)$. By
Proposition~\ref{prop:endpoint-estimates}\textup{(i)--(ii)},
$s\mapsto A_t^{f,a}(x,\sigma(s))$ is continuous and satisfies
\[
    A_t^{f,a}\bigl(x,\sigma(s+h)\bigr)
    +A_t^{f,a}\bigl(x,\sigma(s-h)\bigr)
    -2A_t^{f,a}\bigl(x,\sigma(s)\bigr)
    \le C_\tau r^2h^2
\]
for every $s\in(0,1)$ and all sufficiently small $h>0$. Consequently,
the continuous function
\[
    g(s):=A_t^{f,a}\bigl(x,\sigma(s)\bigr)-\frac{C_\tau}{2}r^2s^2
\]
satisfies $g(s+h)+g(s-h)-2g(s)\le 0$ for every $s\in(0,1)$ and all
sufficiently small $h>0$, and is therefore concave on $[0,1]$. The same
argument applies when varying the first spatial endpoint with the second
fixed, proving~\textup{(i)}.

For~\textup{(ii)}, recall that
\[
    T_t^{f,a,-}u(y)
    =\inf_x\bigl\{u(x)+A_t^{f,a}(x,y)\bigr\},
    \qquad
    -T_t^{f,a,+}v(x)
    =\inf_y\bigl\{A_t^{f,a}(x,y)-v(y)\bigr\},
\]
where the infima run over compatible endpoints. Since $A_t^{f,a}$ is
continuous and hence bounded on compatible pairs by
Proposition~\ref{prop:endpoint-estimates}\textup{(i)}, the assumptions
on $u$ and $-v$ ensure that both infima are finite everywhere.
Restricting the infima to the endpoints where $u(x)<\infty$ and
$v(y)>-\infty$, respectively, each function $y\mapsto u(x)+A_t^{f,a}(x,y)$
and $x\mapsto A_t^{f,a}(x,y)-v(y)$ is spatially $C_\tau$-Lipschitz by
Proposition~\ref{prop:endpoint-estimates}\textup{(i)} and spatially
$C_\tau$-semiconcave by~\textup{(i)}. Because a finite pointwise infimum
of $C_\tau$-Lipschitz, $C_\tau$-semiconcave functions inherits both
properties, $T_t^{f,a,-}u$ and $-T_t^{f,a,+}v$ are spatially
$C_\tau$-Lipschitz and spatially $C_\tau$-semiconcave.
\end{proof}

\begin{lemma}
\label{a:lem:semiconcave-semiconvex-contact}
\label{a:lem:semiconcave-quadratic}
Let $(M,g)$ be a closed connected Riemannian manifold and $X\subset M$ a
nonempty closed subset. If $u:M\to\RR$ is $K$-semiconcave, nonnegative,
and vanishes on $X$, then
\[
    0\le u(z)\le\frac{K}{2}d_X(z)^2
    \qquad\text{for all }z\in M.
\]
\end{lemma}

\begin{proof}
Fix $z\notin X$, choose a nearest point $q\in X$, and let
$\sigma:[0,1]\to M$ be a constant-speed minimizing geodesic from $q$ to
$z$ of speed $r:=d_X(z)$. Extend $\sigma$ as a geodesic to
$[-\varepsilon,1]$ for some $\varepsilon>0$. Since every sufficiently
short subarc is minimizing, the function
\[
    h(s):=u\bigl(\sigma(s)\bigr)-\frac{K}{2}r^2s^2
\]
is locally concave, hence concave on $[-\varepsilon,1]$. Since $h(0)=0$
and $u\ge 0$, for every $0<\delta<\varepsilon$ we obtain
\[
    h(1)\le-\frac{h(-\delta)}{\delta}
    \le\frac{K}{2}r^2\delta.
\]
Letting $\delta\downarrow 0$ gives $u(z)\le Kr^2/2$. The case $z\in X$
is immediate.
\end{proof}

\section{Upper semicontinuity of the Aubry set}
\label{d:tw:appendix-usc}
\label{app:usc-continuous}
\label{app:usc-discrete}

We record the upper semicontinuity statement used in
Section~\ref{sec:stability}. In continuous time, it is a special case
of~\cite[Theorems~1--2]{Bernard2010Conley}, and the argument below also
covers exact symplectic twist maps. We first establish the
superlinearity of twist generating functions stated in
Subsection~\ref{d:subsec:setting}, together with its uniform version
along converging sequences in $\mathscr F$.

\begin{lemma}[Superlinearity of twist generating functions]
\label{lem:discrete-linear-lower-bound}
Let $S:\RR^d\times\RR^d\to\RR$ be a $C^2$ generating function satisfying
\textup{(S1)--(S3)} for a lifted exact symplectic twist map
$\widetilde F$. Then $S$ is superlinear in $\widetilde Q-\widetilde q$:
for every $M>0$, there exists $C(M)\in\RR$ such that
\begin{equation}\label{eq:discrete-linear-lower-bound}
    S(\widetilde q,\widetilde Q)
    \ge M|\widetilde Q-\widetilde q|-C(M)
    \qquad\text{for all }\widetilde q,\widetilde Q\in\RR^d.
\end{equation}
Moreover, $C(M)$ can be chosen uniformly along any sequence
$F_j\to F$ in $\mathscr F$ with generating functions $S_j\to S$ in
$C^2_{\mathrm{loc}}(\RR^d\times\RR^d)$.
\end{lemma}

\begin{proof}
Fix $p\in\RR^d$, let $\widetilde Q_p(\widetilde q)\in\RR^d$ denote the
first component of $\widetilde F(\widetilde q,p)$, and set
\[
    D_p:=\max_{\widetilde q\in[0,1]^d}
         \bigl|\widetilde Q_p(\widetilde q)-\widetilde q\bigr|,
    \qquad
    C_p:=-\min_{\substack{\widetilde q\in[0,1]^d\\|\widetilde Q-\widetilde q|\le D_p}}
         \bigl(S(\widetilde q,\widetilde Q)-\langle p,\widetilde Q-\widetilde q\rangle\bigr).
\]
By~\textup{(S1)} and~\textup{(S2)}, $\widetilde Q_p(\widetilde q)-\widetilde q$
is $\ZZ^d$-periodic and continuous, so $D_p$ and $C_p$ are finite. Fix
$\widetilde Q\in\RR^d$ and set
$B(\widetilde q):=S(\widetilde q,\widetilde Q)-\langle p,\widetilde Q-\widetilde q\rangle$.
Since $D_1S\bigl(\widetilde q,\widetilde Q_p(\widetilde q)\bigr)=-p$,
setting $w:=\widetilde Q-\widetilde Q_p(\widetilde q)$ and integrating
along the segment from $\widetilde Q_p(\widetilde q)$ to $\widetilde Q$
give
\[
    \langle\nabla B(\widetilde q),w\rangle
    =\int_0^1\bigl\langle D_{12}S\bigl(\widetilde q,\widetilde Q_p(\widetilde q)+sw\bigr)w,w\bigr\rangle\,\d s
    <0
    \qquad\text{whenever }w\ne 0,
\]
by~\textup{(S3)}. For any $R>D_p$ and $|\widetilde q-\widetilde Q|=R$,
we have
$\langle w,\widetilde q-\widetilde Q\rangle
=-R^2+\langle\widetilde q-\widetilde Q_p(\widetilde q),\widetilde q-\widetilde Q\rangle
\le -R(R-D_p)<0$, so $w\ne 0$ points strictly into $B(\widetilde Q,R)$,
and $B$ cannot attain its minimum on $\overline B(\widetilde Q,R)$ on
the boundary. At an interior minimizer $\widetilde q_*$, we have
$\nabla B(\widetilde q_*)=0$, forcing $w=0$, that is,
$\widetilde Q=\widetilde Q_p(\widetilde q_*)$ and
$|\widetilde Q-\widetilde q_*|\le D_p$. By~\textup{(S1)}, translating
$(\widetilde q_*,\widetilde Q)$ into $[0,1]^d\times\RR^d$ gives
$B\ge B(\widetilde q_*)\ge -C_p$ on $\overline B(\widetilde Q,R)$, and
letting $R\to\infty$ yields
$S(\widetilde q,\widetilde Q)\ge\langle p,\widetilde Q-\widetilde q\rangle-C_p$.

Given $M>0$ and $\widetilde q,\widetilde Q\in\RR^d$, choosing
$p\in\{\pm M\sqrt d\,e_i:1\le i\le d\}$ aligned with a largest
coordinate of $\widetilde Q-\widetilde q$ gives
$\langle p,\widetilde Q-\widetilde q\rangle\ge M|\widetilde Q-\widetilde q|$,
so~\eqref{eq:discrete-linear-lower-bound} holds with
$C(M):=\max_{p\in\{\pm M\sqrt d\,e_i\}}C_p$. If $F_j\to F$ in
$\mathscr F$ with $S_j\to S$ in $C^2_{\mathrm{loc}}$, then for each of
these finitely many momenta $p$ we have $D_{p,j}\le D_p+1$ for large
$j$, and uniform convergence of $S_j$ on
$\{\widetilde q\in[0,1]^d,\ |\widetilde Q-\widetilde q|\le D_p+1\}$
bounds $C_{p,j}$ uniformly for all sufficiently large $j$.
\end{proof}

\begin{proposition}[Upper semicontinuity at a single static class]
\label{lem:continuous-usc}\label{d:tw:usc}
Let a sequence of systems converge in one of the spaces
$\mathscr L_{\mathrm{aut}}$, $\mathscr L_{\mathrm{per}}$, or $\mathscr F$
defined in Section~\ref{sec:stability}.
Denote their lifted Aubry sets by $\widetilde{\mathcal A}_j$ and that of
the limiting system by $\widetilde{\mathcal A}$. If the projected Aubry
set $\mathcal A$ of the limiting system consists of a single static
class, then for every open neighborhood $W$ of $\widetilde{\mathcal A}$,
\[
    \widetilde{\mathcal A}_j\subset W
    \qquad\text{for all sufficiently large }j.
\]
Moreover, in the continuous-time spaces $\mathscr L_{\mathrm{aut}}$ and
$\mathscr L_{\mathrm{per}}$, the critical values satisfy
$\alpha_j\to\alpha$.
\end{proposition}

\begin{proof}
We first recall the compactness supplied by the chosen topologies. In
continuous time, local $C^2$ convergence $L_j\to L$ and fibrewise
convexity give common superlinear bounds and uniform second-derivative
bounds on compact sets. Together with the local $C^1$ convergence of the
flows recorded in Section~\ref{sec:stability}, this implies that the
sequence forms a uniform family in the sense
of~\cite[Section~2]{Bernard2010Conley}, so the weak KAM compactness
results established there apply.

In discrete time, choose compatible lifts $\widetilde F_j\to\widetilde F$
in $C^1_{\mathrm{loc}}(\RR^d\times\RR^d)$ and normalize the generating
functions at one point. The generating equations and the global twist
condition give $S_j\to S$ in $C^2$ on compact sets. By
Lemma~\ref{lem:discrete-linear-lower-bound} with $M=1$, there exists
$C\in\RR$ such that
\[
    S_j(\widetilde q,\widetilde Q)
    \ge |\widetilde Q-\widetilde q|-C
\]
for all sufficiently large $j$. Comparison with
competitors of bounded displacement therefore gives a common
displacement bound for all pairs realizing $\widehat{S_j}$. Consequently,
$\widehat{S_j}\to \widehat S$ uniformly on $\Tor\times\Tor$, with a common Lipschitz
bound.

In all three settings, these compactness estimates imply convergence of
the critical values $\alpha_j\to\alpha$, a common compact subset of
phase space containing the sets $\widetilde{\mathcal A}_j$, and a
uniform Lipschitz bound for backward weak KAM solutions $u_j$ normalized
at a fixed point. If the conclusion failed, we could choose, along a
subsequence, $z_j\in\widetilde{\mathcal A}_j\setminus W$ and then pass
to a further subsequence such that $z_j\to z$ and $u_j\to u$ uniformly.
The limit $u$ is a critical subsolution of the limiting system. Passing
to the limit in the calibration identities on finite orbit segments
shows that the full projected orbit $\eta$ through $z$ is calibrated by
$u$.

We now use the single-static-class assumption. Put $x:=\eta(0)$ and
choose forward and backward accumulation points $x^+$ and $x^-$ of
$\eta$ along integer times. Taking two returns near either accumulation
point with time separation tending to infinity, calibration and the
uniform endpoint estimates give $h(x^\pm,x^\pm)=0$. Thus
$x^\pm\in\mathcal A$. Pick integers $m_i,n_i\to\infty$ with
$\eta(-m_i)\to x^-$ and $\eta(n_i)\to x^+$, and admissible durations
$r_i\to\infty$ with $A_{r_i}^\alpha(x^+,x^-)\to h(x^+,x^-)$. Since all
four endpoints share the time phase of $x$ in the time-periodic setting,
Proposition~\ref{prop:endpoint-estimates}\textup{(i)} gives
$A_{r_i}^\alpha(\eta(n_i),\eta(-m_i))\to h(x^+,x^-)$. Closing
$\eta|_{[-m_i,n_i]}$ with a minimizing arc of duration $r_i$ gives
\[
\begin{aligned}
    0\le h(x,x)
    &\le u(x^+)-u(x^-)+h(x^+,x^-)\\
    &\le h(x^-,x^+)+h(x^+,x^-)=0,
\end{aligned}
\]
where the last equality follows because $x^-$ and $x^+$ belong to the
same static class. Hence $x\in\mathcal A$.

In continuous time, local $C^1$ convergence of the flows identifies $z$
as the phase-space point of $\eta$ at time $0$. In discrete time, write
$z_j=(q_j,p_j)\to z=(q,p)$, choose lifts $\widetilde q_j\to\widetilde q$
of $q_j\to q=\eta(0)$, and set
$\widetilde Q_j:=\pi_1\widetilde F_j(\widetilde q_j,p_j)\to
\widetilde Q:=\pi_1\widetilde F(\widetilde q,p)$, projecting to
$Q_j\to Q=\eta(1)$. Passing to the limit in
$S_j(\widetilde q_j,\widetilde Q_j)=\widehat{S_j}(q_j,Q_j)$ and
$p_j=-D_1 S_j(\widetilde q_j,\widetilde Q_j)$ via $S_j\to S$ in
$C^2_{\mathrm{loc}}$ and $\widehat{S_j}\to\widehat S$ uniformly yields
$S(\widetilde q,\widetilde Q)=\widehat S(q,Q)$ and
$p=-D_1 S(\widetilde q,\widetilde Q)$. Since calibration
gives~\eqref{eq:two-step-min} along $\eta$,
Lemma~\ref{lem:discrete-bridge} yields $p=-D_1\widehat S(q,Q)$, so $z$
is the phase-space lift of $\eta$ at time $0$.

By Proposition~\ref{a:prop:aubry}\textup{(v)}, uniqueness of calibrated
continuation from the Aubry set now gives
$z\in\widetilde{\mathcal A}\subset W$, contradicting $z_j\notin W$.
\end{proof}

\section{Strong completeness and approximation}\label{p:sec:energy}

In this appendix we record an energy-growth criterion
guaranteeing~\textup{(L3)} (see \cite[Remark~1.1.2]{Sorrentino2015}),
use it to approximate arbitrary time-periodic Tonelli Lagrangians in the
$C^2$ compact-open topology without modifying them on prescribed
velocity balls, and note the main classes of systems covered.

\begin{proposition}\label{p:prop:completeness-criterion}
Let $L:TM\times\mathbb T\to\mathbb R$ be a $C^2$ time-periodic
Lagrangian satisfying \textup{(L1)} and \textup{(L2)}, and let
$E_L(q,v,\theta):=D_vL(q,v,\theta)[v]-L(q,v,\theta)$ be its energy
function. Suppose there exist constants $C,C_0\ge 0$ such that
\[
    E_L+C_0\ge 0,\qquad
    |\partial_\theta L|\le C(1+E_L+C_0)
    \qquad\text{on }TM\times\mathbb T.
\]
Equivalently, in terms of the dual Hamiltonian $H$,
$H+C_0\ge 0$ and $|\partial_\theta H|\le C(1+H+C_0)$ on
$T^*M\times\mathbb T$. Then $L$ satisfies \textup{(L3)}.
\end{proposition}

\begin{proof}
Fix $f\in C^2(M\times\mathbb T)$. By Legendre duality, it suffices to
show that the Hamiltonian flow of $H_f:=H-f$ is complete. Along any
trajectory of $H_f$,
\[
    \frac{\d}{\d t}(H-f)=\partial_\theta H-\partial_\theta f.
\]
Setting $C_f:=C_0+\|f\|_{C^0}+1$ and $G:=H-f+C_f\ge 1$, the hypothesis
$|\partial_\theta H|\le C(1+H+C_0)$ and the boundedness of
$|\partial_\theta f|$ on $M\times\mathbb T$ yield
$|\frac{\d G}{\d t}|\le C'_f G$ for a constant $C'_f$ depending on $f$.
By Gr\"onwall's inequality, $G$ (and hence $H$) remains bounded on every
bounded time interval, both forward and backward. Since $H$ is uniformly
superlinear in $p$, every trajectory stays inside a compact subset of
$T^*M\times\mathbb T$ on finite time intervals, so the flow of $H_f$ is
complete.
\end{proof}

Adding radial kinetic growth at large speeds enforces this energy-growth
condition while leaving $L$ unchanged on any prescribed compact velocity
ball, which yields approximation in the $C^2$ compact-open topology.

\begin{corollary}\label{p:cor:L3-density}
Let $L:TM\times\mathbb T\to\mathbb R$ be a time-periodic $C^2$ Tonelli
Lagrangian satisfying~\textup{(L1)} and~\textup{(L2)}. For every
$R\ge 1$, there exists a time-periodic $C^2$ Tonelli Lagrangian
$\widetilde L$ satisfying~\textup{(L1)--(L3)} that coincides with $L$ on
$K_R:=\{(q,v,\theta)\in TM\times\mathbb T:|v|_q\le R\}$.
\end{corollary}

\begin{proof}
Set $m(s):=\max_{|v|_q^2\le s}|\partial_\theta L(q,v,\theta)|$ for
$s\ge 0$. Choose a smooth nondecreasing function
$\rho:[0,\infty)\to[0,\infty)$ satisfying $\rho\equiv 0$ on $[0,R^2]$
and $\rho(s)\ge m(s)/s$ for all $s\ge R^2+1$, and define
$\psi(s):=\int_0^s\rho(t)\,\d t$ and
\[
    \widetilde L(q,v,\theta):=L(q,v,\theta)+\psi(|v|_q^2).
\]
Then $\widetilde L=L$ on $K_R$. Since $\psi\ge 0$, $\psi'=\rho\ge 0$,
and $\psi''=\rho'\ge 0$, the added term is nonnegative and convex in
$v$, so $\widetilde L$ satisfies~\textup{(L1)} and~\textup{(L2)}. By
fibrewise convexity of $L$, its energy satisfies
$E_L(q,v,\theta)\ge -L(q,0,\theta)\ge -C_0$ for
$C_0:=\max_{M\times\mathbb T}|L(q,0,\theta)|$. Since
$2s\psi'(s)-\psi(s)\ge s\psi'(s)$ for all $s\ge 0$ (as $\psi$ is convex
with $\psi(0)=0$), we obtain
\[
    E_{\widetilde L}(q,v,\theta)+C_0
    =E_L(q,v,\theta)+C_0+2|v|_q^2\psi'(|v|_q^2)-\psi(|v|_q^2)
    \ge |v|_q^2\psi'(|v|_q^2)\ge 0,
\]
while $\partial_\theta\widetilde L=\partial_\theta L$ satisfies
$|\partial_\theta\widetilde L|\le C(1+E_{\widetilde L}+C_0)$ with
$C:=\max\{1,m(R^2+1)\}$. By Proposition~\ref{p:prop:completeness-criterion},
$\widetilde L$ satisfies~\textup{(L3)}.
\end{proof}

Proposition~\ref{p:prop:completeness-criterion} directly covers the
following classes of systems:
\begin{enumerate}
\item[(i)] autonomous $C^2$ Tonelli Lagrangians perturbed by
time-periodic potentials,
\[
    L(q,v,\theta)=L_0(q,v)+U(q,\theta),
\]
\item[(ii)] time-periodic mechanical, magnetic, and Ma\~n\'e-type
systems,
\[
    L(q,v,\theta)=\frac{1}{2}g_{q,\theta}(v,v)+\eta_\theta(q)[v]-U(q,\theta),
\]
\item[(iii)] higher-order kinetic systems ($m\ge 1$),
\[
    L(q,v,\theta)=\frac{1}{2m}\bigl(1+g_{q,\theta}(v,v)\bigr)^m+\eta_\theta(q)[v]-U(q,\theta),
\]
\end{enumerate}
for $C^2$ time-periodic families of metrics $g_\theta$, $1$-forms
$\eta_\theta$, and potentials $U\in C^2(M\times\mathbb T)$. 

\section{Necessity of time-dependent perturbations}\label{p:sec:spatial-only}

One might ask whether purely spatial perturbations $f\in C^2(M)$ suffice
in Theorem~\ref{p:thm:main}. Even on the circle $M=\mathbb T$, they do not:
the following example exhibits an entire $C^0$-open ball
of spatial potentials that all preserve an irrational spatial return
time, preventing any periodic orbit from appearing in the lifted Aubry
set.

\begin{proposition}\label{p:prop:spatial-only}
There exist a smooth Lagrangian
$L(q,v,\theta)=\ell(v)$ on $T\mathbb T\times\mathbb T$ satisfying
\textup{(L1)--(L3)} and a number $\varepsilon_0>0$ such that, for every potential $f\in C^2(\mathbb T)$ with $\|f\|_\infty<\varepsilon_0$,
the lifted Aubry set $\widetilde{\mathcal A}(L_f)$ of $L_f=L+f$ is an
invariant graph over $\mathbb T\times\mathbb T$ on which the
Euler--Lagrange flow is conjugate to an irrational linear flow. In
particular, $\widetilde{\mathcal A}(L_f)$ contains no periodic orbit.
\end{proposition}

\begin{proof}
Choose a smooth uniformly strictly convex function
$\ell:\mathbb R\to\mathbb R$, quadratic outside a compact interval, such
that $\ell(v)=\sqrt2\,v-1-\log v$ on an open neighborhood $I$ of
$v_0=1/\sqrt2$. Such an extension exists since $\ell''(v)=v^{-2}>0$ near
$v_0$. Set $L(q,v,\theta):=\ell(v)$, which satisfies~\textup{(L1)--(L3)},
and choose $\varepsilon_0>0$ small enough that
$[\tfrac{1}{\sqrt2}e^{-2\varepsilon_0},\tfrac{1}{\sqrt2}e^{2\varepsilon_0}]\subset I$.

Fix $f\in C^2(\mathbb T)$ with $\|f\|_\infty<\varepsilon_0$, and write
\[
    A_f:=\int_0^1 e^{-f(q)}\,\d q,
    \qquad
    v_f(q):=\frac{A_f}{\sqrt2}\,e^{f(q)}.
\]
Since $e^{-\varepsilon_0}<A_f<e^{\varepsilon_0}$ and
$e^{-\varepsilon_0}<e^{f(q)}<e^{\varepsilon_0}$, we have $v_f(q)\in I$
for all $q\in\mathbb T$. Define
$p_f(q):=\ell'(v_f(q))=\sqrt2-v_f(q)^{-1}$. Then
$\int_0^1 p_f(q)\,\d q=\sqrt2-(\sqrt2/A_f)\int_0^1 e^{-f(q)}\,\d q=0$,
so $p_f=U_f'$ for some periodic $U_f\in C^3(\mathbb T)$.

Moreover, $e_f:=\log v_f(q)-f(q)=\log(A_f/\sqrt2)$ is independent of $q$.
The graph
$\Gamma_f:=\{(q,v_f(q),\theta):(q,\theta)\in\mathbb T^2\}$
is invariant under the Euler--Lagrange flow of $L_f=L+f$. Indeed, along
any curve with $\dot q=v_f(q)$, we have
$\frac{\d}{\d t}\,p_f(q(t))=p_f'(q)v_f(q)=f'(q)$, which is precisely the
Euler--Lagrange equation~\eqref{p:eq:EL}.

The spatial return time along $\Gamma_f$ is
$T_f=\int_0^1 v_f(q)^{-1}\,\d q=\sqrt2$. Consequently, the coordinate
$y(q):=\tfrac{1}{\sqrt2}\int_0^q v_f(s)^{-1}\,\d s\pmod 1$
conjugates the flow on $\Gamma_f$ to the linear flow
$\dot y=1/\sqrt2$, $\dot\theta=1$ on $\mathbb T^2$, which is minimal and
uniquely ergodic. Let $\mu_f$ denote the unique invariant probability
measure of the flow on $\Gamma_f$, which has full support
$\operatorname{supp}\mu_f=\Gamma_f$.

By global strict convexity of $\ell$ and the identity
$p_f(q)v_f(q)-\ell(v_f(q))=\log v_f(q)=e_f+f(q)$, we have
\[
    \ell(v)+f(q)+e_f
    \ge p_f(q)v=U_f'(q)v
    \qquad\text{for all }(q,v)\in T\mathbb T,
\]
with equality if and only if $v=v_f(q)$. Integrating against any
$\varphi^{L_f}$-invariant probability measure $\mu$ of finite
$L_f$-action gives $\int L_f\,\d\mu\ge -e_f$, since
$\int U_f'(q)v\,\d\mu=0$. Equality holds for $\mu_f$, so $\mu_f$ is a
minimizing measure and hence
$\Gamma_f=\operatorname{supp}\mu_f\subseteq\widetilde{\mathcal A}(L_f)$
(see~\cite{Mather1991}). Since $\Gamma_f$ projects onto all of
$\mathbb T^2$, the Aubry graph property gives
$\widetilde{\mathcal A}(L_f)=\Gamma_f$. Finally, the flow on $\Gamma_f$
has irrational frequency ratio $1/\sqrt2$, and therefore contains no
periodic orbit.
\end{proof}

\section{Variational criteria for hyperbolicity}\label{app:hyperbolicity}

The relation between the second variation and hyperbolicity is classical
(see the generalized Hill formulas in~\cite[Theorems~8.2 and~8.4]{TZ10}).
We record two variational criteria based on the same cutoff vanishing
mechanism: full spatial coercivity for discrete, time-periodic, and
equilibrium orbits, and reduced normal coercivity for nonconstant
autonomous periodic orbits.

\begin{proposition}[Full spatial coercivity]
\label{prop:coercivity-hyperbolicity}
Let $\Gamma$ be a periodic orbit in the discrete or time-periodic
setting, or an equilibrium in the autonomous setting. Let $Q$ denote
the fixed-duration second variation along its projected orbit. In
discrete time, assume that $\widehat S$ locally generates $F$ along $\Gamma$
and is $C^2$ there.

If there exists $c>0$ such that
\[
    Q(U,U)\ge c\|U\|_2^2
\]
for every compactly supported real spatial variation $U$
\textup{(}of class $C^1$ in continuous time\textup{)}, then $\Gamma$ is
hyperbolic in the sense of Subsection~\ref{subsec:hyperbolicity}. Here
$\|\cdot\|_2$ denotes the $\ell^2$ or $L^2$ norm, as appropriate.
\end{proposition}

\begin{proposition}[Reduced coercivity in the autonomous setting]
\label{prop:reduced-coercivity-hyperbolicity}
Let $\Gamma$ be a nonconstant periodic orbit of an autonomous $C^2$
Tonelli Lagrangian $L$, with spatial projection $q$ and
nowhere-vanishing velocity $v:=\dot q$. Let $Q$ denote the
fixed-duration second variation of $L$ along $q$, let $\Pi(t)$ be the
orthogonal projection onto $v(t)^\perp$, and define the reduced second
variation by
\[
    \widehat Q(U,U):=Q(U,U)
    -\int_{\RR}\frac{\mathcal E(U)^2}{D_{vv}^2L(q,v)[v,v]}\,\d t,
\]
where $\mathcal E(U)$ is the first variation of the energy $E_L$ induced
by $U$.

If there exists $c>0$ such that
\[
    \widehat Q(U,U)\ge c\|\Pi U\|_2^2
\]
for every compactly supported $C^1$ real spatial variation $U$, then
$\Gamma$ is hyperbolic in its energy level in the sense of
Subsection~\ref{subsec:hyperbolicity}.
\end{proposition}

\begin{proof}[Proof of Propositions~\ref{prop:coercivity-hyperbolicity} and~\ref{prop:reduced-coercivity-hyperbolicity}]
Fix a real function $\chi\in C_c^\infty(\RR)$ such that $0\le\chi\le 1$,
$\chi=1$ on $[-1,1]$, $\operatorname{supp}\chi\subset[-2,2]$, and
$|\chi'|\le 2$. For $R>0$, set $\chi_R(s):=\chi(s/R)$.

\smallskip
\noindent\emph{\textbf{Discrete time (Proposition~\ref{prop:coercivity-hyperbolicity}).}}
Let $\Gamma$ have period $P\ge 1$, write $z_i=(q_i,p_i)$ along $\Gamma$
with indices read modulo $P$, and set
\[
    A_i:=D_{22}\widehat S(q_{i-1},q_i)+D_{11}\widehat S(q_i,q_{i+1}),
    \qquad
    B_i:=D_{12}\widehat S(q_i,q_{i+1}).
\]
Then $A_i^T=A_i$, $A_{i+P}=A_i$, and $B_{i+P}=B_i$. Define the discrete
Jacobi operator $(\mathcal J U)_i:=B_{i-1}^T U_{i-1}+A_i U_i+B_i U_{i+1}$
and extend $Q$ to a Hermitian form on complex sequences in
$\mathbb C^d$, defined whenever at least one argument is finitely
supported, by $Q(U,V):=\sum_{i\in\ZZ}U_i^*(\mathcal J V)_i$. Splitting
complex sequences into real and imaginary parts extends the assumed
lower bound to
\[
    Q(U,U)=\sum_{i\in\ZZ}\Bigl[
        U_i^* A_i U_i
        +2\operatorname{Re}\bigl(U_i^* B_i U_{i+1}\bigr)
    \Bigr]
    \ge c\sum_{i\in\ZZ}|U_i|^2
\]
for every finitely supported complex sequence $U$.

Suppose that $DF^P(z_0)$ has an eigenvalue $\lambda\in\mathbb C$ with
$|\lambda|=1$ and nonzero eigenvector $w_0$. Then
$w_i=(J_i,\zeta_i):=DF^i(z_0)w_0$ satisfies $w_{i+P}=\lambda w_i$,
$J_{i+P}=\lambda J_i$, and the linearized generating relations
\[
    \zeta_i = -D_{11}\widehat S(q_i,q_{i+1})J_i - B_i J_{i+1},
    \qquad
    \zeta_{i+1} = B_i^T J_i + D_{22}\widehat S(q_i,q_{i+1})J_{i+1}.
\]
Eliminating $\zeta_i$ gives $(\mathcal J J)_i=0$ for all $i\in\ZZ$. For
each integer $R\ge 1$, write $(\chi_R J)_i:=\chi_R(i)J_i$ and
$(\chi_R^2 J)_i:=\chi_R(i)^2 J_i$. Subtracting
$\operatorname{Re}Q(\chi_R^2 J,J)=0$ from $Q(\chi_R J,\chi_R J)$ and
using
$2\chi_R(i)\chi_R(i+1)-\chi_R(i)^2-\chi_R(i+1)^2=-(\chi_R(i+1)-\chi_R(i))^2$
yield
\[
    c\sum_{|i|\le R}|J_i|^2
    \le Q(\chi_R J,\chi_R J)
    =-\sum_{i\in\ZZ}\bigl(\chi_R(i+1)-\chi_R(i)\bigr)^2
      \operatorname{Re}\bigl(J_i^* B_i J_{i+1}\bigr).
\]
Since $|\lambda|=1$ and $B_i$ is $P$-periodic,
$\operatorname{Re}(J_i^* B_i J_{i+1})$ is bounded on $\ZZ$, while
$|\chi_R(i+1)-\chi_R(i)|\le 2/R$ is nonzero on $O(R)$ indices. Thus the
right-hand side is $O(1/R)$, so letting $R\to\infty$ gives $J\equiv 0$.
The linearized generating relations then force $\zeta\equiv 0$ and
$w_0=0$, a contradiction.

\smallskip
\noindent\emph{\textbf{Continuous time (Proposition~\ref{prop:coercivity-hyperbolicity}).}}
Let $q:\mathbb R\to M$ be the $P$-periodic spatial projection of
$\Gamma$, taking $P:=1$ and $q(t)\equiv x_0$ at an autonomous
equilibrium $\Gamma=\{(x_0,0)\}$. Evaluating the fixed-duration second
variation $Q$ along $q$ on compactly supported $C^1$ real spatial
variations $U$ via $q_s(t):=\exp_{q(t)}(sU(t))$ gives
\[
    Q(U,U)
    =\int_{\mathbb R}\Bigl(
        \langle A\nabla_t U,\nabla_t U\rangle
        +2\langle BU,\nabla_t U\rangle
        +\langle C_L U,U\rangle
     \Bigr)\,\d t,
\]
where $\langle Au,w\rangle=D^2_{vv}L[u,w]$ along $\Gamma$ and
$A,B,C_L$ are continuous, bounded, $P$-periodic real operator fields
with $A$ and $C_L$ pointwise symmetric. Extend the inner product on
$T_{q(t)}M$ sesquilinearly to $T_{q(t)}M\otimes\mathbb C$, and extend
$Q$ to a Hermitian form $Q(U,V)$ on $C^1$ complex fields whenever at
least one argument is compactly supported. Splitting complex fields into
real and imaginary parts preserves the lower bound
$Q(U,U)\ge c\int_{\mathbb R}|U|_g^2\,\d t$.

In the time-periodic setting, we restrict to linearized
trajectories with zero initial time-phase variation. Because
$\dot\theta=1$, this phase variation vanishes identically, so such
trajectories are tangent to $C^1$ families of $L$-extremals with fixed
time phase. Differentiating the vanishing of the first variation along
these families (and along arbitrary $C^1$ families of
$L$-extremals in the autonomous setting) shows that the spatial
projection $J$ of any such linearized Euler--Lagrange or
Hamiltonian trajectory along $\Gamma$ satisfies $Q(J,Y)=0$ for all
compactly supported $C^1$ complex test fields $Y$. Moreover, if
$J\equiv 0$, then the linearized trajectory vanishes: its
time-phase component already vanishes in the time-periodic setting, in
Lagrangian coordinates $\nabla_t J\equiv 0$, and in Hamiltonian
coordinates the first linearized Hamilton equation together with
$D^2_{pp}H_L>0$ forces the momentum component to vanish.

Suppose now that the derivative of the time-$P$ map of $\varphi_t^L$ on
$TM\times\{0\}$ at $z_0\in\Gamma$ in the time-periodic setting, or of
the time-$1$ map $\Phi_1^L$ at $z_0:=\mathcal L_L(x_0,0)$ at an
autonomous equilibrium, has an eigenvalue $\lambda\in\mathbb C$ with
$|\lambda|=1$ and nonzero eigenvector $w_0$. In the
time-periodic setting, $w_0$ lies in
$T_{z_0}(TM\times\{0\})\otimes\mathbb C$ and therefore has zero initial
phase variation. The spatial projection $J$ of the corresponding
linearized trajectory thus satisfies $Q(J,Y)=0$ and
$J(t+P)=\lambda J(t)$ for all $t\in\mathbb R$. For any Hermitian index
form $\mathcal F$ of the same shape along $q$ with bounded continuous
real coefficients $A_0,B_0,C_0$ ($A_0$ and $C_0$ pointwise symmetric)
and any $C^1$ complex field $J$ satisfying $\mathcal F(J,Y)=0$ for all
compactly supported $C^1$ complex test fields $Y$, using
$\nabla_t(\chi_R J)=\chi_R\nabla_t J+\chi_R' J$ and
$\nabla_t(\chi_R^2 J)=\chi_R^2\nabla_t J+2\chi_R\chi_R' J$ to subtract
$\operatorname{Re}\mathcal F(J,\chi_R^2 J)=0$ from
$\mathcal F(\chi_R J,\chi_R J)$ cancels all terms containing $\chi_R^2$
or $\chi_R\chi_R'$ and yields
\begin{equation}\label{eq:jacobi-cutoff}
    \mathcal F(\chi_R J,\chi_R J)
    =\int_{\mathbb R}(\chi_R')^2\langle A_0 J,J\rangle\,\d t.
\end{equation}
Since $|\lambda|=1$ and $A$ is $P$-periodic, $|\langle AJ,J\rangle|$ is
bounded on $\mathbb R$. Applying~\eqref{eq:jacobi-cutoff} to
$\mathcal F=Q$ with $A_0=A$ gives
\[
    c\int_{-R}^{R}|J|_g^2\,\d t
    \le Q(\chi_R J,\chi_R J)
    =\int_{\mathbb R}(\chi_R')^2\langle A J,J\rangle\,\d t
    \le\frac{8}{R}\sup_{t\in\mathbb R}|\langle A J,J\rangle|.
\]
Letting $R\to\infty$ gives $J\equiv 0$, so the linearized trajectory
vanishes and $w_0=0$, a contradiction.

\smallskip
\noindent\emph{\textbf{Autonomous periodic orbits (Proposition~\ref{prop:reduced-coercivity-hyperbolicity}).}}
Let $\Gamma$ have period $P>0$ and energy $e:=E_L(q,v)$, let
$A,B,C_L$ be the coefficients of $Q$ as above, and set
$m:=\langle Av,v\rangle>0$. For a $C^1$ spatial variation $U$ along
$q$, write $q_s(t):=\exp_{q(t)}(sU(t))$ and
$\mathcal E(U):=\left.\frac{\d}{\d s}\right|_{s=0}E_L(q_s,\dot q_s)$.
Since $D_vE_L(q,v)[u]=D^2_{vv}L(q,v)[v,u]=\langle Av,u\rangle$, we have
$\mathcal E(U)=\langle Av,\nabla_t U\rangle+\langle e_0,U\rangle$ for a
continuous $P$-periodic vector field $e_0$ along $q$. Expanding
$\mathcal E(U)^2/m$ shows that $\widehat Q$ has the same index-form
structure
\[
    \widehat Q(U,U)
    =\int_{\mathbb R}\Bigl(
        \langle\widehat A\nabla_t U,\nabla_t U\rangle
        +2\langle\widehat B U,\nabla_t U\rangle
        +\langle\widehat C U,U\rangle
     \Bigr)\,\d t
\]
with continuous, bounded, $P$-periodic coefficients and pointwise
symmetric $\widehat A$ and $\widehat C$, whose leading coefficient
\[
    \langle\widehat Au,w\rangle
    :=\langle Au,w\rangle
     -\frac{\langle Av,u\rangle\langle Av,w\rangle}{m}
\]
satisfies $\widehat A v=0$. Extending $\Pi$ complex-linearly and
$\widehat Q$ to a Hermitian form preserves the coercivity bound
$\widehat Q(U,U)\ge c\int_{\mathbb R}|\Pi U|_g^2\,\d t$ for every
compactly supported $C^1$ complex field $U$.

Write $z(t):=\Phi_t^L(z_0)$ with
$z_0:=\mathcal L_L(q(0),v(0))\in H_L^{-1}(e)$, and suppose that the map
induced by $D\Phi_P^L(z_0)$ on
$\ker\d H_L(z_0)/\mathbb R X_{H_L}(z_0)$ has an eigenvalue
$\lambda\in\mathbb C$ with $|\lambda|=1$. Lift a nonzero quotient
eigenvector to $Z_0\in\ker\d H_L(z_0)\otimes\mathbb C$, set
$Z(t):=D\Phi_t^L(z_0)[Z_0]$, and let $J(t):=D\pi^*(Z(t))$. Then
$J(t+P)=\lambda J(t)+b_0 v(t)$ for some $b_0\in\mathbb C$, so
$\Pi J(t+P)=\lambda\Pi J(t)$ and $|\Pi J|_g$ is bounded on $\mathbb R$
even though $J$ may drift along $v$. Differentiating constant energy
along $C^1$ families of $L$-extremals in $H_L^{-1}(e)$ gives
$\mathcal E(J)=0$ in addition to $Q(J,Y)=0$, so $\widehat Q(J,Y)=0$ for
all compactly supported $C^1$ complex test fields $Y$.

Because $\widehat A v=0$, we have
$\langle\widehat A J,J\rangle=\langle\widehat A\Pi J,\Pi J\rangle$,
which is bounded on $\mathbb R$. Applying~\eqref{eq:jacobi-cutoff} to
$\mathcal F=\widehat Q$ with $A_0=\widehat A$ gives
\[
    c\int_{-R}^{R}|\Pi J|_g^2\,\d t
    \le \widehat Q(\chi_R J,\chi_R J)
    =\int_{\mathbb R}(\chi_R')^2\langle\widehat A J,J\rangle\,\d t
    \le\frac{8}{R}\sup_{t\in\mathbb R}
       \bigl|\langle\widehat A\Pi J,\Pi J\rangle\bigr|.
\]
Letting $R\to\infty$ gives $\Pi J\equiv 0$, so $J(t)=a(t)v(t)$ for a
$C^1$ function $a:\mathbb R\to\mathbb C$. Evaluating $\mathcal E(bv)$
along $q_s(t):=q(t+s b(t))$ for real $b\in C^1(\mathbb R)$ gives
\[
    \mathcal E(bv)
    =b\frac{\d}{\d t}E_L(q,v)+b'D_vE_L(q,v)[v]
    =mb',
\]
and complex linearity yields $0=\mathcal E(J)=\mathcal E(av)=ma'$. Since
$m>0$, $a$ is constant. Then $W(t):=Z(t)-aX_{H_L}(z(t))$ is a linearized
Hamiltonian trajectory with $D\pi^*(W(t))=J(t)-av(t)=0$, so $W\equiv 0$
and $Z_0=aX_{H_L}(z_0)$, contradicting the choice of a nonzero quotient
eigenvector. Hence $\Gamma$ is hyperbolic in its energy level.
\end{proof}

\section{Proofs of the free-time variational principles}
\label{a:app:free-time-proofs}

In this appendix we prove Lemmas~\ref{a:prop:uniform-free-time}
and~\ref{a:lem:local-mean-action} from Section~\ref{a:sec:free-time}.

\subsection{Proof of uniform free-time local minimality}
\label{a:subsec:proof-uniform-free-time}

\begin{proof}[Proof of Lemma~\ref{a:prop:uniform-free-time}]
Write $\alpha:=\alpha_L$, fix a $C^{1,1}$ critical subsolution $u$ of
$L$ from Proposition~\ref{a:prop:subsolution-domination}\textup{(ii)},
and set $V(x):=V_u(x)=D_pH_L(x,\d u_x)$ as in
Proposition~\ref{a:prop:aubry}\textup{(vi)}. Since
$\widetilde{\mathcal A}(L)$ contains no equilibrium, the projected Aubry
dynamics $\dot q=V(q)$ has speed bounded away from zero. The $C^1$
dependence of the Hamiltonian flow and the $C^1$ inverse Legendre
transformation imply that the family of static segments on $[0,K+1]$ is
compact in $C^2([0,K+1],M)$. All constants below are uniform over this
family.

\smallskip
\noindent\emph{\textbf{Step 1. Control of the curve and its duration.}}
Let $(X,S)=(\exp_Q U,S)$ be close to $(Q,K)$ and assume in this step
that $X(0)=Q(0)$ and $X(1)=Q(1)$. Set
\[
    R(s):=X'(s)-S\,V(X(s)),
    \qquad
    \theta^S(s):=\exp_{Q(s)}^{-1}\bigl(q(Ss)\bigr).
\]
Choose a parallel orthonormal frame $A(s)$ along $Q$, set
$E(s,z):=\exp_{Q(s)}(A(s)z)$, and write $x(s)$ and $y(s)$ for the
coordinates of $U(s)$ and $\theta^S(s)$ in this frame
(Figure~\ref{a:fig:lemma26-step1-fields}). For $S$ near $K$, define
\[
    G_S(s,z):=(D_zE(s,z))^{-1}\bigl[S V(E(s,z))-\partial_s E(s,z)\bigr].
\]
On a fixed smaller normal ball, $(D_zE(s,z))^{-1}$ is uniformly bounded,
and smoothness of the exponential map together with the bounds on $Q'$
and the Lipschitz constant of $V$ makes $G_S(s,z)$ uniformly Lipschitz
in $z$. By the chain rule, $x'=G_S(s,x)+(D_zE(s,x))^{-1}R$ while
$y'=G_S(s,y)$, so subtracting yields
\[
    |\nabla_s(U-\theta^S)|_g
    \le C\bigl(|U-\theta^S|_g+|R|_g\bigr).
\]
Since $U(0)=\theta^S(0)=0$, Gr\"onwall's inequality gives
$\|U-\theta^S\|_{C^0}\le C\|R\|_{L^2}$, and substituting back yields
$\|U-\theta^S\|_{H^1}\le C\|R\|_{L^2}$.

\begin{figure}[htbp]
    \centering
    \includegraphics[width=.95\linewidth]{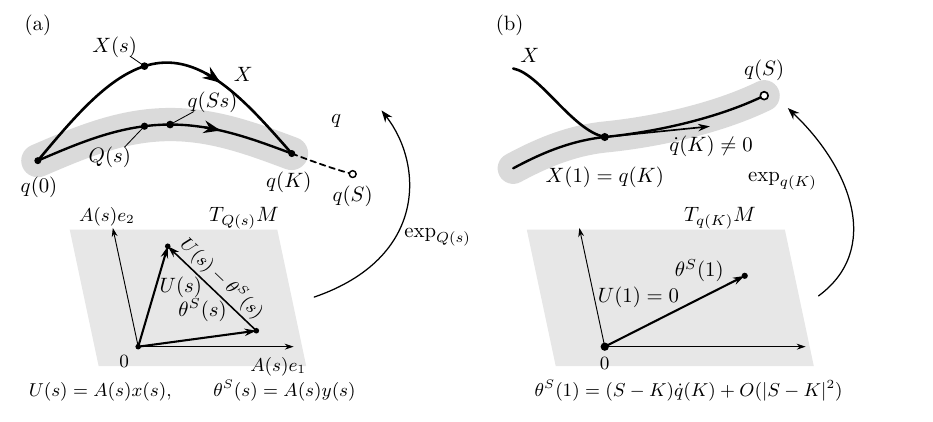}
    \caption{Geometric setup of Step~1 in Lemma~\ref{a:prop:uniform-free-time}.
    \textup{(a)}~The fields $U(s)$ and $\theta^S(s)$ in the parallel
    orthonormal frame $A(s)$ along $Q(s)$.
    \textup{(b)}~At the fixed terminal point $X(1)=q(K)$, nonvanishing
    velocity $\dot q(K)\ne 0$ gives $\theta^S(1)=(S-K)\dot q(K)+O(|S-K|^2)$,
    so $|U(1)-\theta^S(1)|_g$ controls $|S-K|$.}
    \label{a:fig:lemma26-step1-fields}
\end{figure}

Since $\theta^K\equiv 0$ and $\partial_S\theta^S(1)|_{S=K}=\dot q(K)$,
Taylor's formula in $T_{q(K)}M$ and the positive lower bound on
$|\dot q(K)|_g$ give, for all sufficiently small $|S-K|$,
\[
    |\theta^S(1)|_g\ge c|S-K|,
    \qquad
    \|\theta^S\|_{H^1}\le C|S-K|.
\]
Because $U(1)=0$, we obtain
$c|S-K|\le|\theta^S(1)|_g=|U(1)-\theta^S(1)|_g\le C\|R\|_{L^2}$, and
the triangle inequality
$\|U\|_{H^1}\le\|U-\theta^S\|_{H^1}+\|\theta^S\|_{H^1}$ yields
\begin{equation}\label{a:eq:free-time-residual-control}
    \|U\|_{H^1}+|S-K|\le C\|R\|_{L^2}.
\end{equation}

\smallskip
\noindent\emph{\textbf{Step 2. Quadratic growth at the Aubry arc.}}
On a fixed bounded velocity ball containing $V(X(s))$ and $X'(s)/S$,
uniform fibrewise convexity of $L$ and $-H_L(x,\d u_x)\ge-\alpha$ give
\begin{equation}\label{a:eq:free-time-fenchel-defect}
    L(x,v)+\alpha-\d u_x[v]\ge c_0|v-V(x)|_g^2.
\end{equation}
Since $X_S$ and $Q_K$ share endpoints and $u$ calibrates $Q_K$, the
integrals of $\d u$ along $X_S$ and $Q_K$ coincide. Integrating
\eqref{a:eq:free-time-fenchel-defect} along $X_S$ with $t=Ss$ and
applying~\eqref{a:eq:free-time-residual-control} therefore gives
\begin{equation}\label{a:eq:free-time-reference-growth}
    \mathcal I^{L,\alpha}(X_S)-\mathcal I^{L,\alpha}(Q_K)
    \ge \frac{c_0}{S}\|R\|_{L^2}^2
    \ge c_2\bigl(\|U\|_{H^1}^2+|S-K|^2\bigr).
\end{equation}

\smallskip
\noindent\emph{\textbf{Step 3. Perturbation and comparison with varying endpoints.}}
For any autonomous $C^2$ Tonelli Lagrangian $\widehat L$ and
$b\in\mathbb R$, set
$\mathcal J_Q^{\widehat L,b}(U,S):=\mathcal I^{\widehat L,b}((\exp_Q U)_S)$.
For $w=(h,\sigma)$ with $h\in C^1(Q^*TM)$, $h(0)=h(1)=0$, and
$\|w\|_*^2:=\|h\|_{H^1}^2+|\sigma|^2$, applying
\eqref{a:eq:free-time-reference-growth} to $(\lambda h,K+\lambda\sigma)$
as $\lambda\to 0$ gives $D^2\mathcal J_Q^{L,\alpha}(0,K)[w,w]\ge 2c_2\|w\|_*^2$.
In the parallel frame $A(s)$, $D^2\mathcal J_Q^{L,\alpha}(U,S)[w,w]$ is the
integral of a quadratic form in $(h,\nabla_s h,\sigma)$ whose
coefficients depend continuously on $(Q,Q',U,\nabla_s U,S)$ and
therefore vary by at most $\omega(r)\|w\|_*^2$ on $\mathcal N_r(Q,K)$
even when the endpoints of $\exp_Q U$ vary, with $\omega(r)\to 0$
uniformly in $q$. Moreover,
\[
    \mathcal J_Q^{L+\psi,e}(U,S)-\mathcal J_Q^{L,\alpha}(U,S)
    =S\int_0^1\psi\bigl((\exp_Q U)(s)\bigr)\,\d s
     +(e-\alpha)S,
\]
whose first term has second variation bounded by
$C\|\psi\|_{C^2}\|w\|_*^2$, while the energy-shift term $(e-\alpha)S$ is
affine in $(U,S)$ and does not affect the Hessian. Choosing
$r_K<\min\{\operatorname{inj}_g(M),K/2\}$ and $b_K>0$ with
$\omega(r_K)+Cb_K\le c_2$, we obtain
\begin{equation}\label{a:eq:free-time-persistent-coercivity}
    D^2\mathcal J_Q^{L+\psi,e}(U,S)[w,w]\ge c_2\|w\|_*^2
\end{equation}
throughout $\mathcal N_{r_K}(Q,K)$ whenever $h(0)=h(1)=0$.

Finally, write $Y=\exp_Q\eta$, $Z=\exp_Q\zeta$, and
$w:=(\zeta-\eta,T-S)$, so $(\zeta-\eta)(0)=(\zeta-\eta)(1)=0$. Since
$Y_S$ is an $(L+\psi)$-extremal of energy $e$,
\eqref{a:eq:endpoint-first-variation} and~\eqref{a:eq:duration-derivative}
give $D\mathcal J_Q^{L+\psi,e}(\eta,S)[w]=0$. Along
$J(\lambda):=\mathcal J_Q^{L+\psi,e}(\eta+\lambda(\zeta-\eta),S+\lambda(T-S))$
on $[0,1]$, we have $J'(0)=0$ and $J''(\lambda)\ge c_2\|w\|_*^2$
by~\eqref{a:eq:free-time-persistent-coercivity}, so Taylor's formula
gives (Figure~\ref{a:fig:lemma26-free-time}\textup{(b)})
\[
    \mathcal I^{L+\psi,e}(Z_T)-\mathcal I^{L+\psi,e}(Y_S)
    =J(1)-J(0)
    \ge \frac{c_2}{2}
       \bigl(\|\zeta-\eta\|_{H^1}^2+|T-S|^2\bigr)
    \ge 0.\qedhere
\]
\end{proof}

\subsection{Proof of local minimization of the mean action}
\label{a:subsec:proof-local-mean-action}

\begin{proof}[Proof of Lemma~\ref{a:lem:local-mean-action}]
\emph{\textbf{Step 1. Global extension of the integrand.}}
In Subsection~\ref{a:subsec:closing-first-perturbation}, we replaced
$\psi_j$ by $\sigma|u|^2$ to work on a fixed ball $\{|y|<r_0\}$ rather
than the shrinking tube $\{d_{X_j}<r_j/3\}$. Here we extend $B$ to all
of $\mathbb R^{2d+1}$, because smallness in $\mathcal H_A$ controls
$(u',b)$ only in $L^2$ and not pointwise. Let
\[
  B_2(t,y):=B(t,0)+D_yB(t,0)y+\frac12 D_y^2B(t,0)[y,y],
\]
choose a smooth radial cutoff $\chi\in C_c^\infty(\mathbb R^{2d+1})$
equal to $1$ on $\{|y|\le 1\}$ and $0$ on $\{|y|\ge 2\}$, and for
$\eta<r_0/2$ define
\[
  \widehat B(t,y):=B_2(t,y)+\chi(y/\eta)\bigl(B(t,y)-B_2(t,y)\bigr),
\]
extended by $B_2$ for $|y|\ge 2\eta$. Orthogonality of $R_A$ and
$B(t+P,R_A y)=B(t,y)$ imply $\widehat B(t+P,R_A y)=\widehat B(t,y)$ on
$\mathbb R\times\mathbb R^{2d+1}$. By~\textup{(B1)} and Taylor's formula
on $\{|y|\le 2\eta\}$, $\|D_y^2\widehat B(t,y)-D_y^2B(t,0)\|\le C_\chi\omega(2\eta)$
everywhere. Choose $\eta$ with $2\eta<\min\{r_0,1\}$ and
$C_\chi\omega(2\eta)\le\nu/2$, so that $D^2_{(z,b)}\widehat B\ge(\nu/2)I$
and $\|D_y^2\widehat B\|\le\Lambda+\nu/2$ globally.

Then $\widehat{\mathcal B}(U):=\int_0^P\widehat B(t,Y_U)\,\d t$ is $C^1$
on $\mathcal H_A$ with
$D\widehat{\mathcal B}(U)V=\int_0^P D_y\widehat B(t,Y_U)Y_V\,\d t$, and
expanding along $Y_U+sY_V$ via~\eqref{a:eq:mean-action-variations} gives
\[
 \widehat{\mathcal B}(U+V)-\widehat{\mathcal B}(U)
       -D\widehat{\mathcal B}(U)V
 \ge c\|V\|_{\mathcal H_A}^2,
 \qquad c:=\frac{\nu}{4}.
\]
In particular, $D\widehat{\mathcal B}(0)=0$ and
$\widehat{\mathcal B}(U)\ge\mu+c\|U\|_{\mathcal H_A}^2$ on
$\mathcal H_A$.

\smallskip
\noindent\emph{\textbf{Step 2. Weak minimization on $\mathcal H_A$.}}
On the nonempty sublevel set
$S:=\{U\in\mathcal H_A:\widehat{\mathcal B}(U)\le(\mu/P)\mathcal T(U)\}$,
every $U=(u,b)\in S$ satisfies
\[
 c\|U\|_{\mathcal H_A}^2
 \le \frac{\mu}{P}\int_0^P b\,\d t
 \le \frac{\mu}{\sqrt P}\|U\|_{\mathcal H_A},
\]
so $\|U\|_{\mathcal H_A}\le\mu/(c\sqrt P)$ and
$P\le\mathcal T(U)\le P+\mu/c$. On the bounded closed convex set $S$,
$\widehat{\mathcal B}$ is continuous and convex, hence weakly lower
semicontinuous, while $\mathcal T$ is continuous and affine, hence
weakly continuous, with $\mathcal T\ge P>0$. Consequently
$\widehat{\mathcal B}/\mathcal T$ is weakly lower semicontinuous on the
weakly compact set $S$, and therefore attains its minimum $\ell>0$ on
$S$ at some $U_*\in S$. This $U_*$ also
minimizes $\widehat{\mathcal B}/\mathcal T$ on
$\{\mathcal T>0\}\subset\mathcal H_A$.
Varying $u=0$, $b\equiv s$ at $s=0$ gives derivative $-\mu/P<0$, so
$\ell<\mu/P$. Then $\mu\le\widehat{\mathcal B}(U_*)=\ell\mathcal T_*$
forces $0<\mathcal T_*-P\le\mu/c$, and stationarity on
$\{\mathcal T>0\}$ gives
$D(\widehat{\mathcal B}-\ell\mathcal T)(U_*)=0$ on $\mathcal H_A$.

\smallskip
\noindent\emph{\textbf{Step 3. Regularity and twisted boundary conditions.}}
Write $U_*=(u,b)$, $Y:=Y_{U_*}$, and define the relative momentum
\[
  p(t):=D_z\widehat B(t,Y(t))-D_z\widehat B(t,0).
\]
Subtracting $D\widehat{\mathcal B}(0)V=0$ from
$D(\widehat{\mathcal B}-\ell\mathcal T)(U_*)V=0$ and testing against
$V=(0,k)$ and $V=(h,0)\in\mathcal H_A$ yields $D_b\widehat B(t,0)=0$ and
the weak system
\[
  D_b\widehat B(t,Y)=\ell\quad\text{a.e.},
  \qquad
  p'=D_u\widehat B(t,Y)-D_u\widehat B(t,0),
  \qquad
  p(P)=Ap(0),
\]
where the boundary relation follows from integrating by parts against
test functions $h\in H^1(0,P;\mathbb R^d)$ satisfying $h(P)=Ah(0)$.
Since the reference terms at $0$ are subtracted and $\|D_y^2\widehat B\|$
is globally bounded, $|p|+|p'|\le C|Y|$ pointwise, so
\[
  \|p\|_{H^1(0,P)}\le C\|U_*\|_{\mathcal H_A}.
\]
Applying the one-dimensional Sobolev inequality on unit subintervals of
$[0,P]$ (since $P\ge 2$) gives a $P$-independent uniform bound
\[
  \|u\|_\infty+\|p\|_\infty\le C\|U_*\|_{\mathcal H_A}.
\]

By $D^2_{(z,b)}\widehat B\ge(\nu/2)I$, the Legendre map
$G_{t,x}(z,\beta):=D_{(z,b)}\widehat B(t,x,z,\beta)$ is a homeomorphism
whose inverse is uniformly $(2/\nu)$-Lipschitz and jointly continuous in
$(t,x,d_0)$, and the weak equations read
\[
  (u',b)=G_{t,u(t)}^{-1}\bigl(D_z\widehat B(t,0)+p(t),\,\ell\bigr)
  \quad\text{a.e. on }[0,P].
\]
Continuity of $u$, $p$, and $D_z\widehat B(\cdot,0)$ therefore provides
continuous representatives of $(u',b)$ on $[0,P]$. Differentiating $\widehat B(t+P,Ax,Az,\beta)=\widehat B(t,x,z,\beta)$
gives
\[
  G_{P,Ax}(Az,\beta)
  =\bigl(AD_z\widehat B(0,x,z,\beta),\,D_b\widehat B(0,x,z,\beta)\bigr).
\]
Since $u(P)=Au(0)$ and $p(P)=Ap(0)$, we get
\[
  G_{P,u(P)}\bigl(Au'(0),b(0)\bigr)=G_{P,u(P)}\bigl(u'(P),b(P)\bigr).
\]
By injectivity of $G_{P,u(P)}$, $u'(P)=Au'(0)$ and $b(P)=b(0)$. Extending
$u(t+kP):=A^k u(t)$ and $b(t+kP):=b(t)$ gives $U_*=(u,b)\in\mathcal X_A$.
Comparing with $G_{t,u(t)}(0,0)$ and $G_{t,0}(0,0)=(D_z\widehat B(t,0),0)$
gives $|u'(t)|+|b(t)|\le C(|p(t)|+|u(t)|+\ell)$, so Step~2 yields
$\|U_*\|_{\mathcal X_A}\le C\mu/\sqrt P$.

\smallskip
\noindent\emph{\textbf{Step 4. Return to the original integrand.}}
Choose $\delta>0$ with $C\delta<\eta/2$, so
$\|Y\|_\infty\le\|U_*\|_{\mathcal X_A}<\eta/2$. On the ball
$\{\|U-U_*\|_{\mathcal X_A}<\eta/2\}\subset\mathcal X_A$, every pair
$U=(\tilde u,\tilde b)$ satisfies $\|Y_U\|_\infty<\eta<r_0$ and
$1+\tilde b>1-\eta>0$. Hence this ball lies in $\mathcal U_{r_0}$, and
$\mathcal B=\widehat{\mathcal B}$ on it since $\chi(y/\eta)=1$ for
$|y|\le\eta$. Since $U_*$ minimizes $\widehat{\mathcal B}/\mathcal T$ on
$\{\mathcal T>0\}$, it is a local minimizer of
$\mathcal B/\mathcal T$ on $\mathcal U_{r_0}$ satisfying
$\mathcal B(U_*)-\ell\mathcal T_*=0$ and
$D(\mathcal B-\ell\mathcal T)(U_*)=0$. Continuity of $Y$ and
$B(t+P,R_A y)=B(t,y)$ extend $D_bB(t,Y(t))=\ell$ to all
$t\in\mathbb R$, completing the proof of~\eqref{a:eq:mean-action-estimates}
and~\eqref{a:eq:mean-action-matching}.
\end{proof}

\section*{Statement on the use of AI}

During the first author's visit to the third author at Universit\'e de
Bordeaux in September~2026, they essentially completed the
one-dimensional case of Theorem~\ref{d:tw:main} for twist maps on the
annulus. Their closing argument split into nonhyperbolic and hyperbolic
cases: in the nonhyperbolic case, they developed a discrete counterpart
of~\cite{CFR2015} and simplified it using the discrete structure, while
in the hyperbolic case, they introduced a new argument via cohomology
perturbations. Both arguments depended on one-dimensional geometry.
Those results are recorded in the manuscript \emph{$C^2$-generic Aubry
sets for twist maps}, where ChatGPT was used only to assist with
literature searches, correct grammatical errors, and convert hand-drawn
sketches into digital figures, and no AI tools were used to develop the
mathematical ideas or devise the proofs.

In October~2026, about two weeks after the visit ended, the first
author shared the one-dimensional manuscript with ChatGPT Astra~6 to
explore extending Theorem~\ref{d:tw:main} to higher dimensions. After
roughly two weeks of iterative discussions on generalizing the closing
step, this exchange produced Lemma~\ref{a:lem:boundary}, which serves as
the key mechanism of the closing argument in this paper. The first
author subsequently identified its connection with the Lax--Oleinik
semigroups and the Hamilton--Jacobi interpretation in
Remark~\ref{a:rem:boundary-hamilton-jacobi}, and replaced the smooth
retiming and Whitney-extension arguments originally suggested by the AI
with a simpler $C^2$ proof based on semiconcavity, supercritical
minimization, and local mean-action minimization. The authors also
unified the autonomous, time-periodic, and symplectic twist-map
settings, and developed the hyperbolization, stability, and consequence
arguments.

AI tools (ChatGPT 6 and Gemini 4) also proposed the counterexample in
Appendix~\ref{p:sec:spatial-only}, digitized the figures originally
hand-drawn by the first author, and assisted with writing and polishing
the exposition. All mathematical arguments and results in this paper
have been verified by the authors, who take full responsibility for the
entire article.

\section*{Acknowledgements}

The first author thanks Marie-Claude Arnaud and Maxime Zavidovique for
their generous help during his visit to Universit\'e Paris Cit\'e. He is
especially grateful to Marie-Claude Arnaud for assisting him with the
administrative arrangements for his visit to the third author. The first
author also thanks the third author for the invitation and hospitality
during his visit to Universit\'e de Bordeaux.

\bibliographystyle{alpha}

\bibliography{references}

@article{BC2008,
  author    = {Bernard, Patrick and Contreras, Gonzalo},
  title     = {A generic property of families of {Lagrangian} systems},
  journal   = {Annals of Mathematics},
  volume    = {167},
  number    = {3},
  pages     = {1099--1108},
  year      = {2008},
  doi       = {10.4007/annals.2008.167.1099}
}

@article{Bernard2002Connecting,
  author  = {Bernard, Patrick},
  title   = {Connecting orbits of time dependent {Lagrangian} systems},
  journal = {Annales de l'Institut Fourier},
  year    = {2002},
  volume  = {52},
  number  = {5},
  pages   = {1533--1568},
  doi     = {10.5802/aif.1924}
}

@article{Bernard2007,
  author  = {Bernard, Patrick},
  title   = {Existence of {$C^{1,1}$} critical sub-solutions of the
             {Hamilton--Jacobi} equation on compact manifolds},
  journal = {Annales scientifiques de l'\'Ecole Normale Sup\'erieure},
  series  = {4},
  volume  = {40},
  number  = {3},
  pages   = {445--452},
  year    = {2007},
  doi     = {10.1016/j.ansens.2007.01.004}
}

@article{Ber07smooth,
  author  = {Bernard, Patrick},
  title   = {Smooth critical sub-solutions of the
             {Hamilton-Jacobi} equation},
  journal = {Mathematical Research Letters},
  volume  = {14},
  number  = {3},
  pages   = {503--511},
  year    = {2007}
}

@article{Bernard2010Conley,
  author = {Bernard, Patrick},
  title = {On the {Conley} decomposition of {Mather} sets},
  journal = {Revista Matem\'atica Iberoamericana},
  volume = {26},
  number = {1},
  pages = {115--132},
  year = {2010},
  url = {https://ems.press/content/serial-article-files/38295}
}

@book{brin2002introduction,
  title={Introduction to dynamical systems},
  author={Brin, Michael and Stuck, Garrett},
  volume={1},
  year={2002},
  publisher={Cambridge university press The Edinburgh Building, Cambridge CB2 2RU, UK}
}

@article{CFR2015,
  author = {Contreras, Gonzalo and Figalli, Alessio and Rifford, Ludovic},
  title = {Generic hyperbolicity of {Aubry} sets on surfaces},
  journal = {Inventiones mathematicae},
  volume = {200},
  number = {1},
  pages = {201--261},
  year = {2015},
  doi = {10.1007/s00222-014-0533-0},
  url = {https://people.math.ethz.ch/~afigalli/papers-pdf/Generic-hyperbolicity-of-Aubry-sets-on-surfaces.pdf}
}

@article{CI1999,
  author = {Contreras, Gonzalo and Iturriaga, Renato},
  title = {Convex {Hamiltonians} without conjugate points},
  journal = {Ergodic Theory and Dynamical Systems},
  volume = {19},
  number = {4},
  pages = {901--952},
  year = {1999},
  doi = {10.1017/S014338579913387X},
  url = {https://www.cimat.mx/~gonzalo/papers/ham.pdf}
}

@book{ContrerasIturriaga1999,
  author    = {Contreras, Gonzalo and Iturriaga, Renato},
  title     = {Global minimizers of autonomous {Lagrangians}},
  series    = {22$^{\mathrm{o}}$ Col{\'o}quio Brasileiro de Matem{\'a}tica},
  publisher = {Instituto de Matem{\'a}tica Pura e Aplicada},
  address   = {Rio de Janeiro},
  year      = {1999}
}

@misc{CISM2013,
  author = {Contreras, Gonzalo and Iturriaga, Renato and S{\'a}nchez-Morgado, H{\'e}ctor},
  title = {Weak solutions of the {Hamilton--Jacobi} equation for time periodic {Lagrangians}},
  year = {2013},
  note = {arXiv:1307.0287}
}

@article{Contreras2006,
  author  = {Contreras, Gonzalo},
  title   = {The {Palais--Smale} condition on contact type energy
             levels for convex {Lagrangian} systems},
  journal = {Calculus of Variations and Partial Differential Equations},
  volume  = {27},
  number  = {3},
  pages   = {321--395},
  year    = {2006},
  doi     = {10.1007/s00526-005-0368-z}
}

@misc{Contreras2024,
  author = {Contreras, Gonzalo},
  title = {Proof of the {$C^2$} {Ma\~n\'e}'s conjecture on surfaces},
  year = {2024},
  eprint = {2408.01009v1},
  archivePrefix = {arXiv},
  note = {arXiv:2408.01009v1, 2 August 2024},
  url = {https://arxiv.org/abs/2408.01009v1}
}

@article{ContrerasPaternain2002,
  author = {Contreras, Gonzalo and Paternain, Gabriel P.},
  title = {Connecting orbits between static classes for generic {Lagrangian} systems},
  journal = {Topology},
  volume = {41},
  number = {4},
  pages = {645--666},
  year = {2002}
}

@book{CannarsaSinestrari2004,
  author    = {Cannarsa, Piermarco and Sinestrari, Carlo},
  title     = {Semiconcave Functions, {Hamilton--Jacobi} Equations, and Optimal Control},
  series    = {Progress in Nonlinear Differential Equations and Their Applications},
  volume    = {58},
  publisher = {Birkh\"auser Boston},
  address   = {Boston, MA},
  year      = {2004}
}

@unpublished{Fathi2008,
  author = {Fathi, Albert},
  title = {Weak {KAM} theorem in {Lagrangian} dynamics},
  year = {2008},
  note = {Author lecture notes. Preliminary version number 10, 15 June 2008},
  url = {https://www.math.u-bordeaux.fr/~pthieull/Recherche/KamFaible/Publications/Fathi2008_01.pdf}
}

@incollection{FR13,
  author    = {Figalli, Alessio and Rifford, Ludovic},
  title     = {Aubry sets, {Hamilton-Jacobi} equations,
               and the {Ma{\~n}{\'e}} conjecture},
  booktitle = {Geometric Analysis, Mathematical Relativity,
               and Nonlinear Partial Differential Equations},
  series    = {Contemporary Mathematics},
  volume    = {599},
  pages     = {83--104},
  publisher = {American Mathematical Society},
  address   = {Providence, RI},
  year      = {2013},
  doi       = {10.1090/conm/599/11906}
}

@article{FigalliRiffordI,
  author = {Figalli, Alessio and Rifford, Ludovic},
  title = {Closing {Aubry} sets {I}},
  journal = {Communications on Pure and Applied Mathematics},
  volume = {68},
  number = {2},
  pages = {210--285},
  year = {2015},
  doi = {10.1002/cpa.21511},
  url = {https://people.math.ethz.ch/~afigalli/papers-pdf/Closing-Aubry-sets-I.pdf}
}

@article{FigalliRiffordII,
  author = {Figalli, Alessio and Rifford, Ludovic},
  title = {Closing {Aubry} sets {II}},
  journal = {Communications on Pure and Applied Mathematics},
  volume = {68},
  number = {3},
  pages = {345--412},
  year = {2015},
  doi = {10.1002/cpa.21512}
}

@article{Fraenkel1979,
  author  = {Fraenkel, L. E.},
  title   = {On regularized distance and related functions},
  journal = {Proceedings of the Royal Society of Edinburgh Section A: Mathematics},
  volume  = {83},
  number  = {1--2},
  pages   = {115--122},
  year    = {1979},
  doi     = {10.1017/S0308210500011434}
}

@article{GaribaldiThieullen2011,
  author = {Garibaldi, Eduardo and Thieullen, Philippe},
  title = {Minimizing orbits in the discrete {Aubry--Mather} model},
  journal = {Nonlinearity},
  volume = {24},
  number = {2},
  pages = {563--611},
  year = {2011},
  doi = {10.1088/0951-7715/24/2/008}
}

@book{KatokHasselblatt1995,
  author    = {Katok, Anatole and Hasselblatt, Boris},
  title     = {Introduction to the Modern Theory of Dynamical Systems},
  series    = {Encyclopedia of Mathematics and its Applications},
  volume    = {54},
  publisher = {Cambridge University Press},
  address   = {Cambridge},
  year      = {1995}
}

@article{Mane1996,
  author = {Ma{\~n}{\'e}, Ricardo},
  title = {Generic properties and problems of minimizing measures of {Lagrangian} systems},
  journal = {Nonlinearity},
  volume = {9},
  number = {2},
  pages = {273--310},
  year = {1996},
  doi = {10.1088/0951-7715/9/2/002}
}

@article{MantegazzaMennucci2003,
  author  = {Mantegazza, Carlo and Mennucci, Andrea Carlo},
  title   = {Hamilton--Jacobi equations and distance functions
             on Riemannian manifolds},
  journal = {Applied Mathematics \& Optimization},
  volume  = {47},
  number  = {1},
  pages   = {1--25},
  year    = {2003},
  doi     = {10.1007/s00245-002-0736-4}
}

@article{Bernard2008Pseudographs,
  author={Bernard, Patrick},
  title={The dynamics of pseudographs in convex {Hamiltonian} systems},
  journal={Journal of the American Mathematical Society},
  year={2008},
  volume={21},
  number={3},
  pages={615--669},
  doi={10.1090/S0894-0347-08-00591-2}
}

@article{FathiFigalli2010,
  author={Fathi, Albert and Figalli, Alessio},
  title={Optimal transportation on non-compact manifolds},
  journal={Israel Journal of Mathematics},
  year={2010},
  volume={175},
  pages={1--59},
  doi={10.1007/s11856-010-0001-5}
}

@article{Mather1991,
  author={Mather, John N.},
  title={Action minimizing invariant measures for positive definite {Lagrangian} systems},
  journal={Mathematische Zeitschrift}, volume={207}, pages={169--207}, year={1991},
  doi={10.1007/BF02571383}
}

@book{Sorrentino2015,
  author={Sorrentino, Alfonso},
  title={Action-Minimizing Methods in {Hamiltonian} Dynamics: An Introduction to {Aubry--Mather} Theory},
  series={Mathematical Notes},
  volume={50},
  publisher={Princeton University Press},
  year={2015}
}

@article{Arn09,
  author={Arnaud, Marie-Claude},
  title={Three results on the regularity of the curves that are invariant by an exact symplectic twist map},
  journal={Publ. Math. Inst. Hautes {\'E}tudes Sci.},
  volume={109},
  pages={1--17},
  year={2009}
}

@article{AZ23a,
  author={Arnaud, Marie-Claude and Zavidovique, Maxime},
  title={Weak {K.A.M.} solutions and minimizing orbits of twist maps},
  journal={Trans. Amer. Math. Soc.},
  volume={376},
  number={11},
  pages={8129--8171},
  year={2023}
}

@article{Mos86,
  author  = {Moser, J{\"u}rgen},
  title   = {Monotone twist mappings and the calculus
             of variations},
  journal = {Ergodic Theory Dynam. Systems},
  volume  = {6},
  number  = {3},
  pages   = {401--413},
  year    = {1986},
  doi     = {10.1017/S0143385700003588}
}

@article{Gol94,
  author  = {Gol{\'e}, Christophe},
  title   = {Optical Hamiltonians and symplectic twist maps},
  journal = {Phys. D},
  volume  = {71},
  number  = {1-2},
  pages   = {185--195},
  year    = {1994},
  doi     = {10.1016/0167-2789(94)90189-9}
}

@book{Gol01,
  author    = {Gol{\'e}, Christophe},
  title     = {Symplectic Twist Maps:
               Global Variational Techniques},
  series    = {Advanced Series in Nonlinear Dynamics},
  volume    = {18},
  publisher = {World Scientific},
  year      = {2001}
}

@book{Zavidovique2025,
  author    = {Zavidovique, Maxime},
  title     = {Discrete Weak {KAM} Theory: An Introduction through Examples and its Applications to Twist Maps},
  series    = {Lecture Notes in Mathematics},
  volume    = {2377},
  publisher = {Springer},
  address   = {Cham},
  year      = {2025},
  doi       = {10.1007/978-3-031-96809-9}
}

@article{Man97,
  author  = {Ma{\~n}{\'e}, Ricardo},
  title   = {Lagrangian flows: the dynamics of globally minimizing orbits},
  journal = {Bol. Soc. Brasil. Mat. (N.S.)},
  volume  = {28},
  number  = {2},
  year    = {1997},
  pages   = {141--153},
  doi     = {10.1007/BF01233389}
}

@book{TZ10,
  author    = {Treschev, Dmitry and Zubelevich, Oleg},
  title     = {Introduction to the Perturbation Theory
               of Hamiltonian Systems},
  series    = {Springer Monographs in Mathematics},
  publisher = {Springer},
  address   = {Berlin, Heidelberg},
  year      = {2010},
  doi       = {10.1007/978-3-642-03028-4}
}

@incollection{Bangert1988,
  author    = {Bangert, Victor},
  title     = {Mather sets for twist maps and geodesics on tori},
  booktitle = {Dynamics Reported},
  volume    = {1},
  pages     = {1--56},
  publisher = {John Wiley \& Sons},
  year      = {1988}
}

@incollection{Arnaud2024Denjoy,
  author    = {Arnaud, Marie-Claude},
  title     = {{Denjoy} subsystems and horseshoes},
  booktitle = {Hamiltonian Systems: Dynamics, Analysis, Applications},
  editor    = {Fathi, Albert and Morrison, Philip J. and
               M-Seara, Tere and Tabachnikov, Sergei},
  series    = {Mathematical Sciences Research Institute Publications},
  volume    = {72},
  pages     = {1--28},
  publisher = {Cambridge University Press},
  year      = {2024},
  doi       = {10.1017/9781009320733.001},
  url       = {https://doi.org/10.1017/9781009320733.001}
}

@article{LeCalvez1988,
  author  = {Le Calvez, Patrice},
  title   = {Les ensembles d'{Aubry--Mather} d'un diff{\'e}omorphisme
             conservatif de l'anneau d{\'e}viant la verticale sont
             en g{\'e}n{\'e}ral hyperboliques},
  journal = {C. R. Acad. Sci. Paris S{\'e}r. I Math.},
  volume  = {306},
  number  = {1},
  pages   = {51--54},
  year    = {1988}
}

\end{document}